\documentclass[11pt,a4paper]{article}
\usepackage[margin=22mm,top=22mm,bottom=22mm,headheight=15pt]{geometry}
\usepackage{amsmath,amssymb,amsthm,booktabs,array,xcolor,fancyhdr}
\definecolor{navy}{HTML}{152F46}
\definecolor{teal}{HTML}{006962}
\definecolor{pale}{HTML}{E9F5F2}
\usepackage[unicode,colorlinks=true,linkcolor=teal,citecolor=teal,urlcolor=teal,bookmarksnumbered]{hyperref}
\hypersetup{bookmarksdepth=2,pdfauthor={Senjian An},pdftitle={The Statistical Laws of Polynomial Differentiation},pdfsubject={Hölder Duality and a Sharp Quadratic Inequality Beyond Sendov’s Conjecture}}
\renewcommand\arraystretch{1.18}
\makeatletter
\renewcommand\section{\@startsection{section}{1}{\z@}{-2.3ex \@plus -1ex \@minus -.2ex}{1ex}{\sffamily\Large\bfseries\color{navy}}}
\renewcommand\subsection{\@startsection{subsection}{2}{\z@}{-1.8ex \@plus -.5ex \@minus -.2ex}{.5ex}{\sffamily\large\bfseries\color{teal}}}
\makeatother
\newcommand{\E}{\mathbb E}
\newcommand{\R}{\operatorname{Re}}
\newcommand{\Impart}{\operatorname{Im}}
\newcommand{\Ima}{\operatorname{Im}}
\newcommand{\Rea}{\operatorname{Re}}
\newcommand{\C}{\mathbb C}
\newcommand{\Var}{\operatorname{Var}}
\newcommand{\fin}{\hfill\ensuremath{\square}}

\newcommand{\lead}[1]{\par\smallskip{\sffamily\bfseries\color{teal}#1}\quad}

\colorlet{ink}{navy}
\newtheorem{theorem}{Theorem}[section]
\newtheorem{conjecture}[theorem]{Conjecture}
\newtheorem{proposition}[theorem]{Proposition}
\newtheorem{lemma}[theorem]{Lemma}
\newtheorem{corollary}[theorem]{Corollary}
\theoremstyle{definition}
\newtheorem{example}[theorem]{Example}
\theoremstyle{plain}
\numberwithin{equation}{section}
\usepackage{graphicx}
\newcommand{\re}{\operatorname{Re}}
\newcommand{\ii}{\mathrm i}
\renewcommand{\paragraph}[1]{\par\smallskip{\sffamily\bfseries\color{teal}#1}\enspace}
\begin{document}
\newcommand{\frontcontents}{%
  \begingroup\small\setlength{\parskip}{0pt}%
  \tableofcontents\endgroup\clearpage}
\thispagestyle{plain}
\begin{center}
{\sffamily\bfseries\color{navy}\fontsize{20.74}{23}\selectfont
The Statistical Laws of Polynomial Differentiation\par}
\vspace{5pt}
{\sffamily\large\color{teal}H\"older Duality and a Sharp Quadratic Inequality Beyond Sendov's Conjecture\par}
\vspace{7pt}
{\sffamily\large\bfseries\color{navy}Senjian An\par}
{\small School of Electrical Engineering, Computing and Mathematical Sciences\\
Curtin University, Perth, Australia\\
\href{mailto:s.an@curtin.edu.au}{\texttt{s.an@curtin.edu.au}}\par}
\end{center}
\begin{abstract}
Let $P$ be a complex polynomial of degree $n\ge2$ with zeros
$z_j$, centroid $c_P$ and critical points $\xi_i$, counted with
multiplicity. For each simple zero $a$ we prove
\[
 \left(\frac1n\sum_{j=0}^{n-1}|z_j-c_P|^2\right)
 \left(\frac1{n-1}\sum_{i=1}^{n-1}|a-\xi_i|^{-2}\right)\ge1.
\]
Equality holds precisely when the zeros form a regular $n$-gon up to
similarity. We conjecture that the $L^q$ deviation of the zeros from
an optimal centre times the $L^p$ norm of the reciprocal critical
distances is at least one whenever $1/p+1/q=1$. The endpoint cases are
the Tang--Zhang and Borcea inequalities. The result above proves
the self-dual case. A coupling of the empirical laws of the zeros and
critical points gives a common pairing for the two endpoints. The proof bounds cancellation
in a primitive of the normalised derivative using variance contraction
and centred complex moments. The proof is analytic in degrees $2\le n\le6$
and $n\ge41$. The latter range uses a uniform argument with a fixed
set of numerical inequalities. For $7\le n\le40$ we supplement the
analytic estimates with computer-assisted verification in exact
rational arithmetic.
\end{abstract}
\providecommand{\frontcontents}{}
\frontcontents

\section{Introduction}\label{sec:intro}
\subsection{Two ways to strengthen Sendov's inequality}

Let $P$ be a complex polynomial of degree $n\ge2$, with zeros
$z_0,\ldots,z_{n-1}$ and critical points $\xi_1,\ldots,\xi_{n-1}$,
counted with multiplicity. Fix a zero $a$. How does the spread of
the zeros constrain the critical distances from this particular zero?
In a form invariant under similarities, Sendov's inequality states that
\[
 \min_i|a-\xi_i|\le \min_{c\in\C}\max_j|z_j-c|.
\]
The left side uses only the nearest critical point. On the right,
the smallest enclosing disk can be determined by just two or three
zeros. Two families of inequalities replace one of these extremes
by an average.

\paragraph{Averages over the critical points.}
Tang and Zhang \cite[Conjecture~1.10]{TZ} proposed that, for every
real $p\ge1$,
\[
 \max_j|z_j|\le1\quad\Longrightarrow\quad
 T_p(P,a):=\left(\frac1{n-1}\sum_i|a-\xi_i|^{-p}\right)^{1/p}\ge1.
\]
We set $T_p=+\infty$ at a multiple zero. The unit disk condition
is fixed as $p$ varies. The case $p=1$ bounds the harmonic mean
of the critical distances. It implies every larger exponent by
monotonicity of probability norms. The limit $p\to\infty$ gives
Sendov's bound.

\paragraph{Averages over the zeros.}
Borcea's variance conjectures \cite{KPPSS} keep the nearest critical
distance and replace the enclosing radius by a measure of dispersion.
For $1\le q<\infty$ the proposed inequality is
\[
 \min_i |a-\xi_i|\le S_q(P):=
 \min_{c\in\C}\left(\frac1n\sum_j|z_j-c|^q\right)^{1/q}.
\]
The strongest case $q=1$ uses a geometric median of the zeros.
At $q=2$ the optimal centre is the centroid $c_P$ and the
right side is the standard deviation of the zeros.

\paragraph{The joint question.}
Can we replace the unit disk condition by $S_q(P)\le1$? Equivalently, for
$1\le p,q\le\infty$ with $1/p+1/q=1$, we conjecture that every simple zero $a$ satisfies
\[
 T_p(P,a)^{-1}=
 \left(\frac1{n-1}\sum_{i=1}^{n-1}|a-\xi_i|^{-p}\right)^{-1/p}
 \le\min_{c\in\C}\left(\frac1n\sum_{j=0}^{n-1}|z_j-c|^q\right)^{1/q}
 =S_q(P).
\]
Our main result, Theorem~\ref{thm:quadratic}, proves this for $p=q=2$.
At the endpoints, $T_\infty^{-1}$ is the nearest critical distance and
$S_\infty$ the smallest enclosing radius.

\paragraph{A two-site example.}
Let $P(z)=z(z-1)^{n-1}$ for $n\ge3$ and mark $a=0$.
From $P'(z)=(nz-1)(z-1)^{n-2}$ the reciprocal distances are $n$
once and $1$ repeated $n-2$ times. The centroid is $(n-1)/n$, giving
\[
 S_2^2=\frac{n-1}{n^2},\qquad S_\infty=\frac12,\qquad
 T_2^2=\frac{n^2+n-2}{n-1}=n+2,\qquad T_\infty=n.
\]
The two earlier quadratic estimates and our joint estimate involve the products
\[
 S_\infty T_2=\frac{\sqrt{n+2}}2,\qquad
 S_2T_\infty=\sqrt{n-1},\qquad
 \boxed{\ (S_2T_2)^2=1+\frac{n-2}{n^2}.\ }
\]
The first two products grow without bound, while $S_2T_2$ tends to one
from above. After centring and scaling to $S_2=1$, the marked zero has
modulus $\sqrt{n-1}$. Thus the joint inequality can be nearly sharp even
when the mark lies far from the centroid and all the other zeros coincide.

\clearpage
\subsection*{Related work on Sendov's conjecture and its strengthenings}
\pdfbookmark[2]{Related work on Sendov's conjecture and its strengthenings}{relatedwork}

\paragraph{From degree bounds to a proof in all degrees.}
Brown and Xiang \cite{BX} proved Sendov's conjecture through degree
eight. D\'egot \cite{Degot} obtained a large-degree bound depending
on the modulus of the prescribed zero. Tao \cite{TaoHigh} subsequently
proved the conjecture for all sufficiently large degrees, uniformly
in that zero. A bound for each fixed modulus would still allow
the prescribed zero to approach the boundary as the degree grows.

Mazur's computer-assisted proof \cite{Mazur} covers every degree.
It uses reciprocal critical displacements and reconstructs a primitive
from the marked zero. Estimates obtained by evaluating the polynomial
at the origin and by reflection constrain the same reciprocal data.
Tao \cite{Tao} streamlined this argument and discussed the equality
question of Phelps and Rodriguez \cite{PR}. Lean formalisations of
the Sendov result accompany these developments. The proof of the
quadratic inequality in this paper is separate from those formalisations.

\paragraph{Analytic approaches to the disk problem.}
In earlier work \cite{AnScalar}, the author studied the scalar optimisation
problem in the Mazur--Tao reduction. The curvature of the objective and
the location of its maxima guided the construction of analytic upper
bounds. A related induction argument \cite{AnInduction} tracks the maximum
of a rational bound as the degree changes. Zhang \cite{ZComp} derives reflection and origin estimates
using the $D$-companion matrix of Cheung and Ng \cite{CN}.
Borrego-Morell \cite{BM} uses binomial moments and interpolation
to compare the polar and origin inequalities. These approaches
address the enclosing-disk hypothesis.

\paragraph{The two quadratic inequalities and the endpoints.}
Zhang \cite[Theorem~1.3]{ZQT} proved the quadratic Tang--Zhang bound
under the unit disk hypothesis. Its computer-assisted part uses a
certificate of $6\,593$ rectangles. Tomov \cite{Tomov} gave another
proof of this quadratic bound using a reciprocal matrix, pairwise
cancellation and an integration path through the conjugate reciprocal
mean. Zhang's proof of the full Tang--Zhang conjecture
\cite[Theorem~1.2]{ZT} treats $p=1$ using analytic estimates and
rigorous interval arithmetic.

Borcea's inequalities average over the zeros while retaining the
distance to the nearest critical point on the left. Zhang \cite{Z2}
and Bouthat and Fallat \cite{BF} proved the quadratic Borcea inequality
with $S_2$ on the right. Zhang \cite{ZB} then established the stronger
bound with $S_1$, the minimum mean absolute deviation. In the notation
of this paper the two quadratic predecessors give
\[
                S_\infty T_2\ge1,\qquad S_2T_\infty\ge1 .
\]
Neither comparison alone bounds $S_2T_2$ from below by one.
Section~3 explains why the endpoint inequalities also leave a gap.

\paragraph{The role of differentiation.}
The compression representation of Pereira \cite{Pereira} and
Malamud \cite{Malamud} gives a probabilistic description of
differentiation and recovers Schoenberg's variance inequality
\cite{Schoenberg}. Here the variance loss controls a covariance
at a prescribed zero. The proof combines that constraint with two
product bounds for a common primitive. In particular, the path
estimates in Section~9 use the centred second moment of the zeros
in place of the individual disk bounds.

\clearpage
\subsection{Polynomial differentiation as a transformation of empirical distributions}

Write $m=n-1$. Associate with $P$ and $P'$ the empirical probability measures
\[
 \nu_P=\frac1n\sum_{j=0}^m\delta_{z_j},\qquad
 \nu_{P'}=\frac1m\sum_{i=1}^m\delta_{\xi_i}.
\]
For fixed $n$, the first measure determines $P$ up to a nonzero constant
factor. Applying polynomial differentiation to a representative and
then taking the empirical law of its zeros defines the map
\[
 \boxed{\mathcal D_n:\nu_P\longmapsto\nu_{P'}.}
\]
Let $Z$ and $\xi$ have laws $\nu_P$ and $\nu_{P'}$, respectively.
Differentiation preserves the mean and contracts the variance,
\[
 \E\xi=\E Z=c_P,\qquad
 \Var(\xi)\le\frac{n-2}{n-1}\Var(Z).
\]
The two laws also admit a coupling with $\E[Z\mid\xi]=\xi$.
By conditional Jensen, $\E f(\xi)\le\E f(Z)$ for every convex
$f:\C\to\mathbb R$. Section~2 reviews these classical results
\cite{Pereira,Malamud} and gives an exact expression for the variance loss.

These comparisons concern the distributions as a whole. How does the
dispersion of the zeros constrain the critical distances from \emph{each}
prescribed zero $a$? We use two statistics, with all norms taken under
the respective probability measures.

For $1\le q\le\infty$ define the dispersion about an optimal centre by
\begin{equation}\label{eq:norms}
 \boxed{S_q(P)=\min_{c\in\C}\|Z-c\|_q.}
\end{equation}
The optimal centres for $q=1,2,\infty$ are a geometric median, the
centroid and the centre of the smallest enclosing disk, respectively. Thus
\[
 S_1=\min_c\E|Z-c|,\qquad S_2=\sqrt{\Var(Z)},\qquad
 S_\infty=\min_c\max_j|z_j-c|.
\]
For $1\le p\le\infty$ and a prescribed zero $a$, put
\begin{equation}\label{eq:critical-norm}
 \boxed{T_p(P,a)=\|(a-\xi)^{-1}\|_p.}
\end{equation}
Here $a$ is fixed and the average uses the full law of $\xi$.
In particular, we do not condition on $Z=a$ in the coupling above.
At a simple zero, $T_p^{-1}$ is the power mean of order $-p$ of the
critical distances. In particular,
\[
 T_1^{-1}=(\E|a-\xi|^{-1})^{-1},\qquad
 T_2^{-1}=(\E|a-\xi|^{-2})^{-1/2},\qquad
 T_\infty^{-1}=\min_i|a-\xi_i|.
\]
At a multiple zero $T_p=+\infty$. We state product inequalities for
simple zeros to avoid $0\cdot\infty$ when all zeros coincide.

Under $z\mapsto b+\lambda z$, $\lambda\ne0$, the two statistics transform as
\[
 S_q\longmapsto|\lambda|S_q,\qquad T_p\longmapsto|\lambda|^{-1}T_p.
\]
Their product is invariant under similarities. We seek a lower bound
independent of the degree, the configuration and the choice of $a$.

\clearpage
\subsection{The H\"older-dual conjecture}

We propose that the exponent measuring the dispersion of the zeros
should be conjugate to the exponent measuring reciprocal critical distances.

\begin{conjecture}[H\"older-dual conjecture for polynomial differentiation]\label{conj:dual}
Let $P$ be a complex polynomial of degree $n\ge2$ and $a$ any simple
zero of $P$. For every $1\le p,q\le\infty$ satisfying $1/p+1/q=1$,
with $1/\infty=0$,
\begin{equation}\label{eq:dualproduct}
 \boxed{S_q(P)\,T_p(P,a)\ge1.}
\end{equation}
\end{conjecture}
Equivalently, the power mean of order $-p$ of the critical distances
from $a$ is at most the minimum $L^q$ deviation of the zeros,
\[
 \left(\E|a-\xi|^{-p}\right)^{-1/p}
 \le \min_{c\in\C}\left(\E|Z-c|^q\right)^{1/q},
\]
with limiting values at the endpoints. The endpoints recover the
strongest forms of the Tang--Zhang and Borcea inequalities. The
self-dual case is the main result of this paper.
\begin{center}
\begin{tabular}{@{}ccll@{}}
\toprule
$p$ & $q$ & Inequality & Result \\ \midrule
$1$ & $\infty$ & $S_\infty T_1\ge1$ & Tang--Zhang \cite{ZT}\\
$2$ & $2$ & $S_2 T_2\ge1$ & Theorem~\ref{thm:quadratic}\\
$\infty$ & $1$ & $S_1 T_\infty\ge1$ & Borcea \cite{ZB}\\
\bottomrule
\end{tabular}
\end{center}
Each case implies Sendov's bound since $S_q\le S_\infty$ and
$T_p\le T_\infty$. As $p$ increases, $T_p$ is nondecreasing while
$S_q$ is nonincreasing. Monotonicity alone therefore gives no way to
pass from the endpoints to the interior.

\paragraph{Sharpness.}
Let $P(z)=(z-c)^n-R^ne^{\ii\theta}$, where $R>0$ and $\theta\in\mathbb R$.
The zeros form a regular polygon. Averaging any candidate centre over
the rotations of this polygon gives $c$, so convexity shows that $c$
minimises every root norm. All critical points coincide at $c$.
Thus $S_q=R$ and $T_p=R^{-1}$ at every zero, giving equality
simultaneously for all conjugate pairs.

\paragraph{Why conjugate exponents?}
Fix a critical point $\xi_i$ with $P(\xi_i)\ne0$. The logarithmic
derivative gives
\[
 \sum_{j=0}^m\frac1{z_j-\xi_i}=0,\qquad
 \frac1n\sum_{j=0}^m\frac{z_j-c}{z_j-\xi_i}=1\quad(c\in\C).
\]
Apply H\"older's inequality to the second identity and minimise over $c$.
This gives the column bound below for $A_{ji}=|z_j-\xi_i|^{-1}$.
The conjecture asks for the corresponding row bound at every simple zero $z_j$.
\begin{align}
 \text{Fixed critical point $\xi_i$ (column)}\qquad&
 S_q(P)\left(\frac1n\sum_{j=0}^m A_{ji}^p\right)^{1/p}\ge1,
 \label{eq:introcolumn}\\
 \text{Fixed zero $z_j$ (row)}\qquad&
 S_q(P)\left(\frac1m\sum_{i=1}^m A_{ji}^p\right)^{1/p}\ge1.
 \label{eq:introrow}
\end{align}
At $p=\infty$ use the maximum in each list. When all zeros are simple and
$p<\infty$, summing the $p$th powers of the column bounds controls the
average over rows. The difficulty is to control the smallest row norm.
Sections~2 and~3 examine this distinction.

\clearpage
\subsection{The sharp quadratic inequality}

At the self-dual exponent $p=q=2$, both statistics are determined by
second moments and the optimal centre is the centroid. We establish
Conjecture~\ref{conj:dual} in this case for every degree.

\begin{theorem}[Sharp quadratic inequality]\label{thm:quadratic}
Let $P$ be a complex polynomial of degree $n=m+1\ge2$, with zeros
$z_0,\ldots,z_m$, critical points $\xi_1,\ldots,\xi_m$ and centroid
$c_P=n^{-1}\sum_{j=0}^m z_j$. For every simple zero $a$ of $P$,
\begin{equation}\label{eq:main}
 \boxed{\displaystyle
 \left(\frac1n\sum_{j=0}^{m}|z_j-c_P|^2\right)
 \left(\frac1m\sum_{i=1}^{m}\frac1{|a-\xi_i|^2}\right)\ge1.}
\end{equation}
Moreover, the following statements are equivalent.
\begin{enumerate}
\setlength{\itemsep}{1pt}\setlength{\parskip}{0pt}
\item Equality holds in \eqref{eq:main} at some simple zero of $P$.
\item All critical points coincide and $P$ has at least one simple zero.
\item The zeros form a regular $n$-gon up to similarity (any two distinct points for $n=2$).
\item $P(z)=K((z-c_P)^n-b)$ for some $K,b\in\C\setminus\{0\}$.
\end{enumerate}
In this case equality holds at every zero.
\end{theorem}

\paragraph{Statistical interpretation.}
With the empirical laws of Section~1.2, the theorem reads
\begin{equation}\label{eq:statistical}
 \boxed{\Var(Z)\,\E\frac1{|a-\xi|^2}\ge1.}
\end{equation}
Thus the variance of the zeros gives a lower bound on the reciprocal
second moment of the critical distances from each simple zero. After
centring and scaling so that $\E Z=0$ and $\E|Z|^2=1$, we have
$\E|a-\xi|^{-2}\ge1$. Equality at even one simple zero forces the
entire root distribution to be uniform on a regular polygon of radius one.

\paragraph{Relationship with previous quadratic inequalities.}
The quadratic Borcea inequality \cite{Z2,BF} gives $S_2T_\infty\ge1$,
and the quadratic Tang--Zhang inequality \cite{ZQT} gives $S_\infty T_2\ge1$.
Theorem~\ref{thm:quadratic} strengthens both simultaneously, since
\begin{equation}\label{eq:simultaneous}
 1\le S_2T_2\le\min\{S_2T_\infty,\ S_\infty T_2\}.
\end{equation}
In terms of distances, we obtain
\begin{equation}\label{eq:distance-chain}
 \boxed{\displaystyle
 \min_i|a-\xi_i|\ \le\
 \left(\frac1m\sum_{i=1}^m|a-\xi_i|^{-2}\right)^{-1/2}
 \ \le\ \sqrt{\Var(Z)}\ \le\ \min_{c\in\C}\max_j|z_j-c|.}
\end{equation}
The middle inequality is the main assertion of this paper.

\paragraph{Rigidity and the endpoint inequalities.}
Return to the two-site example of Section~1.1. A geometric median is
$1$, so $S_1=1/n$. The reciprocal distances have mean
$T_1=(n+n-2)/(n-1)=2$. Hence
\[
 S_\infty T_1=S_1T_\infty=1,\qquad
 (S_2T_2)^2-1=\frac{n-2}{n^2}>0 .
\]
Equality at both conjugate endpoints can therefore coexist with strict
inequality at the self-dual exponent. The excess has no positive lower
bound independent of the degree, even within this family. Section~13.2
computes the product for every conjugate pair.

\clearpage
\subsection{Proof strategy and organisation}
\providecommand{\fullref}[2]{\ref{#1}}

Proposition~\fullref{prop:coupling}{2.1} couples the zeros and critical points by
conditional expectation. Section~3 uses this coupling to put the two
endpoint estimates in a common form (Proposition~\fullref{prop:young}{3.1}).
The quadratic case requires additional information about the marked zero.

\paragraph{From optimisation to rigidity.}
Section~4 gives two equivalent choices of scale
(Propositions~\fullref{prop:scales}{4.1} and~\fullref{prop:local-equivalence}{4.2}).
Fixing $S_2=1$ is convenient for the numerical search in Section~4.4.
For the proof we fix $T_2=1$. Lemma~\fullref{lem:normalisation}{7.1}
places the centroid at zero and the simple mark at $a\ge0$.
The new variance of the zeros is the square of the original product
$S_2T_2$. Put
\[
 X_i=(a-\xi_i)^{-1},\qquad \mu=\E X,\qquad
 D=\Var(X)=1-|\mu|^2 .
\]
It suffices to prove
\[
 \boxed{\Var(Z)\le1,\quad \E|X|^2=1\quad\Longrightarrow\quad D=0.}
\]
Indeed, $D=0$ forces all critical points to coincide at their centroid,
zero. Then $T_2=1$ gives $a=1$, and the monic polynomial is $z^n-1$.
This proves both the inequality and its equality case.

\paragraph{One polynomial, two estimates.}
Section~2.3, equation~(\fullref{eq:integrated}{2.9}), integrates the derivative from the mark and factors the
result over the unmarked zeros, giving
\[
 \prod_{j=1}^m\left(1-\frac{t}{a-z_j}\right)
 =\int_0^1\prod_{i=1}^m(1-utX_i)\,du .
\]
Proposition~\fullref{prop:geomeans}{5.2} bounds the modulus of the product
from above by applying AM--GM to squared distances. Assuming $D>0$,
we seek a point $t$ at which a lower bound on the modulus of the integral
exceeds that upper bound. The difficulty is cancellation in the integral.

\paragraph{Controlling cancellation.}
The variance decomposition in Proposition~\fullref{prop:exactloss}{2.2}
and the covariance estimate in Proposition~\fullref{prop:covariance}{5.1}
restrict the mark and the reciprocal mean to
\[
 |1-a\mu|^2=|\E[\xi(X-\mu)]|^2\le \frac{m-1}{m}S_2^2D .
\]
Writing $X_i=\mu+\sqrt D\,\delta_i$ removes the linear term in $\sqrt D$
because $\E\delta=0$. Theorem~\fullref{thm:cubic}{6.1} and
Proposition~\fullref{prop:coeff}{6.2} bound the centred coefficients.
For large degrees, Section~9 uses the differential identity of
Proposition~\fullref{prop:auxiliary}{3.2} on a complex path and the positive
product of Lemma~\fullref{lem:positive-segment}{5.3} on the real segment.
Lemma~\fullref{lem:far-end}{9.2} bounds the distance from the mark to the centroid.
Lemma~\fullref{lem:loss}{9.3} controls the integrated loss from omitting factors
in the product. For the final range of parameters, Lemma~\fullref{lem:quadpath}{9.4}
bounds the integrand by the exponential of a quadratic.

\paragraph{The three degree ranges.}
For $7\le n\le40$, Proposition~\fullref{prop:near}{8.1} first handles
$\R\mu\ge.95$. Section~11 treats the remaining range, using
Lemma~\fullref{lem:eight}{11.2} for the quadrature comparisons.
\begin{center}\small
\begin{tabular}{@{}cll@{}}
\toprule
Degree $n$ & Method & Conclusion\\\midrule
$2\le n\le6$ & Direct estimates in Section~10 & Proposition~\fullref{prop:low}{10.1}\\
$7\le n\le40$ & Analytic bounds and exact checks in Sections~8 and~11 & Proposition~\fullref{prop:finite}{11.1}\\
$n\ge41$ & Integration along two paths in Section~9 & Proposition~\fullref{prop:uniform}{9.1}\\
\bottomrule
\end{tabular}
\end{center}
Section~12 combines the three conclusions. Sections~13 and~14 give
consequences and open questions. The supplement includes the data and
verification programs for all $5\,694$ required rectangles.

\clearpage
\section{Statistical laws of polynomial differentiation}\label{sec:transport}

\subsection{Centroid, coupling and conditional expectation}

Divide $P$ by its leading coefficient and write
\[
 P(z)=\prod_{j=0}^m(z-z_j),\qquad
 P'(z)=n\prod_{i=1}^m(z-\xi_i),\qquad n=m+1 .
\]
Comparing coefficients of $z^{m-1}$ in $P'$ gives
\[
 \E\xi=\frac1m\sum_{i=1}^m\xi_i
 =\frac1n\sum_{j=0}^m z_j=\E Z=c_P .
\]
The matrix representation of differentiation \cite{Pereira,Malamud}
gives a stronger statement. Each critical point is a weighted average
of the zeros, and the weights can be chosen so that averaging over all
critical points gives each indexed zero the same total mass.

\begin{proposition}[Conditional expectation representation]\label{prop:coupling}
For any polynomial of degree $n=m+1\ge2$, the empirical laws of its
zeros $Z$ and critical points $\xi$, counted with multiplicity, admit
a coupling such that
\begin{equation}\label{eq:mart}
 \boxed{\E[Z\mid\xi]=\xi.}
\end{equation}
Equivalently, there is a nonnegative $m\times n$ matrix $W=(w_{ij})$
satisfying
\begin{equation}\label{eq:couplingweights}
 \sum_{j=0}^m w_{ij}=1,\qquad
 \sum_{i=1}^m w_{ij}=\frac mn,\qquad
 \sum_{j=0}^m w_{ij}z_j=\xi_i .
\end{equation}
\end{proposition}

\begin{proof}
Let $B=\operatorname{diag}(z_0,\ldots,z_m)$ and
$e=n^{-1/2}(1,\ldots,1)^\top$. The compression $B_0$ to $e^\perp$
maps $v\in e^\perp$ to $(I-ee^*)Bv$. In an orthonormal basis beginning
with $e$, the first diagonal cofactor of $zI-B$ gives
\[
 \det(zI-B_0)=P(z)e^*(zI-B)^{-1}e
 =\frac{P(z)}n\sum_{j=0}^m\frac1{z-z_j}=\frac{P'(z)}n .
\]
The polynomial identity extends through the zeros of $P$. Thus the
eigenvalues of $B_0$ are exactly the critical points with multiplicity.

Choose an orthonormal Schur basis $u_1,\ldots,u_m$ of $e^\perp$ in which
$B_0$ is upper triangular with diagonal $\xi_1,\ldots,\xi_m$.
Put $w_{ij}=|(u_i)_j|^2$. Each row sums to one because $\|u_i\|=1$.
The column sums are the diagonal entries of
$\sum_i u_i u_i^*=I-ee^*$, hence equal $m/n$. Finally,
\[
 \sum_j w_{ij}z_j=u_i^*Bu_i=u_i^*B_0u_i=\xi_i .
\]

To pass from \eqref{eq:couplingweights} to a coupling, choose random
indices $I,J$ with $\mathbb P(I=i,J=j)=w_{ij}/m$. Their marginal
probabilities are $1/m$ and $1/n$, respectively. Set $\xi=\xi_I$ and
$Z=z_J$. Since $\mathbb P(J=j\mid I=i)=w_{ij}$, we have
\[
 \E[Z\mid I=i]=\xi_i,\qquad
 \E[Z\mid\xi]=\E[\E[Z\mid I]\mid\xi]=\xi .
\]
Conversely, given such a coupling, conditionally on the two values
choose their indices independently and uniformly among the corresponding
copies. Then $w_{ij}=\mathbb P(J=j\mid I=i)$ satisfies
\eqref{eq:couplingweights}. This accounts for repeated values in either list.
\end{proof}

\clearpage
\paragraph{Centroid and convex hull.}
Taking expectations in \eqref{eq:mart} recovers $\E Z=\E\xi$.
The last identity in \eqref{eq:couplingweights} expresses each
critical point as a convex combination of the zeros. This gives the
Gauss--Lucas inclusion
\[
 \operatorname{conv}\{\xi_1,\ldots,\xi_m\}
 \subseteq\operatorname{conv}\{z_0,\ldots,z_m\}.
\]

\paragraph{Convex order.}
For every real-valued convex function $f$ on the convex hull of the
zeros, conditional Jensen gives
\[
 \E f(\xi)=\E f(\E[Z\mid\xi])\le \E f(Z).
\]
In particular, $\E|\xi-c|^q\le\E|Z-c|^q$ for every $c\in\C$ and
$1\le q<\infty$.

\paragraph{Conditional orthogonality.}
For any complex-valued function $g$ on the critical points, conditioning
on $\xi$ gives
\begin{equation}\label{eq:orthogonal}
 \boxed{\E[(Z-\xi)g(\xi)]=0.}
\end{equation}
Thus $\E[Zg(\xi)]=\E[\xi g(\xi)]$. Section~3 uses this identity with
$g(\xi)=1/(a-\xi)$ at a simple zero $a$. Taking
$g(\xi)=\overline{\xi-c_P}$ instead removes the cross term in the
squared modulus of $Z-c_P=(Z-\xi)+(\xi-c_P)$, giving
\begin{equation}\label{eq:variance-loss}
 \boxed{\Var(Z)=\Var(\xi)+\E|Z-\xi|^2.}
\end{equation}

\paragraph{Martingale interpretation.}
In the order $(\xi,Z)$, the two random variables form a martingale
with respect to their natural filtration. Differentiation determines
the law of $\xi$ from that of $Z$, whereas the martingale coupling
need not be unique. Equation~\eqref{eq:variance-loss} shows that every
such coupling has the same mean squared displacement. We now compute
this displacement using the compression that represents differentiation.

\subsection{The exact loss of variance}\label{sec:variance}
For a complex random variable $Y$ put $\Var(Y)=\E|Y-\E Y|^2$.
The coupling in Section~2.1 identifies the loss of variance with a mean
squared displacement. The compression determines how much of this loss
is forced by the degree and how much depends on the geometry of the zeros.

\begin{proposition}[Exact variance decomposition]\label{prop:exactloss}
Let $N$ be the strictly upper triangular part of any Schur form of
the compression $B_0$ in Section~2.1. Then
\begin{equation}\label{eq:schur}
 \boxed{m\Var(\xi)=(m-1)\Var(Z)-\|N\|_F^2.}
\end{equation}
Equivalently, under every coupling satisfying \eqref{eq:mart},
\begin{equation}\label{eq:displacement}
 \boxed{\E|Z-\xi|^2=\frac{\Var(Z)}m+\frac{\|N\|_F^2}{m}.}
\end{equation}
\end{proposition}
\begin{proof}
Translate the centroid to zero. This shifts the diagonal of the Schur
matrix and leaves $N$ unchanged. With $U=(e,u_1,\ldots,u_m)$ as in
Section~2.1, write
\[
 U^*BU=\begin{pmatrix}0&r^*\\s&T\end{pmatrix},\qquad
 T=\operatorname{diag}(\xi_1,\ldots,\xi_m)+N .
\]
The first column and row give
$\|s\|^2=\|Be\|^2=\Var(Z)$ and $\|r\|^2=\|B^*e\|^2=\Var(Z)$.
Unitary invariance of the Frobenius norm yields
\[
 n\Var(Z)=\|B\|_F^2=\|r\|^2+\|s\|^2+\|T\|_F^2
 =2\Var(Z)+m\Var(\xi)+\|N\|_F^2.
\]
Use $n=m+1$ to obtain \eqref{eq:schur}, then apply \eqref{eq:variance-loss}
to get \eqref{eq:displacement}.
\end{proof}

In particular, $\|N\|_F^2$ is independent of the choice of Schur basis.
Dropping this term recovers the Schoenberg variance inequality
\cite{Pereira,Malamud}
\begin{equation}\label{eq:schoenberg}
 \Var(\xi)\le\frac{n-2}{n-1}\Var(Z).
\end{equation}
Together with $\Var(\xi)\ge0$ this gives
\begin{equation}\label{eq:extremal-loss}
 \frac{\Var(Z)}{n-1}\le\E|Z-\xi|^2\le\Var(Z).
\end{equation}

\begin{proposition}[Extremal variance loss]\label{prop:extremal-loss}
Suppose $\Var(Z)>0$ and the coupling satisfies \eqref{eq:mart}.
Equality on the left of \eqref{eq:extremal-loss}
holds exactly when the zeros are collinear. Equality on the right holds
exactly when the zeros form a regular $n$-gon up to similarity.
\end{proposition}
\begin{proof}
The first assertion is the classical equality case of Schoenberg's
inequality (see also \cite[(1.1)]{TZ}). In the centred coordinates above,
equality means $N=0$, equivalently that the triangular matrix $T$ is
normal. Comparing the lower right blocks in the normality identity
for $U^*BU$ gives
\[
 TT^*-T^*T=rr^*-ss^* .
\]
Thus equality holds precisely when $s=e^{\ii\theta}r$ for some
$\theta\in\mathbb R$, since $r,s$ are nonzero. This says
$Be=e^{\ii\theta}B^*e$, or $z_j=e^{\ii\theta}\overline{z_j}$ for all $j$.
Equivalently, all centred zeros lie on $e^{\ii\theta/2}\mathbb R$.

Equality on the right means $\Var(\xi)=0$. All critical points then
coincide at the centroid, so integration gives $P(z)=(z-c_P)^n-b$
in the original monic coordinates, with $b\ne0$ by positive variance.
The converse follows by differentiation.
\end{proof}

\paragraph{Connection with Theorem~\ref{thm:quadratic}.}
The relative loss
\[
 \mathcal L(P)=1-\frac{\Var(\xi)}{\Var(Z)}
 =\frac1{n-1}\left(1+\frac{\|N\|_F^2}{\Var(Z)}\right)
\]
ranges from $1/(n-1)$ to $1$. The endpoints coincide for $n=2$.
For every simple mark $a$, Theorem~\ref{thm:quadratic} and
Proposition~\ref{prop:extremal-loss} together give
\[
 \boxed{\mathcal L(P)=1\quad\Longleftrightarrow\quad S_2(P)T_2(P,a)=1.}
\]
Thus equality at one zero forces maximal global variance loss, and
maximal loss gives equality at every zero.

\clearpage
\subsection{Reciprocal moments at a prescribed zero}\label{sec:reciprocal}
Fix a simple zero $a=z_0$. Introduce the reciprocal displacements
\[
 X_i=\frac1{a-\xi_i},\qquad Y_j=\frac1{a-z_j}\qquad(1\le i,j\le m).
\]
Omitting the mark leaves two lists of length $m$. Let $X$ and $Y$ denote
uniform draws from the respective lists, with multiplicities retained.

\paragraph{The fundamental integral identity.}
Normalise the derivative at $a$ and integrate to obtain
\begin{equation*}
 H(t)=\frac{P'(a-t)}{P'(a)}=\prod_{i=1}^m(1-tX_i),\qquad
 J(t)=\int_0^t H(v)\,dv=-\frac{P(a-t)}{P'(a)} .
\end{equation*}
The last equality uses $P(a)=0$, and the integral is independent of path.
The factor $t$ in $J(t)$ comes from the marked zero. Removing it and
factoring the remaining polynomial gives, for every $t\in\C$,
\begin{equation}\label{eq:integrated}
 \boxed{F(t):=\frac{J(t)}t=\prod_{j=1}^m(1-tY_j)
 =\int_0^1\prod_{i=1}^m(1-utX_i)\,du,}
\end{equation}
where $F(0)=1$ by continuity. Differentiating $J(t)=tF(t)$ recovers
\begin{equation}\label{eq:primitive}
 H(t)=J'(t)=F(t)+tF'(t).
\end{equation}

\begin{proposition}[Reciprocal symmetric identities]\label{prop:reciprocal}
For the reciprocal lists $X,Y$ at a simple zero $a$, the elementary
symmetric sums satisfy $e_0=1$ and
\begin{equation}\label{eq:recip}
 \boxed{e_k(X)=(k+1)e_k(Y),\qquad 0\le k\le m.}
\end{equation}
\end{proposition}
\begin{proof}
The coefficients of $t^k$ in $H$ and $F$ are $(-1)^ke_k(X)$ and
$(-1)^ke_k(Y)$, respectively. Compare coefficients in \eqref{eq:primitive}.
\end{proof}

\paragraph{Products sampled without replacement.}
Choose $I_1,\ldots,I_k$ uniformly without replacement from
$\{1,\ldots,m\}$. Each unordered subset has probability $1/\binom mk$,
so $\E[\prod_{\ell=1}^k X_{I_\ell}]=e_k(X)/\binom mk$. Thus
\[
 \boxed{\E\left[\prod_{\ell=1}^k X_{I_\ell}\right]
 =(k+1)\E\left[\prod_{\ell=1}^k Y_{I_\ell}\right].}
\]
The multiplier depends only on the sample size. Sampling is over indices,
so distinct draws may have the same value. The expectations depend only
on the two lists, independently of their ordering.

\paragraph{First and second moments.}
The cases $k=1,2$ recover the reciprocal identities of
Tang and Zhang \cite[(5.1)--(5.2)]{TZ}.
For $k=1$ we obtain
\begin{equation}\label{eq:reciprocal-mean}
 \boxed{\E X=2\E Y.}
\end{equation}
Using $2e_2(X)=(\sum_i X_i)^2-\sum_i X_i^2$ and the corresponding identity
for $Y$ gives
\[
 \sum_iX_i^2=\left(\sum_jY_j\right)^2+3\sum_jY_j^2 .
\]
Here $e_2$ is zero for a one-entry list. Dividing by $m$ gives
\begin{equation}\label{eq:reciprocal-second}
 \E X^2=m(\E Y)^2+3\E Y^2.
\end{equation}
Subtracting $(\E X)^2$ and using \eqref{eq:reciprocal-mean} yields
\begin{equation}\label{eq:centred-reciprocal}
 \E(X-\E X)^2=3\E(Y-\E Y)^2+(m-1)(\E Y)^2 .
\end{equation}
These are complex squares. Since $|\E W^2|\le\E|W|^2$, the identity
gives a lower bound on the variance,
\begin{equation}\label{eq:reciprocal-variance}
 \boxed{\Var(X)\ge\left|3\E(Y-\E Y)^2+(m-1)(\E Y)^2\right|.}
\end{equation}

\paragraph{Geometric and logarithmic means.}
Taking $k=m$ in \eqref{eq:recip} gives $\prod_i X_i=n\prod_j Y_j$.
Taking absolute values and then $m$th roots yields
\begin{equation}\label{eq:geometric-reciprocal}
 \left(\prod_{i=1}^m|X_i|\right)^{1/m}
 =n^{1/m}\left(\prod_{j=1}^m|Y_j|\right)^{1/m}.
\end{equation}
All entries are finite and nonzero since the mark is simple. Taking
natural logarithms gives the additive law
\begin{equation}\label{eq:log-reciprocal}
 \boxed{\E\log|X|=\E\log|Y|+\frac{\log n}{n-1}.}
\end{equation}
In terms of distances from the mark,
\[
 \frac1m\sum_{i=1}^m\log|a-\xi_i|
 =\frac1m\sum_{j=1}^m\log|a-z_j|-\frac{\log n}{n-1}.
\]
Thus the mean logarithmic distance decreases by a quantity depending
only on the degree. In the comparison of logarithmic potentials at $a$,
the root measure here is the empirical measure of the $m$ unmarked zeros.

\clearpage
\subsection{Rows and columns of the reciprocal-distance matrix}\label{sec:rows}

Assume first that the zeros of $P$ are distinct. Retain the phases of the
reciprocal displacements by writing
\[
 C_{ji}=\frac1{z_j-\xi_i},\qquad A_{ji}=|C_{ji}|
 \qquad(0\le j\le m,\ 1\le i\le m).
\]
Each row of $C$ is the list $X$ of Section~\ref{sec:reciprocal} for one
mark. Each column fixes a critical point and varies the zero.

\paragraph{Column and row identities.}
Since $P'(\xi_i)=0$ and $P(\xi_i)\ne0$, the logarithmic derivative gives
\begin{equation}\label{eq:columnzero}
 \sum_{j=0}^m C_{ji}=0 .
\end{equation}
Writing $z_j-c=(z_j-\xi_i)+(\xi_i-c)$ then gives
\begin{equation}\label{eq:columnpair}
 \frac1n\sum_{j=0}^m(z_j-c)C_{ji}=1\qquad(c\in\C).
\end{equation}
Thus $C^\top\mathbf1_n=0$ and $C^\top\boldsymbol z=n\mathbf1_m$,
where $\boldsymbol z=(z_0,\ldots,z_m)^\top$. In the other direction,
the first moment identity \eqref{eq:reciprocal-mean} at $a=z_j$ yields
\begin{equation}\label{eq:rowsum}
 \sum_{i=1}^m C_{ji}=2\sum_{k\ne j}\frac1{z_j-z_k}.
\end{equation}

\paragraph{From columns to rows.}
Apply H\"older's inequality to \eqref{eq:columnpair} and minimise over $c$.
For conjugate $p,q$ we obtain
\begin{equation}\label{eq:columnnorm}
 S_q(P)\left(\frac1n\sum_{j=0}^m|C_{ji}|^p\right)^{1/p}\ge1,
\end{equation}
using the maximum for $p=\infty$. For finite $p$, averaging the $p$th
powers of these bounds over $i$ and exchanging the sums gives
\begin{equation}\label{eq:rowaverage}
 \frac1n\sum_{j=0}^m\big(S_q(P)T_p(P,z_j)\big)^p\ge1.
\end{equation}
Conjecture~\ref{conj:dual} requires control of the smallest row norm,
\begin{equation}\label{eq:minrow}
 \min_{0\le j\le m}S_q(P)T_p(P,z_j)\ge1.
\end{equation}

\begin{proposition}[Bilinear orthogonality]\label{prop:bilinear}
Assume $P$ has distinct zeros. For $\xi_i\ne\xi_k$,
\begin{equation}\label{eq:bilinear}
 \sum_{j=0}^m C_{ji}C_{jk}=0 .
\end{equation}
If the critical points are also pairwise distinct, then
\begin{equation}\label{eq:bilinear-diagonal}
 C^\top C=\operatorname{diag}\left(-\frac{P''(\xi_i)}{P(\xi_i)}\right)_{i=1}^m .
\end{equation}
\end{proposition}
\begin{proof}
Sum $C_{ji}C_{jk}=(C_{ji}-C_{jk})/(\xi_i-\xi_k)$ over $j$ and use
\eqref{eq:columnzero}. For the diagonal entries, differentiate
$P'(z)/P(z)=\sum_j(z-z_j)^{-1}$ and evaluate at $\xi_i$.
\end{proof}

The product $C^\top C$ in \eqref{eq:bilinear-diagonal} uses no complex conjugation. For real zeros
this is precisely the orthogonality needed to pass from the column
estimates to a bound on every row.

\clearpage
\begin{proposition}[Quadratic row bound for collinear zeros]\label{prop:realrow}
If the zeros of $P$ lie on a line, with repetitions allowed, then
$S_2(P)T_2(P,a)\ge1$ at every simple zero $a$.
\end{proposition}
\begin{proof}
By similarity invariance we may take the zeros to be real. First assume
they are distinct. By interlacing, the critical points are also real and
distinct. Write $c_i$ for column $i$ of $C$ and put
$d_i=c_i^\top c_i=\sum_j C_{ji}^2$.
By \eqref{eq:columnzero} and \eqref{eq:bilinear}, the $m=n-1$ vectors
$c_i/\sqrt{d_i}$ form an orthonormal basis of $\mathbf1_n^\perp$ in
$\mathbb R^n$. The orthogonal projection onto this space is
\[
 \sum_{i=1}^m\frac{c_ic_i^\top}{d_i}
 =I_n-\frac1n\mathbf1_n\mathbf1_n^\top .
\]
Taking its $j$th diagonal entry gives
\begin{equation}\label{eq:realprojection}
 \boxed{\sum_{i=1}^m\frac{C_{ji}^2}{d_i}=\frac mn.}
\end{equation}
Now \eqref{eq:columnnorm} with $p=q=2$ gives $d_i\ge n/S_2(P)^2$. Thus
\[
 \frac mn\le\frac{S_2(P)^2}{n}\sum_{i=1}^m C_{ji}^2
 =\frac mn S_2(P)^2 T_2(P,z_j)^2 .
\]
For repeated unmarked zeros, keep the simple mark fixed and approximate
the other zeros by distinct real points avoiding the mark. The critical
multiset varies continuously and the limiting derivative is nonzero at
the mark, so the inequality passes to the limit.
\end{proof}

\paragraph{Connection with variance loss.}
At minimum relative loss, the zeros are collinear
(Proposition~\ref{prop:extremal-loss}). For distinct zeros the normalised
columns then form an orthonormal basis of the centred subspace after
rotation. At maximum loss, the zeros form a regular polygon and all
critical points equal $c_P$. Every column equals
$((z_j-c_P)^{-1})_{j=0}^m$, so $C$ has rank one and every row attains
equality. For general complex configurations the bilinear identity
\eqref{eq:bilinear} need not give Hermitian orthogonality. The projection
argument for \eqref{eq:realprojection} therefore does not extend directly.

\clearpage
\section{H\"older duality and the two endpoints}\label{sec:duality}

\subsection{A common dual pairing for all conjugate exponents}

Fix a simple zero $a$ and conjugate exponents $p,q$. Choose any centre
$c$ attaining $S_q(P)$. Use the coupling of Proposition~\ref{prop:coupling}
and put
\[
 A=a-c,\qquad U=c-Z,\qquad X=(a-\xi)^{-1},\qquad \mu=\E X .
\]
Thus $\|U\|_q=S_q$ and $\|X\|_p=T_p$. The centre $c$ may change with $q$.

\paragraph{The fundamental pairing.}
Since $X$ is a function of $\xi$, conditional orthogonality
\eqref{eq:orthogonal} gives
\begin{equation}\label{eq:pair}
 \boxed{\E[UX]=\E[(c-\xi)X]=\E[1-AX]=1-A\mu.}
\end{equation}
The pairing is bilinear, with no complex conjugation. H\"older's
inequality gives
\begin{equation}\label{eq:pair-bound}
 |1-A\mu|\le S_qT_p .
\end{equation}
Applying H\"older after conditioning yields the more detailed estimate
\begin{equation}\label{eq:holder}
 |1-A\mu|\le\E|1-AX|\le\|\xi-c\|_qT_p\le\|Z-c\|_qT_p.
\end{equation}
The last step follows from convex order for finite $q$ and convex hull
containment for $q=\infty$. In particular, $S_qT_p\le1$ confines $A\mu$
to the closed unit disk centred at one, or equivalently
$2\R(A\mu)\ge|A\mu|^2$.

\paragraph{The two endpoints.}
At $p=1$, the bound $|\xi-c|\le S_\infty$ leaves the average of
$|X|$. At $p=\infty$, the bound $|X|\le T_\infty$ leaves the average
of $|\xi-c|$, which is at most $S_1$. Compare the estimates in
\cite[(3.6)]{ZT} and \cite[(1.10)--(1.11)]{ZB}. At $p=q=2$ both
factors are quadratic means.

\begin{proposition}[Dual pairing decomposition]\label{prop:young}
Let $a$ be a simple zero, $p,q$ conjugate exponents and $c$ a centre
attaining $S_q(P)$. For any coupling satisfying \eqref{eq:mart}, put
$\mathcal R_p=S_qT_p-\R\E[UX]$. Then
\begin{equation}\label{eq:remainder}
 \boxed{S_qT_p=1-\R(A\mu)+\mathcal R_p,\qquad \mathcal R_p\ge0.}
\end{equation}
For $1<p<\infty$, put $u=U/S_q$ and $x=X/T_p$. Then
\begin{equation}\label{eq:young}
 \mathcal R_p=S_qT_p\,\E\left[
 \frac{|u|^q}{q}+\frac{|x|^p}{p}-\R(ux)\right].
\end{equation}
At the endpoints, with $c$ chosen for the corresponding root norm,
\begin{align}
 \mathcal R_1&=\E[S_\infty|X|-\R(UX)],\label{eq:remainder-one}\\
 \mathcal R_\infty&=\E[T_\infty|U|-\R(UX)].\label{eq:remainder-infty}
\end{align}
Each integrand is pointwise nonnegative.
\end{proposition}
\begin{proof}
Take real parts in \eqref{eq:pair}. For interior exponents use
$\E|u|^q=\E|x|^p=1$ and Young's inequality
$\R(ux)\le|u||x|\le|u|^q/q+|x|^p/p$.
At $p=1$ use $\E|X|=T_1$ and $|U|\le S_\infty$.
At $p=\infty$ use $\E|U|=S_1$ and $|X|\le T_\infty$.
\end{proof}

\clearpage
\paragraph{The quadratic remainder and the loss of variance.}
When $p=q=2$, the centre is $c_P$ and the integrand in
\eqref{eq:young} is a squared distance divided by two. In particular,
\begin{equation}\label{eq:quadratic-remainder}
 \boxed{\mathcal R_2=\frac{S_2T_2}{2}
 \E\left|\frac{U}{S_2}-\frac{\overline X}{T_2}\right|^2.}
\end{equation}
The conjugate appears because the cross term in the square is
$-2\R(UX)/(S_2T_2)$. Write $U=(\xi-Z)+(c_P-\xi)$.
The first summand has conditional mean zero given $\xi$, whereas
$c_P-\xi$ and $X$ are functions of $\xi$. The mixed term therefore
vanishes in expectation, giving
\begin{equation}\label{eq:decomp}
 \mathcal R_2=
 \frac{T_2}{2S_2}\E|Z-\xi|^2+
 \frac{S_2T_2}{2}\E\left|\frac{c_P-\xi}{S_2}
                         -\frac{\overline X}{T_2}\right|^2 .
\end{equation}
The first term measures the global variance loss. The second depends on
the choice of mark through the reciprocal displacements. Substituting
\eqref{eq:displacement} from Proposition~\ref{prop:exactloss} gives
\begin{equation}\label{eq:remainder-schur}
 \mathcal R_2=
 \frac{S_2T_2}{2m}\left(1+\frac{\|N\|_F^2}{S_2^2}\right)
 +\frac{S_2T_2}{2}\E\left|\frac{c_P-\xi}{S_2}
                         -\frac{\overline X}{T_2}\right|^2 .
\end{equation}
Thus, with $\mathcal L(P)$ as in Section~\ref{sec:variance},
\begin{equation}\label{eq:remainder-lower}
 \boxed{\mathcal R_2\ge\frac{S_2T_2}{2}\mathcal L(P)
                     \ge\frac{S_2T_2}{2m}.}
\end{equation}

\paragraph{What remains to prove.}
For every conjugate pair, \eqref{eq:remainder} gives the equivalence
\[
 \boxed{S_qT_p\ge1\quad\Longleftrightarrow\quad
        \mathcal R_p\ge\R(A\mu).}
\]
When $\R(A\mu)\le0$ the conclusion follows immediately. In particular,
a simple mark at an optimal centre satisfies the conjectured bound for
that exponent. When $\R(A\mu)>0$, nonnegativity of the remainder alone
does not settle the question.

For example, take $P(z)=z^n-1$ and any zero $a$. Choose $c=0$, which
minimises every root norm. Then $\xi=0$, $X=\bar a$, $A\mu=1$ and
$S_q=T_p=1$. Hence $\E[UX]=0$ and $\mathcal R_p=1$.
At the quadratic exponent the two terms of \eqref{eq:decomp} each
contribute $1/2$. Even at equality in the main theorem, the bound from
variance loss alone accounts for only half the required remainder.
The next subsection develops a further constraint using the polynomial
identities of Section~\ref{sec:reciprocal}.

\clearpage
\subsection{A unified differential identity for the endpoint proofs}\label{sec:unified}

The endpoint proofs also share an algebraic cancellation. Recall from
Section~\ref{sec:reciprocal} that $H(t)=\prod_{i=1}^m(1-tX_i)$,
$J(t)=\int_0^t H(v)\,dv$ and $\mu=m^{-1}\sum_iX_i$. Write
\[
 H_i(t)=\prod_{k\ne i}(1-tX_k),\qquad
 H_{ij}(t)=\prod_{k\notin\{i,j\}}(1-tX_k).
\]
For $\kappa\in\C$ define
\begin{equation}\label{eq:auxiliary}
 \boxed{L_\kappa(t)=(1-\kappa t)H(t)+(\kappa+m\mu)J(t).}
\end{equation}
This is the auxiliary function in Zhang's proof of Borcea's conjecture
\cite[(1.3)--(1.4)]{ZB} with $t_0=0$, allowing complex $\kappa$ in the
polynomial identity. The coefficient of $J$ ensures $L_\kappa'(0)=0$,
since $H'(0)=-m\mu$. We also have $L_\kappa(0)=1$.

\begin{proposition}[Unified differential identity]\label{prop:auxiliary}
For any complex list $X_1,\ldots,X_m$ with $m\ge1$, define
$H,H_i,J,\mu$ as above and $L_\kappa$ by \eqref{eq:auxiliary}.
For all $\kappa,t\in\C$,
\begin{equation}\label{eq:aux}
 \boxed{L_\kappa'(t)=-t\sum_{i=1}^m X_i(X_i-\kappa)H_i(t).}
\end{equation}
\end{proposition}
\begin{proof}
Since $J'=H$, differentiation gives
$L_\kappa'=m\mu H+(1-\kappa t)H'$.
Substitute $m\mu H=\sum_i X_i(1-tX_i)H_i$ and
$H'=-\sum_i X_iH_i$, then collect the coefficients of $H_i$.
\end{proof}

\paragraph{The uncentred identity.}
Taking $\kappa=0$ gives
\begin{equation}\label{eq:uncentred-identity}
 [H(t)+m\mu J(t)]'=-t\sum_iX_i^2H_i(t).
\end{equation}
Since $\sum_i|X_i|^2=mT_2^2$, we have
\[
 |L_0'(t)|\le m|t|T_2^2\max_i|H_i(t)|.
\]

\paragraph{The centred identity.}
Taking $\kappa=\mu$ gives $\kappa+m\mu=n\mu$. We recover Zhang's
centred identity from the proof of the Tang--Zhang conjecture
\cite[Lemma~4.1]{ZT},
\begin{equation}\label{eq:centered-identity}
 \boxed{[(1-t\mu)H(t)+n\mu J(t)]'
    =-\frac{t}{m}\sum_{i<j}(X_i-X_j)^2H_{ij}(t).}
\end{equation}
Indeed, symmetrising the sum in \eqref{eq:aux} gives
\[
 \sum_i X_i(X_i-\mu)H_i
 =\frac1m\sum_{i<j}(X_i-X_j)(X_iH_i-X_jH_j),
\]
and $X_iH_i-X_jH_j=(X_i-X_j)H_{ij}$.
Using $\sum_{i<j}|X_i-X_j|^2=m^2\Var(X)$ yields, for $m\ge2$,
\begin{equation}\label{eq:centred-bound}
 \boxed{|L_\mu'(t)|\le m|t|\Var(X)\max_{i<j}|H_{ij}(t)|.}
\end{equation}
Centring replaces the second absolute moment by the variance, at the
cost of omitting one more factor from each product. The variance becomes
small when the reciprocal displacements concentrate about their mean.

\clearpage
\paragraph{The role of the free parameter.}
Subtracting the two instances of \eqref{eq:auxiliary} gives
$L_\kappa-L_\mu=(\kappa-\mu)(J-tH)$. Since $J'=H$,
\begin{equation}\label{eq:aux-shift}
 L_\kappa'(t)=L_\mu'(t)+(\mu-\kappa)tH'(t).
\end{equation}
Hence the general derivative splits into two terms,
\begin{equation}\label{eq:aux-decomposition}
 \boxed{L_\kappa'(t)=-\frac{t}{m}\sum_{i<j}(X_i-X_j)^2H_{ij}(t)
                       +(\mu-\kappa)tH'(t).}
\end{equation}
The first depends on pairwise differences. The second records the
displacement of $\kappa$ from $\mu$ and vanishes identically for
$\kappa=\mu$.

\paragraph{Equality and rigidity.}
The centred identity characterises the equality configuration exactly,
\begin{equation}\label{eq:aux-rigid}
 \boxed{(1-\mu t)H(t)+n\mu J(t)\equiv1
        \quad\Longleftrightarrow\quad\Var(X)=0.}
\end{equation}
If $\Var(X)=0$, all differences in \eqref{eq:centered-identity} vanish and
$L_\mu(0)=1$. Conversely, differentiating the identity on the left gives
\[
 (1-\mu t)H'(t)+m\mu H(t)=0 .
\]
The quotient $H(t)/(1-\mu t)^m$ therefore has zero derivative near
$t=0$ and value one there. By polynomial continuation,
$H(t)=(1-\mu t)^m$ everywhere. Hence
$\prod_i(z-X_i)=z^mH(1/z)=(z-\mu)^m$ as polynomials, so every
$X_i=\mu$, including when $\mu=0$.

For the reciprocals at a simple mark, constancy of $L_\mu$ is therefore
equivalent to coincidence of the critical points. Integration gives the
regular polygon in Theorem~\ref{thm:quadratic}.
The converse argument matters because the complex squares in
\eqref{eq:centered-identity} can cancel at an individual value of $t$.

\subsection{What the endpoint information leaves open}\label{sec:limits}

\paragraph{The direction of interpolation.}
Even for a fixed centre, interpolation gives a bound in the wrong direction.
For bounded random variables $R,W$ and conjugate exponents $p,q$,
\begin{equation}\label{eq:endpoint-interpolation}
 \boxed{\|R\|_q\|W\|_p
 \le (\|R\|_\infty\|W\|_1)^{1/p}
       (\|R\|_1\|W\|_\infty)^{1/q}.}
\end{equation}
Indeed, for $1<r<\infty$ use
$\E|R|^r\le\|R\|_\infty^{r-1}\E|R|$ and similarly for $W$.
Lower bounds on the two endpoint products thus give no lower bound
of one on the intermediate product.

\begin{proposition}\label{prop:norm-example}
Let $R$ be a bounded, almost surely positive random variable that is
not almost surely constant. Put $W=R/(\|R\|_1\|R\|_\infty)$.
For conjugate $p,q$,
\[
 \|R\|_\infty\|W\|_1=\|R\|_1\|W\|_\infty=1,\qquad
 \|R\|_q\|W\|_p<1\quad(1<p<\infty).
\]
\end{proposition}
\begin{proof}
The endpoint equalities follow by scaling. On a set of positive probability
$0<R<\|R\|_\infty$, so the moment estimate above is strict for every
interior exponent. Apply \eqref{eq:endpoint-interpolation}.
\end{proof}
For instance, if $R$ takes the values $1,3$ with equal probabilities, then
$W=R/6$ and $\|R\|_2\|W\|_2=5/6$. In the polynomial problem the optimal
centre may also vary with $q$. We next keep a common optimal centre and
impose the coupling of Section~2.1.

\clearpage
\begin{example}[A coupling satisfying both endpoint bounds]\label{ex:coupling}
Let $Z$ and $\eta$ be uniform on the respective lists
\[
 (-2,-1,1,2),\qquad (-1/2,0,1/2).
\]
These have the sizes of the root and critical lists of a quartic. We use
$\eta$ for a candidate output and define $T_p(a)=\|(a-\eta)^{-1}\|_p$.
Both means vanish, $\Var(Z)=5/2$ and $\Var(\eta)=1/6$.
Thus $\Var(\eta)\le(2/3)\Var(Z)$, as required by \eqref{eq:schoenberg}.

\paragraph{Conditional expectation.}
With rows indexed by $\eta$ and columns by $Z$ in the displayed orders,
let the conditional probabilities of $Z$ given $\eta$ be
\[
 W=\frac1{16}\begin{pmatrix}
 5&6&2&3\\4&4&4&4\\3&2&6&5
 \end{pmatrix}.
\]
Each row sums to one and each column to $3/4$, so the uniform law of
$\eta$ induces the uniform law of $Z$. Moreover,
\[
 W(-2,-1,1,2)^\top=(-1/2,0,1/2)^\top.
\]
Thus $\E[Z\mid\eta]=\eta$, and conditional Jensen gives every convex-order
inequality of Section~2.1.

\paragraph{Row bounds.}
By symmetry and convexity, zero is an optimal centre for every $q$.
Hence $S_1=3/2$, $S_2=\sqrt{5/2}$ and $S_\infty=2$. The absolute
reciprocals for $a=2$ are $2/5,1/2,2/3$ and for $a=1$ they are
$2/3,1,2$. Reflection gives the other two rows.
\begin{center}
\begin{tabular}{@{}cccc@{}}
\toprule
Mark $a$ & $S_\infty T_1(a)$ & $S_1T_\infty(a)$ & $S_2^2T_2(a)^2$\\\midrule
$\pm2$ & $47/45$ & $1$ & $769/1080$\\
$\pm1$ & $22/9$ & $3$ & $245/54$\\
\bottomrule
\end{tabular}
\end{center}
Both endpoint inequalities hold at every mark, yet the quadratic
inequality fails at $a=\pm2$.

\paragraph{Column bounds.}
For fixed $b=0$ or $b=\pm1/2$, the mean of $|Z-b|^{-1}$ is
$3/4$ or $14/15$, respectively. Monotonicity of probability norms gives
\[
 S_q\|(Z-b)^{-1}\|_p
 \ge S_1\,\E|Z-b|^{-1}\ge\frac98>1 .
\]
Thus every column satisfies the norm bound for every conjugate pair.
\end{example}

\paragraph{Which constraints are missing?}
The polynomial with the given zeros is
$P(z)=(z^2-1)(z^2-4)$. Its derivative $4z^3-10z$ has zeros
$0,\pm\sqrt{5/2}$. The candidate output fails the equality condition
in Proposition~\ref{prop:extremal-loss} for collinear zeros. It also
violates \eqref{eq:columnzero}, since
$\sum_j(z_j-1/2)^{-1}=8/5$.
The example separates the column norm bounds from the exact algebraic
identities. In the optimisation problem below, the critical list is
determined by the polynomial throughout.

\clearpage
\section{The quadratic minimisation problem}\label{sec:opt}

\subsection{Equivalent optimisation formulations}\label{sec:scales}
Fix $n=m+1\ge2$ and conjugate $p,q$. Let $\mathcal M_{m,p}$ be the
infimum of $S_q(P)T_p(P,a)$ over polynomials of degree $n$ with a
simple marked zero $a$. The regular polygon gives $\mathcal M_{m,p}\le1$.
Conjecture~\ref{conj:dual} asserts that $\mathcal M_{m,p}=1$.

\begin{proposition}[Equivalence of normalisations]\label{prop:scales}
Fix $m\ge1$ and conjugate exponents $p,q\in[1,\infty]$.
Over degree-$(m+1)$ polynomials $P$ with a simple marked zero $a$,
\begin{equation}\label{eq:scales}
 \boxed{\mathcal M_{m,p}=\inf_{S_q(P)=1}T_p(P,a)
                        =\inf_{T_p(P,a)=1}S_q(P).}
\end{equation}
\end{proposition}
\begin{proof}
Both factors are finite and positive at a simple mark. Dilating all
zeros by $\lambda>0$ multiplies $S_q$ by $\lambda$ and divides $T_p$
by $\lambda$. Choosing $\lambda=1/S_q$ or $\lambda=T_p$ puts the
configuration on the respective constraint set and preserves the product.
\end{proof}

\paragraph{Formulation I. Unit root variance.}
For $p=q=2$ translate the centroid to zero and rotate the mark to
$a=z_0\ge0$. The first constrained problem is
\begin{equation}\label{eq:roots-program}
 \boxed{\begin{aligned}
 \min_{a,z_1,\ldots,z_m}\quad&
 \left(\frac1m\sum_{i=1}^m|a-\xi_i|^{-2}\right)^{1/2}\\
 \text{subject to}\quad&
 \sum_{j=1}^m z_j=-a,\qquad
 \sum_{j=1}^m|z_j|^2=n-a^2,\qquad a\ge0 .
 \end{aligned}}
\end{equation}
Here $\xi_i$ are the critical points of $(z-a)\prod_{j=1}^m(z-z_j)$.
The closed constraint set is compact. Give repeated marks cost $+\infty$.
The cost is continuous at simple marks and diverges as a mark becomes
multiple, by continuity of the critical multiset. Thus the minimum is
attained. Fixing $a$ in this formulation gives the profiles studied below.

\paragraph{Formulation II. Unit reciprocal second moment.}
Translate the mark to zero. Given $X=(X_1,\ldots,X_m)$ with every $X_i\ne0$,
set
\begin{equation}\label{eq:reconstruct}
 \boxed{P_X(z)=n\int_0^z\prod_{i=1}^m\left(v+\frac1{X_i}\right)\,dv.}
\end{equation}
This is monic of degree $n$, with critical points $-1/X_i$ and a simple
zero at zero since $P_X'(0)=n/\prod_i X_i$. Conversely every monic
polynomial with a simple zero at zero is recovered in this way, uniquely
up to permutation of the $X_i$. The leading coefficient fixes the
derivative's scale and the mark fixes the integration constant. Hence
the second constrained problem is
\begin{equation}\label{eq:reciprocal-program}
 \boxed{\min_{X\in(\C\setminus\{0\})^m}
 \quad S_2(P_X)\qquad
 \text{subject to}\quad \frac1m\sum_{i=1}^m|X_i|^2=1.}
\end{equation}
To attain the minimum in \eqref{eq:reciprocal-program}, rescale a minimiser
of \eqref{eq:roots-program} by its value of $T_2$ and translate the mark to zero.
Proposition~\ref{prop:scales} shows that the two minima agree.

The centroid is $c_{P_X}=-m^{-1}\sum_i X_i^{-1}$ by Section~2.1.
A constant list $X_i=e^{\ii\theta}$ gives
$P_X(z)=(z+e^{-\ii\theta})^n-e^{-n\ii\theta}$. These and only these
lists on the constraint sphere give regular polygons.

\clearpage
\begin{proposition}[Correspondence of minimisers]\label{prop:local-equivalence}
Fix $m\ge1$ and conjugate exponents $p,q$. On indexed lists of
$m+1$ zeros with a simple mark $z_0$ free to vary, the two
normalisations in \eqref{eq:scales} preserve both global and local minima.
\end{proposition}
\begin{proof}
Represent a configuration by its indexed list $\boldsymbol z$ with
simple mark $z_0$. On the sets $\mathcal A=\{S_q=1\}$ and
$\mathcal B=\{T_p=1\}$, respectively, use
\[
 \mathcal F(\boldsymbol z)=T_p(\boldsymbol z)\boldsymbol z,\qquad
 \mathcal G(\boldsymbol z)=\boldsymbol z/S_q(\boldsymbol z).
\]
The scaling laws make these maps inverse to one another. The distance
$S_q$ to the space of constant lists is continuous, as is $T_p$ at
every simple mark, even if some critical points coincide. Thus $\mathcal F$
is a homeomorphism and $S_q(\mathcal F(\boldsymbol z))=T_p(\boldsymbol z)$
on $\mathcal A$. This proves the assertion.
\end{proof}

Both maps commute with permutations of the unmarked zeros. They therefore
descend to unordered configurations. The two choices of origin above
are related by continuous translations, and \eqref{eq:reconstruct}
and differentiation give continuous inverse maps on the corresponding
multisets. A prescribed nonzero distance of the mark from the centroid,
however, changes under dilation. The proposition does not identify
the two problems at the same fixed radius. The correspondence is on the
full spaces, or modulo rotations. In particular, when the mark is at
the centroid one need not choose an angle for it.

\subsection{A variational representation of \texorpdfstring{$T_p$}{Tp}}\label{sec:weights}

Average uniformly over the $m$ critical entries. A feasible weight
vector $w$ assigns probability $w_i/m$ to entry $i$.

\begin{proposition}[Optimal weights]\label{prop:weights}
Let $a$ be a simple zero of $P$ and put $d_i=|a-\xi_i|>0$.
For conjugate exponents $p,q$,
\begin{equation}\label{eq:weight}
 \boxed{T_p(P,a)^{-1}=\min_{w_i\ge0,\ \E w=1}\|wd\|_q.}
\end{equation}
For $p<\infty$ the unique minimiser is $w_i^*=d_i^{-p}/\E d^{-p}$.
For $p=\infty$ the minimisers are exactly the feasible weights supported
on the nearest critical points.
\end{proposition}
\begin{proof}
H\"older gives $1=\E[(wd)d^{-1}]\le\|wd\|_q T_p$.
For $1<p<\infty$ equality requires $(w_i d_i)^q$ proportional to
$d_i^{-p}$, which gives the stated weights after normalisation.
For $p=1$, equality requires every $w_id_i$ to equal its maximum,
since every $d_i^{-1}$ is positive. For $p=\infty$, the objective
$\E[wd]$ is an average of distances under the assigned probabilities,
so its minimum is $\min_i d_i$.
\end{proof}

For $p=2$ the excess for any feasible choice has a simple formula.
\begin{equation}\label{eq:weight-gap}
 \E[w^2d^2]=T_2^{-2}+\E[(w-w^*)^2d^2].
\end{equation}
Indeed $w_i^*d_i^2=T_2^{-2}$, so the cross term vanishes by
$\E(w-w^*)=0$. Thus to prove the quadratic bound at a mark it suffices
to exhibit feasible weights with $\E[w^2d^2]\le S_2^2$. More generally,
Conjecture~\ref{conj:dual} asks for $\|wd\|_q\le S_q$ at each mark.
The value of this reformulation is that a feasible choice can prove
the bound without first computing the optimal weights. Section~\ref{sec:questions}
gives a complementary problem on the root list.

\paragraph{Example.}
For $P(z)=z(z-1)^m$ at $a=0$, the distances are $1/n$ once and $1$
with multiplicity $m-1$. The probability assigned to the closest entry
is $n^p/(n^p+m-1)$ for finite $p$. The formula interpolates between
$n/(2m)$ at $p=1$ and concentration on that entry as $p\to\infty$.

\clearpage
\subsection{The marked radius and its endpoint values}\label{sec:profile}
For $m\ge2$ let $\Phi_m(r)$ be the minimum in \eqref{eq:roots-program}
at $a=r$. The unmarked roots satisfy
\begin{equation}\label{eq:radius}
 \sum_{j=1}^m(z_j+r/m)=0,\qquad
 \sum_{j=1}^m|z_j+r/m|^2=n(1-r^2/m).
\end{equation}
Thus $0\le r\le\sqrt m$. Every such radius occurs. For $r<\sqrt m$
take the unmarked roots to be a regular $m$-gon about $-r/m$ with the
required radius, rotating to avoid the mark. At $r=\sqrt m$ all
unmarked roots equal $-1/\sqrt m$. The compactness argument of
Section~\ref{sec:scales} applies at every radius. Theorem~\ref{thm:quadratic}
amounts to proving $\Phi_m(r)\ge1$ and identifying all minimisers
of value one. We can compute both endpoint values independently.

\paragraph{A mark at the centroid.}
At $r=0$, the product law \eqref{eq:geometric-reciprocal} and AM--GM give
\[
 T_2\ge \left(\prod_i|X_i|\right)^{1/m}
 =n^{1/m}\left(\prod_{j=1}^m |z_j|\right)^{-1/m}
 \ge n^{1/m}\sqrt{m/n}.
\]
The polynomial $z(z^m-(n/m)^{m/2})$ attains both bounds since the
unmarked roots have equal moduli and so do the critical points. Hence
\begin{equation}\label{eq:origin}
 \boxed{\Phi_m(0)=n^{1/m}\sqrt{m/n}.}
\end{equation}
This exceeds one because $(1+1/m)^m<e<n^2$. Its logarithm satisfies
\[
 \log\Phi_m(0)=\frac{\log n-1/2}{m}+O(m^{-2}).
\]
A positive gap uniform in degree is therefore impossible even at the
centroid, a full unit from the equality radius.

\paragraph{The largest admissible mark.}
At $r=\sqrt m$ the distance to each unmarked zero is $d=n/\sqrt m$.
The configuration is similar to the two-site example in Section~1.1.
Its critical distances from the mark are $d/n$ once
and $d$ with multiplicity $m-1$, giving
\begin{equation}\label{eq:outer-radius}
 \boxed{\Phi_m(\sqrt m)^2=\frac{n^2+m-1}{md^2}
 =1+\frac{n-2}{n^2}.}
\end{equation}
Thus the excess can also tend to zero along a sequence of marks whose
radii grow without bound.

\paragraph{Equality radius.}
At $r=1$ the polynomial $z^n-1$ is feasible and has $T_2=1$.
The remaining task is to exclude a smaller value anywhere in the
admissible interval, as well as any other configuration with value one.
The second normalisation lets us treat all marks at once.

\clearpage
\subsection{An exact profile and a numerical experiment}\label{sec:experiment}
\paragraph{Degree three.}
With $S_2=1$ and the other zeros at $-r/2\pm v$, we have $|v|^2/3=(2-r^2)/4$.
The variable called $r$ in Section~\ref{sec:low-cubic} is $r^2$ here. For each $r$ the two bounds
on the numerator and denominator there are attained simultaneously by
taking $v$ purely imaginary. Substitution gives
\[
 \Phi_2(r)^2=
 \begin{cases}
   2/(1+r^2),&0\le r\le1,\\
   (6r^2-2)/(1+r^2)^2,&1\le r\le\sqrt2.
 \end{cases}
\]
The second branch has derivative $(10-6x)/(1+x)^3$ with respect to
$x=r^2$. Thus the minimum occurs at $r=1$, but the profile changes
direction again at $r=\sqrt{5/3}$.
\begin{center}
\includegraphics[width=.94\linewidth]{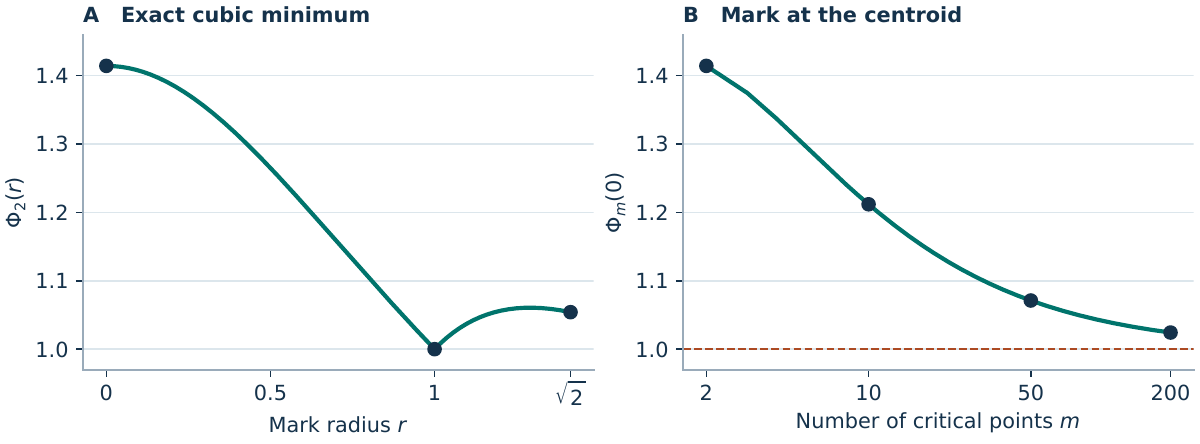}
\par\small\textbf{Figure 1.} Exact minima for cubics and for a mark at the centroid.
\end{center}

\paragraph{Degree nine.} To explore the effect of critical multiplicities, choose $P(1)=0$ and prescribe
\[
 P'(z)=9\big(z+(8-h)t/h\big)^h(z-t)^{8-h},
 \qquad h\in\{5,6,7\}.
\]
The critical points sum to zero, so the roots do too. Integrating
determines $P$ uniquely. For each $h$ we computed $S_2T_2$ on
$1.5\le t\le6$ in steps of $.005$, evaluating $S_2$ from the roots
after factoring out $z-1$ and $T_2$ from the prescribed critical points.
\begin{center}
\includegraphics[width=.94\linewidth]{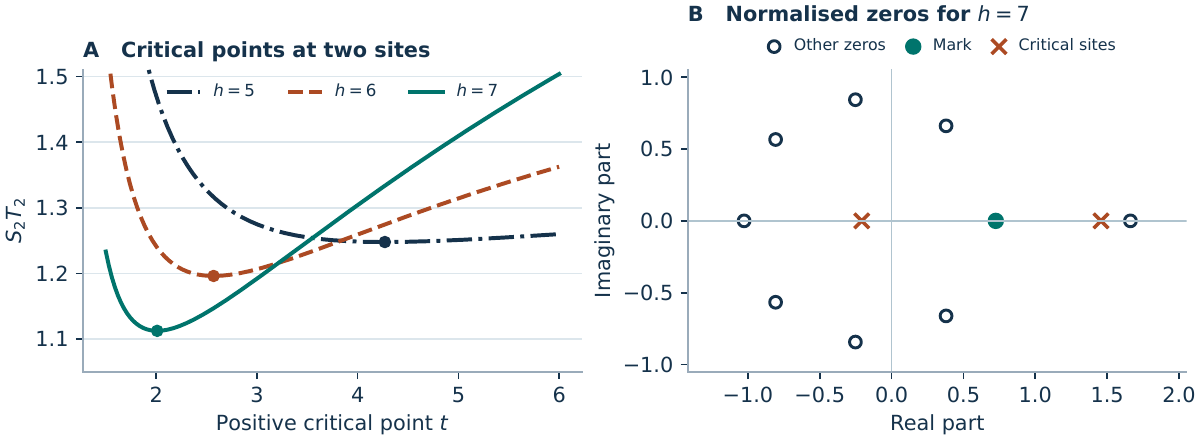}
\par\small\textbf{Figure 2.} A restricted search in degree nine.
Dots mark the least sampled values.\\
The right panel rescales the best sampled configuration for $h=7$ to $S_2=1$.
\end{center}
The least sampled values were approximately $1.248$, $1.196$ and $1.112$
at $t=4.27$, $2.57$ and $2.01$, respectively. These restricted searches
give no classification of local minima in the unrestricted problem.
The proof below allows every multiplicity pattern.

\clearpage
\section{Variance, products and cancellation}\label{sec:estimates}

We now fix a simple mark $a$ but leave the scale free. The aim is to
compare two estimates of the same integral $J(v)$ from
Section~\ref{sec:reciprocal}. The zeros of $P$ give an upper bound on
its modulus. For a lower bound, the phases of the factors of $H=J'$
matter. We first record how differentiation constrains those factors.
Write
\[
 b=a-c_P,\qquad \eta_i=a-\xi_i,\qquad X_i=1/\eta_i,\qquad
 \mu=\E X,\qquad G=\prod_{i=1}^m|X_i|.
\]
Here $\E$ is the uniform average over the critical list.

\subsection{A covariance constraint}
\begin{proposition}[Centred pairing]\label{prop:covariance}
Let $a$ be a simple zero of $P$ and take $N$ as in
Proposition~\ref{prop:exactloss}. Then
\begin{equation}\label{eq:disk}
 \boxed{|1-b\mu|^2\le
 \left(\frac{m-1}m S_2^2-\frac{\|N\|_F^2}{m}\right)
                         (T_2^2-|\mu|^2).}
\end{equation}
\end{proposition}
\begin{proof}
Since $\E\eta=b$ and $\eta_i X_i=1$,
\[
 1-b\mu=\E[(\eta-b)(X-\mu)].
\]
Cauchy--Schwarz bounds the squared modulus by
$\Var(\eta)\Var(X)$. Substitute $\Var(\eta)=\Var(\xi)$ from
\eqref{eq:schur} and $\Var(X)=T_2^2-|\mu|^2$.
\end{proof}
At $p=q=2$, \eqref{eq:holder} already bounds $|1-b\mu|$ by
$\sqrt{\Var(\xi)}\,T_2$. Centring the second factor makes the bound
vanish when the reciprocals coincide. More generally \eqref{eq:disk}
confines $b\mu$ to a disk about one whose radius tends to zero with
$\Var(X)$ at fixed root variance.

\subsection{Two geometric means for one primitive}
\begin{proposition}[Product bounds]\label{prop:geomeans}
For a simple zero $a$ and $v\in\C$ put $M_v=S_2^2+|b-v|^2$. Then
\begin{align}
 n|J(v)|&\le G M_v^{n/2},\label{eq:allroots}\\
 n|F(v)|&\le G\left(\frac{nM_v-|v|^2}{m}\right)^{m/2}.
 \label{eq:unmarked}
\end{align}
\end{proposition}
\begin{proof}
Take $P$ monic, so $|P'(a)|=n/G$. The two product representations
of Section~\ref{sec:reciprocal} give
\[
 n|J(v)|=G\prod_{j=0}^m |a-v-z_j|,\qquad
 n|F(v)|=G\prod_{j=1}^m |a-v-z_j|.
\]
The mean of the $n$ squared distances from $a-v$ to the zeros is $M_v$,
by expanding about $c_P$. Removing the marked term subtracts $|v|^2$
from their sum. Apply AM--GM to each list of squared distances.
\end{proof}
At the centroid ($v=b$) and the mark ($v=0$), respectively, we obtain
\begin{equation}\label{eq:twoends}
 n|J(b)|\le G S_2^n,\qquad
 n\le G\left(\frac{n(S_2^2+|b|^2)}m\right)^{m/2}.
\end{equation}
The first bound controls the integral to the centroid. The second gives
a lower bound on $G$ because $F(0)=1$. AM--GM on the squared reciprocal
moduli gives the complementary upper bound $G\le T_2^m$.

\clearpage
\subsection{A positive comparison on the segment}
Put $C_i=bX_i$ and let $L(t)=H(tb)$ for $0\le t\le1$. To bound
$J(b)=b\int_0^1L(t)\,dt$ from below in modulus, compare $L$ with
a product of nonnegative linear factors. Define
\[
 r_i=|C_i-1|,\quad \tau_i=r_i+\R(C_i-1),\quad
 g_i(t)=1-t+tr_i,\quad W(t)=\prod_i g_i(t).
\]
The identity $C_i-1=(\xi_i-c_P)X_i$ and Cauchy--Schwarz give
\begin{equation}\label{eq:radial}
 \frac1m\sum_i r_i\le\sqrt{\Var(\xi)}\,T_2
 \le\sqrt{1-1/m}\,S_2T_2 .
\end{equation}
Thus if $S_2T_2\le1$, the sum $\Delta=\sum_i(1-r_i)$ is at least
$m-\sqrt{m(m-1)}=1/(1+\sqrt{1-1/m})\ge1/2$.
Direct expansion gives
\begin{equation}\label{eq:phase}
 g_i(t)^2-|1-tC_i|^2=2t(1-t)\tau_i\ge0 .
\end{equation}
In particular $|L(t)|\le W(t)$. This upper bound becomes useful for
a lower bound on the integral after we separate the first derivative
at the origin from the remainder.

\begin{lemma}[Comparison of the two products]\label{lem:positive-segment}
At any simple zero $a$, put $\Delta=\sum_i(1-r_i)$.
Let $L_i,W_i$ omit factor $i$ from $L,W$, respectively. Then
\begin{equation}\label{eq:positive-segment}
 m|\mu|\,|J(b)|\ge
 \int_0^1\left[\Delta W-2t\sum_i\tau_iW_i
       +t\sum_i|C_i|^2(W_i-|L_i|)\right]dt .
\end{equation}
\end{lemma}
\begin{proof}
The product rule and $L_i=L+tC_iL_i$ give the uncentred identity
\eqref{eq:uncentred-identity} on the segment, in integrated form,
\[
 1-L(1)=m\mu J(b)+\int_0^1 t\sum_i C_i^2L_i(t)\,dt .
\]
Replacing each $C_i$ by $1-r_i$ in the product rule gives
\[
 1-W(1)=\int_0^1\left[\Delta W(t)+t\sum_i(1-r_i)^2 W_i(t)\right]dt.
\]
Since $|L(1)|=W(1)$, taking real parts in the first identity yields
\[
 m|\mu|\,|J(b)|\ge1-W(1)-\int_0^1 t\sum_i|C_i|^2|L_i(t)|\,dt .
\]
Use the second identity and $|C_i|^2-(1-r_i)^2=2\tau_i$.
\end{proof}
The last term in \eqref{eq:positive-segment} is nonnegative by
\eqref{eq:phase}. Section~9 estimates it together with the preceding
negative term to recover part of the loss from the angles.

\subsection{Two expansions of the same derivative}
Expansion about zero gives \eqref{eq:recip}. Expansion about the mean
of the reciprocals gives a different useful identity,
\begin{equation}\label{eq:centred-expansion}
 H(t)=\sum_{j=0}^{m}(-t)^j(1-t\mu)^{m-j}e_j(X-\mu).
\end{equation}
Indeed, choose $j$ factors contributing $-t(X_i-\mu)$ and use
$1-t\mu$ in the others. The linear correction vanishes. For
$D=\Var(X)>0$, each remaining coefficient $e_j(X-\mu)$ is
$D^{j/2}e_j(\delta)$ with $\delta_i=(X_i-\mu)/\sqrt D$.
Section~6 bounds these coefficients and Section~8 integrates the expansion.

\clearpage
\section{Centred complex moments and symmetric sums}\label{sec:moments}
In \eqref{eq:centred-expansion} we reduced the dependence on
the configuration to the coefficients of a list $\delta$ with
$\E\delta=0$ and $\E|\delta|^2=1$. Write $p_j=\sum_i\delta_i^j$ and
$e_j=e_j(\delta_1,\ldots,\delta_m)$. The bounds apply to every such list.

\subsection{A sharp cubic moment inequality}
\begin{theorem}\label{thm:cubic}
For $m\ge4$ and an equally weighted list of $m$ complex observations
with mean zero and mean squared modulus one,
\[
 \left|\E\delta^3\right|\le M_m=\frac{m-2}{\sqrt{m-1}} .
\]
\end{theorem}
\begin{proof}
For the base case $m=4$, write
\[
 \delta=(p+q+r,p-q-r,-p+q-r,-p-q+r)
\]
by taking $p=(\delta_1+\delta_2)/2$, $q=(\delta_1+\delta_3)/2$,
$r=(\delta_1+\delta_4)/2$. Then $|p|^2+|q|^2+|r|^2=1$ and
$\E\delta^3=6pqr$. AM--GM gives the bound $2/\sqrt3$.

Assume the result for $m-1$, where $m\ge5$. Rotate and relabel so that
$\delta_1=h=\max_j|\delta_j|$. Centring and Cauchy--Schwarz give
$h^2\le(m-1)(m-h^2)$, hence $t=h/\sqrt{m-1}\le1$.
When $t<3/4$ the estimate $|\E\delta^3|\le h$ is strict relative
to the proposed bound since $(m-2)/(m-1)\ge3/4$.

For $3/4\le t\le1$ centre the remaining entries by writing
$\delta_j=-h/(m-1)+v_j$ for $j>1$. Then
\[
 \sum_{j>1}v_j=0,\qquad Q:=\sum_{j>1}|v_j|^2=m(1-t^2),
\]
\[
 \sum_j\delta_j^3=
 \left(1-\frac1{(m-1)^2}\right)h^3
 -\frac{3h}{m-1}\sum_{j>1}v_j^2+\sum_{j>1}v_j^3 .
\]
By homogeneity the last sum has modulus at most
$M_{m-1}Q^{3/2}/\sqrt{m-1}$, also valid at $Q=0$.
Bounding the quadratic sum by $Q$ and dividing by
$m(m-2)/\sqrt{m-1}$ gives
\[
 \frac{\sqrt{m-1}}{m-2}|\E\delta^3|
 \le F_m(t):=t^3+\frac{3t(1-t^2)}{m-2}+c_m(1-t^2)^{3/2},
 \quad c_m=\frac{(m-3)\sqrt m}{(m-2)^{3/2}} .
\]
The polynomial part has cubic coefficient $(m-5)/(m-2)\ge0$ and no quadratic
term. The factor $(1-t^2)^{3/2}$ has second derivative
$3(2t^2-1)/\sqrt{1-t^2}$ for $t<1$. Thus $F_m$ is convex on $[3/4,1]$.
We have $F_m(1)=1$, and $7\sqrt{35/3}<24$ gives
\[
 \begin{aligned}
 64F_m(3/4)
 &=27+\frac{63}{m-2}+7\sqrt7\,c_m\\
 &<27+\frac{63}{m-2}+24\frac{m-3}{m-2}
 =51+\frac{39}{m-2}\le64 ,
 \end{aligned}
\]
using $m/(m-2)\le5/3$. The chord therefore lies strictly below one
for every $t<1$. Equality forces $t=1$ and $Q=0$, and substitution
of the resulting configuration gives the claimed value.
\end{proof}

\paragraph{Equality.}
At $m=4$ the three phases are free and the moduli of $p,q,r$ equal
$1/\sqrt3$. For $m\ge5$ the only extremal vector, up to rotation and
permutation, is $(\sqrt{m-1},-1/\sqrt{m-1},\ldots,-1/\sqrt{m-1})$.
Starting at four is essential. The three cube roots of unity have
third moment one, larger than $1/\sqrt2$.

For $m=3$ the sharp bound is one since $\E\delta^3=e_3$ and
$|e_3|\le1$ by AM--GM. Equality requires unit moduli and hence a
rotated equilateral triangle. For $m=2$ the third moment is zero.
\clearpage
\subsection{A reflection and higher coefficient bounds}
\begin{proposition}[First centred coefficients]\label{prop:coeff}
Let $\delta_1,\ldots,\delta_m\in\C$, $m\ge4$, with
$\sum_i\delta_i=0$ and $\sum_i|\delta_i|^2=m$. Then
\begin{equation}\label{eq:coeff}
 |e_2|\le\frac m2,\qquad
 |e_3|\le\frac{m(m-2)}{3\sqrt{m-1}},\qquad
 \boxed{\ |e_4|\le\frac{m(m-2)}8\ } .
\end{equation}
\end{proposition}
\begin{proof}
The identities $2e_2=-p_2$ and $3e_3=p_3$ give the first two estimates
by the triangle inequality and Theorem~\ref{thm:cubic}.
For $e_4$ we use a reflection that preserves the Hermitian norm.
Let $\Pi=I-\mathbf1\mathbf1^\top/m$ and let the $i$th column of the real
matrix $U$ be $(\Pi f_i)\otimes(\Pi f_i)$, where the $f_i$ are the standard
basis vectors. The $(i,j)$ entry of the Gram matrix is $\Pi_{ij}^2$, giving
\[
 U^\top U=(1-2/m)I+\mathbf1\mathbf1^\top/m^2,\qquad
 Q=\frac{U\Pi U^\top}{1-2/m},\qquad Q^\top=Q=Q^2 .
\]
Indeed $\Pi U^\top U\Pi=(1-2/m)\Pi$, giving $Q^2=Q$.
Put $Y=\delta\otimes\delta$. Since $\Pi\delta=\delta$, $U^\top Y=(\delta_i^2)_i$,
and $8e_4=p_2^2-2p_4$. Consequently
\[
 Y^\top(I-2Q)Y=p_2^2-\frac{2(p_4-p_2^2/m)}{1-2/m}
 =\frac{8e_4}{1-2/m}.
\]
Since $Q$ is an orthogonal projection, $I-2Q$ preserves the Hermitian
norm. Cauchy--Schwarz bounds the modulus by $\|Y\|^2=m^2$.
This proves the claim. The bound is sharp for even $m$ by taking equal
numbers of $+1$ and $-1$.
\end{proof}

\paragraph{Fifth and subsequent coefficients.}
For $m\ge5$, let $q_i=|\delta_i|^2$. In $e_5=p_5/5-p_2p_3/6$ the diagonal
coefficient is $1/30$ and all off-diagonal coefficients are $-1/6$.
Separating these terms gives
\[
 |e_5|\le \sum_i q_i\sqrt{q_i}\left(\frac m6-\frac{2q_i}{15}\right)
 \le \frac{m^2}{9}\sqrt{\frac{5m}{12}}.
\]
The factor $\sqrt{q_i}(m/6-2q_i/15)$ is maximal at $q_i=5m/12$.
For $0<j<m$, AM--GM bounds the modulus of
$\prod_i(1+r e^{\ii\theta}\delta_i)$ by $(1+r^2)^{m/2}$, since the mean
of the squared factor moduli is $1+r^2$. Take the $j$th Fourier coefficient $r^j e_j$
and set $r^2=j/(m-j)$ to get
\[
 |e_j|^2\le\frac{m^m}{j^j(m-j)^{m-j}},\qquad |e_m|\le1
\]
where the last inequality follows directly by AM--GM.

\paragraph{A subset estimate.}
For $E_j=e_j/\binom mj$ and $2\le j\le m$ we also have
\[
 |E_j|\le \sqrt{\frac{j-1}{(m-1)(m-j+1)}}\le1 .
\]
Indeed $je_j=-\sum_{|I|=j-1}(\prod_{i\in I}\delta_i)\sum_{i\in I}\delta_i$.
Apply Cauchy--Schwarz. The first sum of squares is at most
$\binom m{j-1}$ by Maclaurin, and the second equals $m\binom{m-2}{j-2}$
since $\sum_i|\delta_i|^2=m$ and
$\sum_{i\ne k}\delta_i\bar\delta_k=-m$. Here Maclaurin follows
also by pairwise averaging the nonnegative squared moduli at fixed sum.
\paragraph{The constants used in Section~11.}
Let $\rho_j^2$ be the least of the applicable upper bounds for $|E_j|^2$.
In particular we divide each bound on $|e_j|^2$ by $\binom mj^2$,
and take $0^0=1$ in the Fourier bound at $j=m$.
Then $|E_j|^2\le\rho_j^2$ with a rational constant for every $j$.

\clearpage
\section{Normalisation and reduction to rigidity}\label{sec:common}

\subsection{Normalising a marked polynomial}
\begin{lemma}[Normalisation and equality]\label{lem:normalisation}
Let $P_0$ have degree $n=m+1\ge2$ and a simple zero $a_0$. Write
$B=S_2(P_0)T_2(P_0,a_0)$. By a similarity, allowing conjugation,
and a change of leading coefficient we obtain a monic $P$ with
zeros $a=z_0,z_1,\ldots,z_m$ and critical points $\xi_i$ such that
\begin{equation*}\tag{N}\label{eq:normalised}
 c_P=0,\quad a\ge0,\quad X_i=(a-\xi_i)^{-1},\quad
 T_2^2=\E|X|^2=1,\quad \sigma^2:=\frac1n\sum_{j=0}^m|z_j|^2=B^2 .
\end{equation*}
Here $a$ is the image of $a_0$, $\mu=\E X=s-\ii y$ with $y\ge0$, and
$D=\Var(X)=1-|\mu|^2$. In these coordinates $D=0$ if and only if $P(z)=z^n-1$.
\end{lemma}
\begin{proof}
Translate by $-c_{P_0}$, dilate by $T_2(P_0,a_0)$ and rotate the mark onto
$[0,\infty)$. Conjugate if necessary and make $P$ monic. Proposition~\ref{prop:scales}
gives \eqref{eq:normalised}. If $D=0$, all $\xi_i$ equal their mean, zero.
Thus $P'(z)=nz^m$, and $T_2=1$ forces $a=1$. Now $P(1)=0$ fixes the
constant. The converse follows by differentiation.
\end{proof}
For $m=1$ we always have $D=0$. For $m\ge2$ we rule out
\begin{equation}\label{eq:bad}
 \boxed{\sigma^2\le1,\qquad T_2=1,\qquad D>0.}
\end{equation}
Put $G=\prod_i|X_i|$ and $V=1-1/m$. In Section~11 we write $z=y^2$.

\subsection{The admissible domain}
Assume \eqref{eq:normalised} and $\sigma^2\le1$ throughout this subsection.
\paragraph{Bounds on the mark and reciprocals.}
For a zero-sum list of length $k$ and mean square $M$, Cauchy--Schwarz
on the other entries bounds each modulus by $\sqrt{(k-1)M}$.
Thus $a\le\sqrt m\,\sigma$ and \eqref{eq:schur} gives
$|\xi_i|\le(m-1)\sigma/\sqrt m$. Hence
\begin{equation}\label{eq:radial-interval}
 L:=\frac{\sqrt m}{2m-1}\le |X_i|\le\sqrt{m-(m-1)L^2}.
\end{equation}
The left inequality uses $|a-\xi_i|\le a+|\xi_i|$ and $\sigma\le1$.
The right one follows by subtracting the other $m-1$ squared moduli
from $m$. This is the radial interval used in the finite comparisons.

\paragraph{Bounds on the mean.}
Equations \eqref{eq:schur} and \eqref{eq:disk} give
\begin{equation}\label{eq:restr}
 \E|\xi|^2\le V\sigma^2,\qquad
 (1-as)^2+a^2y^2=|1-a\mu|^2\le VD<1.
\end{equation}
In particular $a>0$ and $s>0$. Since
$|a-\bar\mu|^2-|1-a\mu|^2=(a^2-1)D$, it follows that
\begin{equation}\label{eq:geom-restr}
 |a-\bar\mu|^2\le(a^2-1/m)D,\qquad y^2\le VD|\mu|^2 .
\end{equation}
For the second bound, minimise $|1-t\mu|^2$ over real $t$.
The minimum $y^2/|\mu|^2$ cannot exceed the value at $a$.

\paragraph{Bounds on the primitive.}
For real $u$ put $C_u(a)=\big((n[1+(a-u)^2]-u^2)/m\big)^{m/2}$.
The base is nonnegative because it bounds the mean squared distance
to the unmarked zeros from $a-u$. Equations \eqref{eq:unmarked}
and \eqref{eq:twoends} imply
\begin{equation}\label{eq:primitive-upper}
 n|F(u)|\le G C_u(a),\qquad n|J(a)|\le G\sigma^n\le G\le1 .
\end{equation}
Taking $u=0$ and using $F(0)=1$ gives $a^2\ge(m/n)n^{2/m}-1$.

Finite decimals are exact rationals unless marked as approximations.
The prefixes U, L and Q refer to Sections~\ref{sec:uniform}, \ref{sec:low}
and~\ref{sec:finite}, respectively.

\clearpage
\section{A uniform neighbourhood of the regular polygon}\label{sec:near}
\begin{proposition}\label{prop:near}
Let $P$ have degree $n=m+1$ with $m\ge6$ and a simple zero $a$.
Use the normalisation with $T_2(P,a)=1$, $c_P=0$ and $a\ge0$
described in Lemma~\ref{lem:normalisation}. If $\sigma^2\le1$ and
$s=\re\E[(a-\xi)^{-1}]\ge .95$, then $D=0$ and the zeros form a regular $n$-gon.
\end{proposition}
The regular polygon has $s=1$. Near this value we compare the upper
bound $nt|F(t)|\le1$ at a single point $t$ with a lower bound
$1+.029D$ there. The main term of the integral supplies the gain.
Two estimates of the remaining coefficients keep the error smaller
than this gain, uniformly in $m$.

\begin{proof}
Assume $D>0$ and put
\[
 t=\min(a,1)>0,\quad w=1-t\mu,\quad R=|1-\mu|,\quad q=.313.
\]
By \eqref{eq:restr} and \eqref{eq:geom-restr}, $|1-a\mu|^2\le VD$
and $y^2\le VD$.
In particular
\[
 D\le.0975<q^2,\qquad y^2\le \frac{V}{1+V}(1-s^2),\qquad
 R^2=(1-s)^2+y^2\le .05^2+.0975/2<.227^2 .
\]
Also $1-s=(D+y^2)/(1+s)\le 2D/1.95$, hence
$R^2\le(.05)(2D/1.95)+D<1.052D$.
If $t=a$ use $|w|\le\sqrt{VD}$, and if $t=1$ use $|w|=R$.
In both cases $|w|\le q$ and $|w|^2\le1.052D$.
For $m=6$, $V=5/6$ gives the better bounds $R<.217$ and $|w|<.286$.

\paragraph{An upper bound on the primitive.}
Use \eqref{eq:primitive-upper} with the unmarked zeros to obtain
\[
 nt|F(t)|\le tG\left(\frac{n[1+(a-t)^2]-t^2}{m}\right)^{m/2}.
\]
For $a\le1$ this is at most one by $G\le1$ and AM--GM on $t^2$ and
$m$ copies of $(n-t^2)/m$.
For $a\ge1$, write $p_i=|X_i|^2$ and $\eta_i=1/X_i$.
The scalar inequality $3(p-1)^2\le(2+4p)(p-1-\log p)$ for $p>0$
follows by differentiation, since the derivative of the difference is
$2(p-1/p-2\log p)$, with derivative $2(1-1/p)^2\ge0$.
The difference and its first derivative vanish at one.
Write $K(p)=p-1-\log p$. Since $\E p_i=1$ and $p_i\eta_i=\overline{X_i}$,
Cauchy--Schwarz gives
\[
 (a-s)^2=(\re\E[(1-p_i)(\eta_i-1)])^2
 \le \E K(p_i)\cdot\E\left[\frac{2+4p_i}{3}|\eta_i-1|^2\right].
\]
Here $\E K(p_i)=-2\log G/m$, $\E|\eta_i-1|^2\le V+(a-1)^2$ and
$\E p_i|\eta_i-1|^2=\E|1-X|^2=2-2s$. Thus
\[
 (a-s)^2\le\frac{-\log G}{m}
 \left[\frac43(V+(a-1)^2)+\frac83(2-2s)\right].
\]
By \eqref{eq:restr}, $a\le(1+q)/.95<1.384$. Thus the bracket is below
$1.8-4/(3m)<2m/n$, where the last comparison reduces to
$3m^2-7m+20>0$. Since $a-s\ge a-1\ge0$, we get
$\log G\le-n(a-1)^2/2$, which offsets the factor
$[1+(n/m)(a-1)^2]^{m/2}$ when $t=1$. In both cases $nt|F(t)|\le1$.

\paragraph{Centred coefficients.}
Put $\delta_i=(X_i-\mu)/\sqrt D$ and $E_j=e_j(\delta)/\binom mj$.
Then
\[
 |E_2|\le\frac1{m-1},\qquad |E_3|\le\frac{2}{(m-1)^{3/2}},\qquad
 |E_4|\le\frac{3}{(m-1)(m-3)} .
\]
These follow by dividing \eqref{eq:coeff} by $\binom mj$.
The subset bound there gives
$|E_5|\le.633$ at $m=6$, and $|E_5|\le.472$ for $m\ge7$.

\clearpage
\paragraph{Two estimates for the same multiplier.}
Let $S_{m,j}(x)=\sum_{k=j}^m\binom kj x^{k-j}$ and
$L_j=t^{j+1}|S_{m,j}(w)|$. Expanding the primitive about $\mu$,
integrating \eqref{eq:centred-expansion} term by term, and using $E_1=0$ gives
\begin{equation}\label{eq:integrated-centred}
 ntF(t)=t\sum_{k=0}^m w^k+
      \sum_{j=2}^m (-1)^j D^{j/2}E_j t^{j+1}S_{m,j}(w).
\end{equation}
In fact the term of order $j$ before integration contains
$\binom mj u^j(1-u+uw)^{m-j}$. Expanding this last power and using
$\int_0^1 u^k(1-u)^{m-k}\,du=1/[n\binom mk]$ gives the multiplier shown.
Since $w=1-t+t(1-\mu)$, the triangle inequality gives
$|w|\le1-t+tR$. Positivity of the coefficients then gives
\[
 L_j\le S_{m,j}(R)\le(1-R)^{-j-1}.
\]
Here the first inequality uses the nonnegative derivative
$\frac{d}{du}[u^{j+1} S_{m,j}(1-u+uR)]=
 (m+1)\binom mj u^j(1-u+uR)^{m-j}$ for $0\le u\le1$.
Second, for $|w|\le b<1$ sum the infinite binomial series \emph{before}
taking absolute values. As $1-w=t\mu$, this gives
\[
 L_j\le .95^{-j-1}+
 \underbrace{(1-b)^{-j-1}-S_{m,j}(b)}_{\text{absolute bound on the discarded tail}} .
\]
Indeed the infinite series is $(1-w)^{-j-1}$, so multiplying by
$t^{j+1}$ and taking moduli gives $|\mu|^{-j-1}$. For the discarded
tail we use $t\le1$. At fixed $j$ and $b$ this bound decreases with $m$.

\paragraph{Uniform error estimate.}
Let $E_*$ denote the sum of the moduli of the terms with $j\ge2$.
For $m=6$ use the second estimate with $b=.286$ at $j=2,3$
and the first with $R\le.217$ for $j\ge4$. This gives, in order,
$L_j\le1.231,1.646,2.792,2.302,1$. Thus
\[
 \frac{E_*}D\le
 \frac{1.231}{5}+\frac{2(1.646)q}{5^{3/2}}
 +.2(2.792)q^2+.633(2.302)q^3+q^4<.448.
\]
For $m\ge7$ the second estimate with $b=.313$ at $m=7$ gives
$L_2\le1.210$, $L_3\le1.537$, $L_4\le2.720$.
Use the first estimate from $j=5$ onwards and sum the geometric tail to obtain
\[
 \frac{E_*}D\le
 \frac{1.210}{6}+\frac{2(1.537)q}{6^{3/2}}+
 .125(2.720)q^2+\frac{q^3}{.773^6}\left(.472+\frac{q}{.773-q}\right)<.467.
\]
\paragraph{The leading term.}
Since $m+1\ge7$ and $|w|\le q$, we have
$|w|^{m+1}\le q^5|w|^2\le1.052q^5D$. Therefore
\[
 t\left|\sum_{k=0}^m w^k\right|=
 \frac{|1-w^{m+1}|}{\sqrt{1-D}}\ge
 (1-1.052q^5D)(1+D/2)\ge1+.496D .
\]
For the last step use $D\le.0975$ to bound
$1/2-1.052q^5(1+D/2)$ from below by $.496$.
Subtracting the error bound $.467D$ gives
$nt|F(t)|\ge1+.029D>1$, contradicting the upper bound.
\end{proof}

\clearpage
\section{An analytic proof for degrees at least 41}\label{sec:uniform}
\begin{proposition}[Rigidity in degrees at least 41]\label{prop:uniform}
Let $P$ be monic of degree $n=m+1\ge41$ with zeros $a=z_0,z_1,\ldots,z_m$
and critical points $\xi_1,\ldots,\xi_m$, counted with multiplicity.
Suppose $a$ is simple. Use the normalisation \eqref{eq:normalised}
with $T_2(P,a)=1$, $c_P=0$ and $a\ge0$ as in Lemma~\ref{lem:normalisation}. If $\sigma^2=n^{-1}\sum_{j=0}^m|z_j|^2\le1$, then
$D=\Var((a-\xi)^{-1})=0$. Consequently $a=1$ and $P(z)=z^n-1$.
\end{proposition}
Suppose $D>0$ and compare the same primitive along two paths.

\subsection{Scaled variables and the ranges of the proof}\label{u:scales}
Write $\alpha=a$, $\chi_i=\xi_i$, $V=1-1/m$ and $c=n/m$. Put
\[
 d_j=\alpha-z_j,\quad\eta_i=\alpha-\xi_i,\quad
 X_i=1/\eta_i,\quad G=\prod_i|X_i|,\quad
 f(v)=\prod_{j=0}^m(v-d_j).
\]
Then $d_0=0$, $f(v)=(-1)^nP(\alpha-v)$ and $\E\eta=\alpha$.
For $\mu=\E X$, \eqref{eq:disk} and \eqref{eq:geom-restr} give
\[
 c_0:=\E|\chi|^2\le V\sigma^2,\qquad |1-\alpha\mu|^2\le c_0 D,\qquad
 |\alpha-\bar\mu|^2\le(\alpha^2-1/m)D. \tag{U1}\label{u-eq:U1}
\]
In particular $\alpha>0$ and $\R\mu>0$.

Use $H,F$ of Section~\ref{sec:reciprocal}. Since $|f'(0)|=n/G$ and
$vF(v)=f(v)/f'(0)$, put $I(v)=n|vF(v)|=G|f(v)|$, $I=I(\alpha)$.
With $M_v=\sigma^2+|v-\alpha|^2$, \eqref{eq:allroots}--\eqref{eq:unmarked} give
\[
 I(v)\le G\min\left\{M_v^{n/2},
 |v|\left(\frac{nM_v-|v|^2}{m}\right)^{m/2}\right\}.
\]
Divide the second bound by $|v|$ and let $v\to0$. The first bound at $\alpha$ then gives
\[
 n/G\le[c(\sigma^2+\alpha^2)]^{m/2},\qquad
 I\le G\sigma^n\le G\le1 .\tag{U2}\label{u-eq:U2}
\]
We use the following scaled parameters, with $Z$ now a nonnegative scalar.
\[
 A=\sqrt m\,\alpha,\quad Z=\sqrt m\,|\mu|,\quad S=\sqrt m\,\R\mu,\quad
 L=\sqrt m\,|\alpha-\bar\mu|,\quad \beta=A/m .
\]
Taking logarithms in \eqref{u-eq:U2} and applying $\log(1+x)\le x$ separately to
$c$ and $1+\alpha^2$ yields $A^2\ge 2\log n-1$, so $A>2.5$.
Lemma~\ref{lem:far-end} gives $\beta<1/\sqrt2$. Each row below
rules out its stated range. Where rows overlap, either suffices.

\begin{center}\small
\begin{tabular}{@{}lll@{}}
\toprule
Range & Comparison & Subsections\\\midrule
$Z\ge3$ & Path through $\bar\mu$ & \ref{u:path}\\
$Z\ge5/2,\ A\ge12.75$ & Long path through $\bar\mu$ & \ref{u:path}\\
$Z\le5/2,\ A\ge12.75$ & Integral in Lemma~\ref{lem:loss} and \eqref{u-eq:U11} & \ref{u:phase}--\ref{u:major}\\
$9/4\le Z\le3,\ A\le12.75$ & Shifted path & \ref{u:shorter}\\
$Z\le9/4,\ 9\le A\le12.75$ & Integral in Lemma~\ref{lem:loss} and \eqref{u-eq:U11} & \ref{u:phase}--\ref{u:major}\\
$Z\le9/4,\ A\le4$ & Initial integral and a chord & \ref{u:unit}, \ref{u:finish}\\
$Z\le9/4,\ 4\le A\le9$ & Initial integral and Lemma~\ref{lem:quadpath} & \ref{u:unit}--\ref{u:finish}\\
\bottomrule
\end{tabular}
\end{center}
\lead{Verifying the constants.}
Finite decimals are rational. For $0\le x<N+2$,
bound $e^x$ below by its Taylor sum through $x^N/N!$ and above by adding
the next term divided by $1-x/(N+2)$. Use reciprocals for negative
arguments. To reproduce the fixed checks run
\texttt{supplement/large/verify.py}.

\clearpage
\subsection{The far endpoint}\label{u:far}
The bound on $\alpha$ from Section~\ref{sec:common} would only give
$\beta\le1$. The following estimate improves this to $\beta<1/\sqrt2$.

\begin{lemma}[Exclusion of distant marks]\label{lem:far-end}
Let $m\ge6$ and let $P$ have degree $m+1$ with zeros
$a,b_1,\ldots,b_m$, counted with multiplicity. Assume $c_P=0$,
$a\ge0$ and $(a^2+\sum_j|b_j|^2)/(m+1)\le1$.
If $a^2\ge m/2$, then $a$ is simple and $T=T_2(P,a)$ satisfies $T^2>1$.
\end{lemma}
\begin{proof}
The symbols in this proof are local to the lemma.
Set $c=(m+1)/m$, $d=ca$, $z_j=(b_j+a/m)/d$ and
$t=\sum|z_j|^2$. Then
\[
 \sum z_j=0,\quad t\le\frac{m-a^2}{ca^2},\quad
 md^2\le\frac{(m+1)^2}{1+ct},\quad |z_j|^2\le R^2=(1-1/m)t<1 ,
\]
where the bound on $t$ uses
$\sum|b_j+a/m|^2=\sum|b_j|^2-a^2/m\le m+1-ca^2$.
Rearranging gives the bound on $md^2$, and the last inequality uses
Cauchy on the other $m-1$ entries. Thus $a-b_j=d(1-z_j)\ne0$ for every $j$, so $a$ is simple. Put $u_j=1/(1-z_j)$. Since $d u_j^{-1}=a-b_j$,
the complex second moment identity \eqref{eq:reciprocal-second} gives
\[
 md^2 T^2\ge\R\sum_i\frac{d^2}{(a-\xi_i)^2}
 =\R\left[\Big(\sum u_j\Big)^2+3\sum u_j^2\right].
\]
Write $w=u-1$, $r=\R w$, $q=\sum r$, $V=\sum|w|^2$ and $F^2=\sum r^2$ with $F\ge0$.
Here $w=z+zw$, so $\sum w=\sum zw$ and Cauchy gives
$|\sum w|^2\le tV$. Use $\R(x^2)=2(\R x)^2-|x|^2$ with $x=\sum w$
and with $x=w_j$ in the expansion to get
\[
 md^2 T^2\ge m^2+3m+2(m+3)q+2q^2+6F^2-(3+t)V.
\]
Now $(1-|z|^2)r\ge\R z-|z|^2$, since the difference is
$2(\R z-|z|^2)^2/|1-z|^2$. Also $(1-|z|^2)|w|^2=|z|^2(1+2r)$.
The first inequality gives $\sum|z_j|^2r_j\le q+t$, and
$r_j\le F$ gives $\sum|z_j|^2r_j\le tF$. Summing the second identity yields
\[
 (1-R^2)V\le t+2\sum|z_j|^2r_j\le\min(3t+2q,t+2tF).
\]
Use $2q\ge(1-R^2)V-3t$ in $2(m+3)q$ and discard $2q^2$.
With $k=((3+t)/(1-R^2)-m-3)_+$, the remaining terms in $F,V$ are
at least $6F^2-k(t+2tF)$. Completing the square gives
\[
 md^2 T^2\ge (m+3)(m-3t)-kt-(kt)^2/6 .
\]

For $a^2\ge m/2$ we have $t\le t_0=m/(m+1)$. The function $k$ of $t$ is nondecreasing and $k(t_0)=m-3/2$.
Replace $k$ by its upper bound. The resulting lower bound on $md^2 T^2$
minus $(m+1)^2/(1+ct)$ is concave in $t$. It equals $m-1$ at zero.
At $t_0$ it is
\[
 \frac{8m^4-12m^3-189m^2-156m-12}{24(m+1)^2}>0
\]
since the numerator has coefficients $24,3192,1323,180,8$ in ascending
powers of $m-6$. Thus $md^2T^2>(m+1)^2/(1+ct)\ge md^2$.
\end{proof}
In particular $\alpha^2<m/2$ under our contradiction hypothesis.
The bound $\beta<.708$ will enter both the complex path estimates and
the estimates on the real segment.

\clearpage
\subsection{The complex segment and the reciprocal mean}\label{u:path}
We exclude $Z\ge3$ for all $A$, and $Z\ge5/2$ for $A\ge12.75$.
As in Tomov's contour for the disk problem \cite{Tomov}, we use
the conjugate reciprocal mean. Here the second moment of the critical
displacements gives the interpolation estimate \eqref{u-eq:U3}.
We reach $b=\bar\mu$ from two directions. Along the first
segment from zero to $b$, the linear term of $H(rb)$ at $r=0$
is $-m|\mu|^2r$. Along the second, from $b$ to $\alpha$, we can exploit
the small endpoint bound \eqref{u-eq:U2}. The estimates on this second segment
will also be used in Section~\ref{u:shorter}.

\subsubsection{Interpolation between two means}
Take $p_i=|X_i|^2$, $b=\bar\mu$, $\ell=\alpha-b$, $v=b+u\ell$ for $0\le u\le1$, and
$g_i=1-u+up_i$. The two centres $b,\alpha$ minimise
$\E[p|\eta-v|^2]$ and $\E|\eta-v|^2$, respectively, since
$\E p=1$, $\E[p\eta]=b$ and $\E\eta=\alpha$. The following identity
holds separately for each entry, with its index suppressed.
\[
 \boxed{\quad
 \frac{|1-vX|^2}{g}
 =(1-u)|1-bX|^2+u|\eta-\alpha|^2
 -\frac{u(1-u)}{g}\left|(p-1)(\eta-b)+\ell\right|^2 .\quad} \tag{U3}\label{u-eq:U3}
\]
To verify it, multiply by $g$ and use $|1-vX|^2=p|\eta-b-u\ell|^2$.
Since $\E |1-bX|^2=D$, AM--GM gives
\[
 |H(v)|\le\left(\prod g_i\right)^{1/2}
 \left[(1-u)D+uV\right]^{m/2}.
\]
We also have $|H(v)|\le(D+u^2|\ell|^2)^{m/2}$ by direct AM--GM.

\paragraph{A bound for the auxiliary product.}
For $q>0$ one has
\[
 (q-1)^2\le(2+4q)(q-1-\log q)/3 .
\]
After multiplication by three the derivative of the right side minus the left is
$2(q-1/q-2\log q)$, of the sign of $q-1$. The gap vanishes at one.
Thus
$\E[(1-g)(\eta-\lambda)]=u\ell$ for any constant $\lambda$.
Since $\E g=1$, the preceding inequality and Cauchy give
\[
 u^2|\ell|^2\le(-\E\log g)\,\E[(2+4g)|\eta-\lambda|^2/3].
\]
Set $k=2u/3$, so $(2+4g)/3=2(1-k+kp)$.
The minimiser of the second factor is $\lambda=(1-k)\alpha+kb$.
Since $\E[p|\eta-b|^2]=D$, completing the square gives the minimum
$2[(1-k)c_0+kD+k(1-k)|\ell|^2]$. We obtain
\[
 \left(\prod g_i\right)^{1/2}\le
 \exp\left(-\frac{u^2 L^2}{4[(1-k)V+kD+k(1-k)|\ell|^2]}\right). \tag{U4}\label{u-eq:U4}
\]
Here the denominator uses $c_0\le V$. At $u=1$ the left side is $G$. Using $4k(1-k)\le1$ then gives
\[
 G\le \exp\left(-\frac{L^2}{4+L^2/m}\right). \tag{U5}\label{u-eq:U5}
\]
Along the segment use $w=uL$. Combining \eqref{u-eq:U3}--\eqref{u-eq:U4} and $1-x\le e^{-x}$ gives
\[
 |H(v)|\le\min\left\{e^{(w^2-Z^2)/2},
 \exp\left(-\frac{(1-u)Z^2+u}2
 -\frac{w^2}{4+(8/3)(1-k)wL/m}\right)\right\}. \tag{U6}\label{u-eq:U6}
\]

In the second exponential we used
$4k(1-k)L^2/m=(8/3)(1-k)wL/m$. The first bound is effective near $b$,
while the second retains decay from the product of the $g_i$ along
the rest of the segment.

\clearpage
\subsubsection{\texorpdfstring{A path through the conjugate mean for $Z\ge4$}{A path through the conjugate mean for Z>=4}}
Suppose $Z\ge4$. By splitting $\int_0^\alpha H$ at $b$ and using
$I=n|\int_0^\alpha H|$, we obtain
\[
 1\le\left|1-n\mu\int_0^b H\right|
   +n|\mu|\left|\int_b^\alpha H\right|+|\mu|I. \tag{U7}\label{u-eq:U7}
\]
On the first segment, rewrite the centred derivative of
Section~\ref{sec:unified}. With $H_i$ omitting factor $i$,
\[
 ((1-v\mu)H)'=-n\mu H-
 \frac{v}{1-v\mu}\sum_i(X_i-\mu)^2 H_i
\]
since $((1-v\mu)H)'+n\mu H=-\sum_i(X_i-\mu)H_i$ and
$(1-v\mu)H_i=H+v(X_i-\mu)H_i$. At $v=rb$, $0\le r\le1$, set
$C(r)=\E|1-vX|^2=1-|\mu|^2r(2-r)$. AM--GM gives
$|H_i|\le[mC/(m-1)]^{(m-1)/2}\le\sqrt e\,C^{(m-1)/2}$.
Also $1-v\mu\ge C(r)\ge D>0$ on this segment. Integrate, using
$|H(b)|\le D^{m/2}$ and $\sum_i|X_i-\mu|^2=mD$, to obtain
\[
 \left|1-n\mu\int_0^b H\right|
 \le D\left[D^{m/2}+\sqrt e\, Z^2\int_0^1r C(r)^{(m-3)/2}\,dr\right]
 \le D\,B(Z) .\tag{U8}\label{u-eq:U8}
\]
To define $B$, use $(m-3)/(2m)\ge37/80$. Replace $r(2-r)$ by its
chord $ab+(2-a-b)r$ on each of the four equal subintervals $[a,b]$
of $[0,1]$ (here $a,b$ are local chord endpoints). With $q=37Z^2/80$ and $h_{ab}=q(2-a-b)$ this gives
\[
 B(Z)= e^{-Z^2/2}+\sqrt e\,Z^2\sum_{[a,b]}e^{-q ab}
 \frac{(1+h_{ab}a)e^{-h_{ab}a}-(1+h_{ab}b)e^{-h_{ab}b}}{h_{ab}^2}.
\]
This function decreases for $Z\ge4$. On the three upper quarters each integrand
including $Z^2$ decreases pointwise. On the first quarter put $x=Z^2$ and
$k=259/320$. The integral including $x$ is
\[
 \frac{1-(1+kx/4)e^{-kx/4}}{k^2x}.
\]
It decreases for $x\ge16$, since $e^y>1+y+y^2$ for $y\ge 4k$,
as follows at $4k$ and then by differentiation.
Substitution gives $B(4)<0.178$.

\paragraph{When $Z\ge4$ and $L\le3.2$.}
Continue to $\alpha$ using $w=uL$. We claim
\[
 n|\mu|\left|\int_b^\alpha H\right|
 \le c Z\int_0^L(D+w^2/m)^{m/2}\,dw<0.29D .
\]
If $D\ge0.5$, use $(D+w^2/m)^{m/2}\le e^{(w^2-Z^2)/2}$ and
$w^2\le3.2w$. This gives at most
$1.025\cdot4\cdot(2/3.2)e^{-8+3.2^2/2}<0.29(0.5)$.
Otherwise $Z^2>20$. Since $\alpha\le1+3.2/\sqrt m<\sqrt3$,
\eqref{u-eq:U1} gives $L^2/m\le3D$. Keep one factor $D+w^2/m\le4D$ and bound the rest
by $e^{-0.475(Z^2-w^2)}$. The result is at most
$4Dc\sqrt{20}\,e^{-0.475(20-3.2^2)}/(0.475\cdot3.2)<0.12D$.

Both bounds use the decrease of $Z e^{-c' Z^2}$ for $2c'Z^2>1$.
Since $I\le1$, \eqref{u-eq:U7} now gives
$1<.468D+\sqrt{1-D}\le1-.032D$, a contradiction.

\clearpage
\subsubsection{The longer segment for \texorpdfstring{$Z\ge4$}{Z at least four}}
Suppose $L>3.2$. By \eqref{u-eq:U1}, $\alpha|\mu|\le1+\sqrt D$ and $d=L/m\le\alpha/\sqrt m\le2/Z$.
Bound the middle term of \eqref{u-eq:U7} by integrating $cZ|H(v)|$ in $w$.
Put $v=b+u(\alpha-b)$, $w=uL$, $k=2u/3$. By \eqref{u-eq:U6} and $d\le1/2$,
\[
 |H(v)|\le\min\left\{e^{(w^2-Z^2)/2},
 \exp\left[-\frac{(1-u)Z^2+u}{2}
             -\frac{w^2}{4+(4/3)(1-k)w}\right]\right\},
\]
so $G\le e^{-R(L)}<0.29$
by \eqref{u-eq:U4} alone, where $R(w)=w^2/(4+4w/3)$.

We split the integral into three parts. For $w\le3$, use the first
exponential and $w^2\le3w$. For $w\ge3$, $u\le2/3$, use the second,
dropping $-u/2$ in its exponent and taking the tangent
$R(w)\ge9/8+9(w-3)/16$. Extending the latter integral to infinity,
these contributions sum to at most
\[
 4c\left[\tfrac23e^{-8+9/2}+\tfrac{16}{9}e^{-8/3-9/8}\right]<0.248
\]
by monotonicity in $Z\ge4$. Finally on $w\ge3$, $u\ge2/3$,
use $k\ge4/9$ and put $P(w)=w^2/(4+20w/27)$. Here $w\ge\max(3,2L/3)$
and $P$ is increasing. Integrate $e^{-(1-u)Z^2/2}$ using
$dw=L\,du$ to bound this last part by
\[
 \frac{2cL}{Z}e^{-1/3-P(\max(3,2L/3))}
 \le\frac{9c}{4}e^{-1/3-P(3)}<0.390 .
\]
Indeed $wP'(w)\ge P(w)>1$ for $w\ge3$, so the maximum is at $L=9/2$.
Since $I\le G$ by \eqref{u-eq:U2}, the contributions in \eqref{u-eq:U7} are now bounded
by $.178D$, $.638$ and $.29\sqrt{1-D}$, respectively. Completing the
square in $\sqrt{1-D}$ gives the contradiction
\[
 1<0.178D+0.638+0.29\sqrt{1-D}
 \le0.178+0.638+\frac{0.29^2}{4\cdot0.178}<1. \qquad\square
\]

\subsubsection{Scaled coordinates and the primitive}\label{u:scaled}
For the next comparisons it is useful to rescale the path. The following
definitions and \eqref{u-eq:UI1} hold throughout the range $m\ge40$. Use the scaled coordinates
$U=\sqrt m\,\mu$, $B=\bar U$, $D_1(z)=H(z/\sqrt m)$ and
$\mathcal J(z)=\sqrt m\,J(z/\sqrt m)=\int_0^zD_1(w)\,dw$,
where $J$ is the primitive of Section~\ref{sec:reciprocal}.
We have $L=|A-B|\le A$ by \eqref{u-eq:U1}. Set
$g_Z(L)=L^2/[4+(8L^2/9-4/3-8Z^2/3)_+/40]$. For complex $z$,
\[
 |\mathcal J(z)|\le \min\left(.155 e^{.513|A-z|^2},
      .04023 |z|e^{|A-z|^2/2}\right)e^{-g_Z(L)}.\tag{UI1}\label{u-eq:UI1}
\]
Here $g_Z(L)\ge L^2/(4+L^2/40)$. Indeed, the denominator in \eqref{u-eq:U4}
at $u=1$ is $4+(8L^2/9-4/3-8Z^2/3)/m$. Replacing the numerator
of the correction by its positive part and $m$ by $40$ therefore
gives $G\le e^{-g_Z(L)}$. Use the two bounds for $\mathcal J(z)=zF(z/\sqrt m)$
in Section~\ref{u:scales}. For the first, $\sqrt m/n<.155$ and
$n/(2m)<.513$. For the second, drop the subtraction inside the
power and use $(1+1/m)^{m/2}/n\le\sqrt e/41<.04023$.

\clearpage
\subsubsection{The initial ray}
For $9/4\le Z\le4$ we first bound $Z|\mathcal J(B)|$ from below. The path to $B$
makes the sum of the rotated reciprocals real and positive. This allows
us to compare the product on that path with the real exponential $e^{-Zx}$.

Put $\omega=B/Z$, $f(x)=D_1(\omega x)$ and take $b=3/2$.
Writing $q_i=\omega X_i/\sqrt m$, we have $\sum q_i=Z$ and
$\sum |q_i|^2=1$. Denote by $f_i$ the product omitting the $i$th factor.
As in \eqref{eq:uncentred-identity} we have
\[
 f'(x)+Zf(x)=-x\sum_i q_i^2 f_i(x),\qquad
 |f_i(x)|\le e^{-Zx}Q(x),
\]
where $Q(x)=e^x$ on $[0,1]$ and $Q(x)=e^{(1+x^2)/2}$ on $[1,b]$.
Indeed $f_i-f=xq_i f_i$, and $\log|1-w|\le-\R w+|w|^2/2$
gives $|f(x)|\le e^{-Zx+x^2/2}$. Omitting a factor adds at most
$x|q_i|-x^2|q_i|^2/2$ to the exponent. This is at most $1/2$,
and at most $x-x^2/2$ if $x\le1$.
Solve the differential equation with $f(0)=1$ to obtain
\[
 f(x)-e^{-Zx}=-\int_0^x e^{-Z(x-t)}t\sum_i q_i^2 f_i(t)\,dt .
\]
Integrating from zero to $b$ and exchanging the integrals gives
\[
 \left|Z\int_0^b f(x)\,dx-(1-e^{-Zb})\right|
 \le\int_0^b x Q(x)e^{-Zx}(1-e^{-Z(b-x)})\,dx .
\]
The subtracted exponential improves the final bound. Set
$C=\int_0^b xQ(x)\,dx-1=\sqrt e(e^{b^2/2}-\sqrt e)$.
Since $\mathcal J(B)=\omega\int_0^Z f(x)\,dx$, continuing to $Z$ yields
\[
 Z|\mathcal J(B)|\ge 1-\int_0^b x Q(x)e^{-Zx}\,dx
 -\left(Z\int_b^Z e^{-Zx+x^2/2}\,dx-Ce^{-Zb}\right).
\]
For $Z\ge a$ put $k=a-(1+b)/2$. Bounding $x^2$ by its chord on $[1,b]$
gives
\[
 \int_0^b xQ(x)e^{-Zx}\,dx\le
 \frac{1-ae^{1-a}}{(a-1)^2}+e^{(1-b)/2}
 \frac{(1+k)e^{-k}-(1+kb)e^{-kb}}{k^2}.
\]
On $[b,Z]$ use the chord of $x^2$ again. For $t>0$, $(1-e^{-t})/t\le1/(1+t/2)$ follows by differentiating $t-2+(2+t)e^{-t}$. This gives
\[
 Z\int_b^Z e^{-Zx+x^2/2}\,dx
 \le e^{-Zb+b^2/2}\frac{Z(Z-b)}{1+(Z-b)^2/4}
 \le e^{-Zb+b^2/2}(2Z-3).
\]
The last inequality reduces to $(Z-b-1)^2\ge0$. By differentiation,
\[
 e^{-Zb}[(2Z-3)e^{b^2/2}-C]
 \le \frac{2e^{b^2/2}}{b}
       \exp\left[-1-\frac b2(3+C e^{-b^2/2})\right]<0.090 .
\]
In particular, for $a\le Z\le4$ the first integral and the resulting
lower bound satisfy
\[
 \begin{array}{c|ccc}
 a&9/4&5/2&3\\ \hline
 \text{First loss less than}&.367&.299&.204\\
 Z|\mathcal J(B)|\text{ greater than}&.543&.611&.706
 \end{array}\tag{UI2}\label{u-eq:UI2}
\]
\clearpage
\subsubsection{\texorpdfstring{Two comparisons for $5/2\le Z\le4$}{Two comparisons for 5/2<= Z<=4}}
We reach $B$ from the opposite direction. To obtain an upper bound
we stop anywhere along the segment to $A$, using \eqref{u-eq:UI1} there and
integrating back to $B$. On $z=B+u(A-B)$ set
$w=uL$ and use \eqref{u-eq:U3}--\eqref{u-eq:U4}, with $h_L=4+L^2/40$, to get
\[
 |D_1(z)|\le
 \exp\left(-\frac{(1-u)Z^2+u}{2}-\frac{w^2}{h_L}\right).
\]

\lead{When $L\le5$ and $3\le Z\le4$.}
Stop at $u=.6$. The integrand with the prefactor $Z$ decreases
with $Z$ up to this stopping point. Discard $w^2/h_L$ and use \eqref{u-eq:UI1}
at the endpoint. Then
\[
 Z|\mathcal J(B)|\le3e^{-4.5} L\frac{e^{2.4}-1}{4}
     +.62e^{(.513\cdot.4^2-1/4.625)L^2}
 \le .084L+\frac{.62}{1+.13L^2}<.70 .
\]
After clearing the denominator the last gap is at least
$.08-.084L+.0364 L^2>0$, since $L^3\le5L^2$ and the discriminant
is negative. This contradicts \eqref{u-eq:UI2}.

\lead{When $L\ge5$ and $5/2\le Z\le4$.}
Continue to $A$. Since
\[
 Ze^{-((1-u)Z^2+u)/2}=(Ze^{-Z^2/2})^{1-u}(Ze^{-1/2})^u
 \le 2.5e^{-3.125+3.1u}
\]
by $\log(4/2.5)+2.625<3.1$, we obtain
\[
 Z|\mathcal J(B)|\le .62e^{-L^2/h_L}+
 2.5e^{-3.125}\int_0^L e^{3.1 w/L-w^2/h_L}\,dw .
\]
The first term is less than $.003$. On $5\le L\le20$ extend the
integral to infinity. It becomes log-convex in $y=1/L$ by H\"older,
since $1/h_L=y^2/(4y^2+1/40)$ is concave there, its second derivative
having the sign of $1/40-12y^2$. Complete the square and use
$\int_{-s}^\infty e^{-x^2}\,dx\le\sqrt\pi/2+s<.887+s$ for $s\ge0$.
The extended second term is therefore at most
\[
 2.5\sqrt{h_L}\,e^{-3.125+s^2}(.887+s),\qquad
 s=3.1\sqrt{h_L}/(2L).
\]
At $L=5,20$ respectively this is below $.573,.527$.

For $L\ge20$ return to \eqref{u-eq:U6}, where $L/m\le A/m<.708$ by the far
endpoint. Replace $w^2/h_L$ in the integral by
\[
 \frac{w^2}{4+1.9w}\ge.45w-.45
\]
using a quadratic with negative discriminant. This bounds the second term by
\[
  2.5e^{-3.125+.45}/(.45-3.1/20)<.585.
\]
Even the largest of these bounds plus $.003$ is below $.611$,
contradicting \eqref{u-eq:UI2}. Thus $3\le Z\le4$ is excluded for every $A$.
For $A\ge12.75$ and $5/2\le Z\le4$ we have $L\ge8.75$, so here the
second comparison alone suffices. Together with the preceding $Z\ge4$
argument, this proves the first two exclusions in Section~\ref{u:scales}. \fin

\clearpage
\subsection{A positive product on the real segment}\label{u:phase}
Assume $m\ge40$ and $Z\le3$. The comparison \eqref{u-eq:U10} below applies to
every $A$. Its role for $A\ge9$ is to obtain a lower bound on $I$
by integrating a positive product along the real segment. We first
show that the endpoint bound in \eqref{u-eq:U2} leaves very little room for $I$.
Indeed $L\ge A-3$ and \eqref{u-eq:U5} give
\[
 I\le G\le \exp\left[-\frac{(A-3)^2}{4+(A-3)^2/m}\right]
 < \frac{1}{1200 A} \qquad (A\ge12.75). \tag{U9}\label{u-eq:U9}
\]
In fact $\beta=A/m<0.708$ by Section~\ref{u:far}, so
\[
 \frac{(A-3)^2}{4+(A-3)^2/m}=\frac{A}{4A/(A-3)^2+\beta}>0.8A>\log(1200A).
\]
The denominator decreases with $A$ at fixed $\beta$ and is below $1.25$
already at $12.75$. The last comparison follows by differentiation from
the same endpoint. On $9\le A\le12.75$ with $Z\le9/4$,
$L\ge6.75$ and $6.75^2/(4+6.75^2/40)>8.8>\log 6000$ give $I<1/6000$.
In this range we keep the factor $Z\sqrt m/n<.36$ in \eqref{u-eq:U10}, yielding
$(Z\sqrt m/n)I<1/(1200A)$.

For the rest of this subsection use the notation of \eqref{eq:phase}
with $b=\alpha$. Set $C_i=\alpha X_i$, $Y_i=C_i-1=X_i\chi_i$, $r_i=|Y_i|$,
$\tau_i=r_i+\R Y_i\ge0$. Use the parameters
\[
 \delta=m-\sum r_i,\quad Q=\sum\tau_i=m\alpha\R\mu-\delta,\quad
 q=Q/A,\qquad K^2=\sum(r_i-1)^2=A^2-2Q.
\]
The identities for $Q$ and $K^2$ use $\sum\R C_i=AS$ and
$|C_i|^2=(r_i-1)^2+2\tau_i$. Hence $0\le q=S-\delta/A\le3-\delta/A$.
Since $r_i=|X_i|\,|\chi_i|$, the squared differences sum to $m+mc_0-2(m-\delta)$. Thus \eqref{u-eq:U1} and Cauchy give
\[
 \sum (|X_i|-|\chi_i|)^2\le2\delta-1,\quad
 m-\delta\le\sqrt{m(m-1)}\,\sigma,\quad \delta\ge1/2 .
\]
The second estimate retains the factor $\sigma$ in the compression bound.

\paragraph{Comparing a complex product with a positive one.}
Write $\mathcal L(t)$ for the product along the path. For $0\le t<1$, use the factors $g_i=1-t+t r_i$ and put
\[
 \mathcal L(t)=H(t\alpha),\quad W(t)=\prod_i g_i,\quad
 J_*=\int_0^1 \mathcal L(t)\,dt,\quad B_*=\int_0^1 W(t)\,dt.
\]
A subscript $i$ omits the corresponding factor. We have
$g_i^2-|1-tC_i|^2=2t(1-t)\tau_i$ and $|\mathcal L_i|\le W_i$.
Apply Lemma~\ref{lem:positive-segment} with $\Delta=\delta$ and
$J(\alpha)=\alpha J_*$. Since $m|\mu|=Z\sqrt m\le n$ and
$W_i=W/g_i$, the estimate becomes
\[
 I=n\alpha|J_*|\ge (Z\sqrt m/n)I=\left|\Big(\sum C_i\Big)J_*\right|
 \ge\int_0^1 W(t)\,\mathcal B(t)\,dt, \tag{U10}\label{u-eq:U10}
\]
\[
 \boxed{\displaystyle
 \mathcal B(t)=\delta-2t\sum_i\frac{\tau_i}{g_i}
 +t\sum_i\frac{|C_i|^2}{g_i}\left(1-\frac{|\mathcal L_i|}{W_i}\right).}
\]
At $t=1$ take the continuous extensions after multiplication by $W$,
using $W/g_i=W_i$ and $W_i(|\mathcal L_i|/W_i)=|\mathcal L_i|$. In the two large-$A$ ranges we will show $\int W\mathcal B\ge0.01 B_*$.
The first term $\delta$ is the margin supplied by the centred variance.
The last term compensates for the negative middle term.

\clearpage
\subsubsection{Two estimates for the weight}
For every $A$, the logarithmic derivative satisfies
\[
 (\log W)'=-\delta-t\sum_i(r_i-1)^2/g_i
 \le-\delta-\frac{tK^2}{1+\rho At},
 \qquad \rho=\max_i |X_i|/\sqrt m,
\]
since $r_i-1\le |C_i|\le\rho A$. Differentiating $t^2/(2+4\rho At/3)$
shows its derivative is at most $t/(1+\rho At)$. Hence
\[
 \log W(t)\le-\delta t-\frac{K^2t^2}{2+4\rho At/3}.
\]
For $A\ge9$ we have $K^2\ge A^2-6A$. The inequality
$\log(1+x)\ge x-x^2/[2(1-t)]$ for $x\ge-t$, $0\le t<1$ follows by integrating
$x/(1+x)$. Thus the first inequality below holds for every $0\le t<1$, and the second on the indicated interval,
\[
 \log W(t)\ge-\delta t-\frac{K^2t^2}{2(1-t)}\ge-1
 \qquad (0\le t\le1/(\delta+K)).
\]

Indeed for $A\ge9$ one has $K^2\ge27$. Thus $t\le1/(\delta+K)$
ensures $t<1/2$, and $K^2t^2/[2(1-t)]\le Kt$. Since $K\le A$ and
$\delta\le3A$,
\[
 B_*\ge\frac{1}{e(\delta+K)}>\frac1{12A},\qquad
 0.01B_*>(Z\sqrt m/n)I \quad\text{in the two ranges above} . \tag{U11}\label{u-eq:U11}
\]
\subsubsection{An upper bound on the largest reciprocal}
For every $A$, the coordinate attaining $\rho$ satisfies
$|\chi_i|\le\alpha+1/|X_i|$. The squared differences above give $|X_i|\le |\chi_i|+\sqrt{2\delta-1}$. Divide by $\sqrt m$ to get
\[
 \rho\le\beta+\sqrt{(2\delta-1)/m}+1/(m\rho). \tag{U12}\label{u-eq:U12}
\]

\subsubsection{Why the same deficit helps on both ranges}
The quantity $\delta$ plays two roles. In \eqref{u-eq:U10} it supplies a positive
term, so a large $\delta$ can absorb a large angular loss. For a small
$\delta$ the same squared differences give a more precise estimate.
Set $w_i=|X_i|^2/m$ and $v_i=r_i/m$. For any complex numbers $h_i$,
Cauchy gives
\[
 \left|\sum_i(w_i-v_i)h_i\right|^2\le
 \frac{2\delta-1}{m}\sum_i w_i|h_i|^2.
\]
Indeed $w_i-v_i=|X_i|(|X_i|-|\chi_i|)/m$.
The $v_i$ depend only on the radii, while the $w_i$ also encode the
angles through $|C_i|^2=(r_i-1)^2+2\tau_i$. Choosing
$h_i=(r_i-1)/A$ in Section~\ref{u:coupled} will therefore control a
combination of a cubic radial moment and a mixed angular moment.

\clearpage
\subsection{A squared bound for the loss from omitted factors}\label{u:major}
\begin{lemma}[Integrated loss on the real segment]\label{lem:loss}
In the setting of Proposition~\ref{prop:uniform}, suppose $\sigma^2\le1$ and $D>0$.
Put $A=\sqrt m\,\alpha$, $Z=\sqrt m\,|\mu|$. Suppose
\[
 9\le A\le12.75,\quad Z\le Z_*=9/4
 \qquad\text{or}\qquad A\ge12.75,\quad Z\le Z_*=5/2 .
\]
With $W,\mathcal B,B_*,\delta$ from Section~\ref{u:phase}, set $z=At$ for $0\le t<1$,
$w(z)=W(z/A)$, $\mathcal D(z)=\delta-\mathcal B(z/A)$ and $B_z=AB_*$. Then
\[
 \int_0^A w\mathcal D\le(\delta-.01)B_z,
 \qquad\text{equivalently}\qquad
 \int_0^1 W\mathcal B\ge .01 B_* .
\]
\end{lemma}
The second bound contradicts \eqref{u-eq:U10} and \eqref{u-eq:U11}.
To see why an integral estimate suffices, divide the first bound
by $B_z=\int_0^A w>0$. We need to control only the weighted mean
of the loss. For $\delta\ge3.3$ we compare this mean with one under
an explicit density. For $.5\le\delta\le3.3$ we integrate a sharper
pointwise bound using a polynomial times $w$.
The symbols $c,d_i,F$ are local to this proof.

\subsubsection{Retaining the common product}
\emph{Proof of Lemma~\ref{lem:loss}.}
Use $c=1-z/A$, $y_i=(r_i-1)/A$, $g_i=1+zy_i$ and $V_0=K^2/A^2$. Thus
\[
 -1/A\le y_i,\quad |y_i|\le |X_i|/\sqrt m\le\rho,\quad
 \sum y_i=-\delta/A,\qquad \sum y_i^2=V_0=1-2q/A\le1.
\]
For $0\le z<A$ put
\[
 e_i=|1-tC_i|/g_i,\quad u=\prod_i e_i,\quad
 u_i=\prod_{j\ne i}e_j,\quad d_i=Az y_i^2/g_i .
\]
Here $t=z/A$. Observe that $0\le e_i\le1$,
$1-e_i^2=2tc\tau_i/g_i^2$ and $d_i=t(r_i-1)^2/g_i$. Splitting
$|C_i|^2$ in \eqref{u-eq:U10} into $(r_i-1)^2+2\tau_i$ gives
\[
 \mathcal D=\frac1c\sum_i(1-e_i^2)g_i u_i-\sum_i d_i(1-u_i).
\]
For a fixed choice of $g_i,d_i$, we may maximise this expression
over all $e_i\in[0,1]$ having the given product $u$. This enlarges
the feasible set and gives an upper bound.

For positive $e_i$ set $x_i=-\log e_i$. At fixed $u$ the right side
is convex on the simplex $\sum x_i=-\log u$, $x_i\ge0$, since
$(1-e_i^2)u_i=2u\sinh x_i$ and $u_i=u e^{x_i}$. Its maximum is attained
at a vertex, with only one $x_i$ possibly positive. By continuity
this proves, including zero factors,
\[
 \mathcal D\le\max_i(1-u)
 \left[(1+u)g_i/c-\sum_{j\ne i}d_j\right].\tag{U13}\label{u-eq:U13}
\]
For each $i$ the expression inside the maximum is
$x[(2-x)g_i/c-\sum_{j\ne i}d_j]$, where $x=1-u$. Maximising this
concave quadratic over all $x\ge0$ yields
\[
 \boxed{\displaystyle
 \mathcal D\le\max_i \frac{g_i}c
 \left(1-\frac{Azc}2\sum_{j\ne i}\frac{y_j^2}{g_i g_j}\right)_+^2 .}\tag{U14}\label{u-eq:U14}
\]

\clearpage
\subsubsection{A tail estimate and the case of large deficit}
We first need two simpler bounds, valid for all $\delta$.
The simplex argument above gives $\sum (1-e_i^2)u_i\le1-u^2\le1$.
With $h_i=(1-e_i^2)u_i$ we have
$\sum h_i g_i^2\le2tcQ\le2zc Z_*$. Consequently
\[
  \mathcal D\le\frac1c\sum_i h_i g_i
  \le\frac1c\sqrt{\sum_i h_i \sum_i h_i g_i^2}\le\sqrt{2Z_* z/c}.
\]
Using $g_i\ge c$ instead gives $\mathcal D\le 2Z_*z/c$.
The square-root bound controls the tail, and the linear bound
will be used near zero.

If $A\ge l>E>0$, $f(E)\le f_*$ and $(\log f)'\le-\nu$ on $[E,A)$,
where $f>0$ and $\nu>1/(2E)$, then
\[
 \int_E^A f(z)\sqrt{\frac{2Z_* z}{c}}\,dz\le
 \mathcal T(E,l,f_*,\nu):=
 \frac{2f_*\sqrt{2 Z_* E/(1-E/l)}}{\nu-1/(2E)} .\tag{U15}\label{u-eq:U15}
\]
Indeed $\sqrt{z/E}\le e^{(z-E)/(2E)}$. Write $s=\nu-1/(2E)$ and set
$z=E+(A-E)x(2-x)$ to obtain
\[
 \int_E^A e^{-s(z-E)}\sqrt{\frac{A-E}{A-z}}\,dz
 =2(A-E)\int_0^1 e^{-s(A-E)x(2-x)}\,dx\le2/s .
\]

Suppose $\delta\ge3.3$. Put $g=K/A$. As $q\le Z_*-\delta/A$,
\[
 g^2\ge1-2Z_*/A+6.6/A^2\ge(1-3.3/A)^2.
\]
The last step holds in each range since $2(3.3-Z_*)A\ge3.3^2-6.6$.
Using $g_i\le1+gz$ in the logarithmic derivative, we have
\[
 -(\log w)'\ge\delta/A+\frac{g^2z}{1+gz}\ge\frac z{1+z}.
\]
Indeed $x^2z/(1+xz)=x-x/(1+xz)$ has derivative between zero and one
in $x\ge0$, and $1-g\le\delta/A$. Thus $w/w_0$ decreases for
$w_0=(1+z)e^{-z}$. The weighted mean of the increasing function
$\sqrt{2Z_*z/c}$ under $w$ is at most its weighted mean under $w_0$
on $[0,A]$. This follows by its nonpositive covariance with $w/w_0$
under $w_0$.

In either row below $\int_0^A w_0\ge2-(2+l)e^{-l}>1.997$.
For $0\le z\le E$ use $c^{-1/2}\le1+r z$ by convexity and the endpoint
test $(1+rE)^2(1-E/l)\ge1$. By the Gaussian integral and integration by
parts,
\[
 H_0=\int_0^\infty w_0(z)\sqrt{2Z_*z}(1+rz)\,dz
 =\sqrt{2Z_*\pi}\left(\frac54+\frac{21r}{8}\right).
\]
For the remainder take $T_0=\mathcal T(E,l,w_0(E),E/(1+E))$.
\[
 \begin{array}{cc|cc|cc}
 l&Z_*&E&r&H_0<&T_0<\\\hline
 9&2.25&6&.123&5.92&.41\\
 12.75&2.5&7&.071&5.71&.162
 \end{array}
\]
For example, take $\pi<22/7$ and bound positive exponentials below by their Taylor polynomials of degree 20. Thus the comparison of weighted means gives
\[
 \frac{\int_0^A w\mathcal D}{B_z}
 \le\frac{\int_0^A w_0\sqrt{2Z_*z/c}\,dz}{\int_0^A w_0}
 \le\frac{H_0+T_0}{1.997}<3.29\le\delta-.01 .
\]
This proves the lemma for $\delta\ge3.3$.

\clearpage
\subsubsection{Parameters and polynomial bounds for the remaining deficits}
Suppose $.5\le\delta\le3.3$. Choose a row with $l\le A\le h$,
$d\le\delta\le D_*$ and $Z\le Z_*$. At $A=12.75$ use rows 11--14,
which allow $Z$ up to $5/2$.
Each row supplies bounds on the omitted sums and a polynomial
\[
 F(z)=10^{-4}(f_1z+f_2z^2+f_3z^3)+10^{-6} f_5z^5 .
\]
We use weighted Cauchy in rows 1--10 and two separate estimates in
rows 11--20. In both groups we integrate the loss by comparing it
with the derivative of $-wF$.
All decimals are exact and $1/\infty=0$.
{\small
\[
\setlength{\arraycolsep}{3.1pt}
\begin{array}{c|cc|cccc|rrrr}
 &d&D_*&a&T&b&k& f_1&f_2&f_3&f_5\\\hline
\multicolumn{11}{c}{l=9,\quad h=10.5,\quad E=7.25}\\\hline
1&.5&.67&.1576&0&.4201&3.277&0&533&263&556\\
2&.67&.9&.2003&0&.4628&2.999&0&1577&126&654\\
3&.9&1.2&.2408&0&.5033&2.718&500&2439&0&931\\
4&1.2&1.6&.2837&0&.5462&2.399&1513&2795&0&1017\\
5&1.6&2.2&.3362&0&.5987&1.97&2777&3157&0&1117\\
6&2.2&3.3&.4134&0&.6759&1.251&5114&3420&0&1304\\\hline
\multicolumn{11}{c}{l=10.5,\quad h=12.75,\quad E=8}\\\hline
7&.5&.95&.2037&0&.52245&3.796&0&633&246&208\\
8&.95&1.6&.2806&0&.59935&3.051&147&2339&0&406\\
9&1.6&2.6&.364&0&.68275&2.129&3019&2653&0&493\\
10&2.6&3.3&.4113&0&.73005&1.64&0&2318&303&0\\\hline
\multicolumn{11}{c}{l=12.75,\quad h=17,\quad E=10}\\\hline
11&.5&.88&.5&.55&.598&4.602&0&1577&82&231\\
12&.88&1.35&.55&.55&.6485&3.881&752&2566&0&287\\
13&1.35&2.1&.6&.55&.7032&3.001&3730&2702&0&328\\
14&2.1&3.3&.675&.55&.7639&1.915&4210&3300&0&297\\\hline
\multicolumn{11}{c}{l=17,\quad h=\infty,\quad E=10}\\\hline
15&.5&.88&.6&.65&.8436&5.773&0&2066&36&75\\
16&.88&1.3&.65&.75&.8716&4.614&1255&2669&0&58\\
17&1.3&1.75&.7&.75&.8935&3.637&3341&2844&0&36\\
18&1.75&2.2&.725&.75&.9109&2.813&5429&2896&0&27\\
19&2.2&2.7&.75&.7&.9272&2.034&8388&2693&0&54\\
20&2.7&3.3&.775&.7&.9422&1.299&11454&2422&0&92\\
\end{array}
\]}

Put $\theta=d/h$, $v=1-2Z_*/l+2d/l^2$, and define
\[
\begin{array}{c|ccc}
 &Z_*&\epsilon&\xi\\\hline
 1\text{--}10&2.25&.015&b\\
 11\text{--}20&2.5&0&\min(b,.708)
\end{array}
\qquad
\begin{aligned}
 R(z)&=1+bz, & J_b(z)&=1+\xi z,\\
 C(z)&=1-z/l, & \nu(z)&=\theta+\frac{z(v+\epsilon z)}{R(z)} .
\end{aligned}
\]
We will prove the following bounds for $0\le z\le E$, for every index $i$,
\[
 \rho\le b,\qquad -(\log w)'\ge\nu(z),\qquad
 A\sum_{j\ne i}\frac{y_j^2}{g_i g_j}\ge\frac{k+l\epsilon z}{J_b(z)^2}.
\]
In all rows $V_0\ge v$ since $1-2Z_*/A+2d/A^2$ increases on $A\ge l$.
Also $-(\log w)'=\delta/A+z\sum y_j^2/g_j$.

\clearpage
\subsubsection{A weighted Cauchy estimate for rows 1--10}
Let $u_0=\sqrt{40/m}$, $b_0=a+l/40$ and $B_0=b u_0$. The table gives
\[
 a-\frac1{l+40a}\ge\sqrt{(2D_*-1)/40},\qquad b=a+h/40 .
\]
With $x=\rho/u_0$, dividing \eqref{u-eq:U12} by $u_0$ gives
\[
 x-\frac1{40x}\le \frac{A u_0}{40}+\sqrt{(2D_*-1)/40}
 \le a+\frac A{40}-\frac1{40a+A}.
\]
Since $x-1/(40x)$ increases, $\rho\le u_0(a+A/40)\le B_0$. Also
\[
 A(V_0-y_i^2)\ge k+l b_0^2(1-u_0^2).
\]
Indeed $A[1-(a+A/40)^2]-2Z_*+2\theta$ is concave and at least $k$
at $A=l,h$. The extra term follows from the factor $u_0^2$
in the bound on $y_i^2$.

For an index set $M$ equal to the full set or omitting one index $i$
with $y_i\ge0$, put $V_M=\sum_{j\in M}y_j^2$. Then
\[
 (1+B_0z)\sum_{j\in M}\frac{y_j^2}{g_j}
 =V_M+z\sum_{j\in M}\frac{(B_0-y_j)y_j^2}{g_j}
 \ge V_M+z\epsilon u_0^3 .
\]
To see the gain, apply Cauchy to the last sum. Its numerator after
Cauchy is at least $(v+B_0\theta)^2$, since
$\sum_{j\in M}(B_0-y_j)y_j\le -V_0-B_0\delta/A$.
Its denominator satisfies
\[
 \sum_{j\in M}(B_0-y_j)g_j
 \le mB_0+\delta/A\le(40b+D_*/l)/u_0.
\]
Use $v+B_0\theta\ge u_0(v+b\theta)$ and the first of the two row tests
\[
 (v+b\theta)^2\ge\epsilon(40b+D_*/l),\qquad
 \epsilon(3+2bE)\le b\min(v,k/l+b_0^2).
\]
For $(P,H)=(v,0)$ or $(k/l,b_0^2)$, the second test shows that
\[
 x\longmapsto \frac{P+H(1-x^2)+\epsilon zx^3}{1+bzx}
\]
is nonincreasing for $0\le x\le1$, $0\le z\le E$. The numerator of
its derivative is at most $z[\epsilon(3+2bE)-b(P+H)]$.
Taking $x=u_0$ and then $x=1$ gives the desired bound on $-(\log w)'$
from the full set. For the omitted set multiply by $A/l$ first and
use the estimate for $A(V_0-y_i^2)$ above. This gives
$A\sum_{j\ne i}y_j^2/g_j\ge (k+l\epsilon z)/R(z)$, and $g_i\le R(z)$
completes the estimate.

Finally if $y_i<0$ then $g_i\le1$ and
$A\sum_{j\ne i}y_j^2/(g_i g_j)\ge l(v-1/l^2)/R(z)$.
The rows satisfy $v-1/l^2\ge k/l$ and $b(v-1/l^2)\ge\epsilon$,
which suffice.

\clearpage
\subsubsection{Two bounds on the omitted sum for rows 11--20}
Put $B_1=\min(.708,h/40)$, $V=39/40$, $p=1-D_*/40$ and
\[
 Y(x)=x+1/(40a),\quad
 \lambda=\sqrt{\frac{V-p^2}{V-T^2}},\qquad
 r(x)=\max\{a,\,pY(x)/V+(1-TY(x)/V)\lambda\}.
\]
We claim $\rho\le r(\beta)$. It suffices to treat $\rho>a$.
At the maximising index $i$ put $y=|\chi_i|/\sqrt m\le Y(\beta)$.
By Cauchy on the other indices,
\[
 1-D_*/m\le1-\delta/m\le
 \rho y+\sqrt{1-\rho^2}\sqrt{1-1/m-y^2}.
\]
Divide by $\sqrt{1-1/m}$. The left side is at least $p/\sqrt V$,
since $(1-D_*t)/\sqrt{1-t}$ is decreasing on $[0,1/40]$ in these rows.
The right side becomes the cosine of the difference of the angles with
cosines $\rho$ and $y/\sqrt{1-1/m}$. Thus
\[
 \arccos\rho\ge \arccos(Y(\beta)/\sqrt V)-\arccos(p/\sqrt V)>0,
\]
where $Y(\beta)\le Y(B_1)<p$. Taking cosines and bounding
$\sqrt{V-Y^2}$ by its tangent at $T$ gives
\[
 \rho\le\frac{pY(\beta)+\sqrt{(V-p^2)(V-Y(\beta)^2)}}{V}
 \le r(\beta)\le r(B_1)\le b .
\]
Here $p>T\lambda$, so $r$ is nondecreasing. This proves the
logarithmic derivative bound, since $\epsilon=0$. Also
$g_i g_j\le J_b^2$ for $i\ne j$, since
$(y_i+y_j)/2\le 1/\sqrt2<.708$ by $\sum y_i^2\le1$.

To prove $A(V_0-y_i^2)\ge k$, first let $\beta\le1/2$ and take
$x=\max(l/40,\beta)$. Then
\[
 A(V_0-y_i^2)\ge40x(1-r(x)^2)-2Z_*+2\theta\ge k .
\]
Check the last bound at $l/40$ and $\min(1/2,B_1)$. The expression
is concave as the minimum of the two concave expressions obtained
from the affine branches of $r$.

If $\beta\ge1/2$, only rows 15--20 occur. For $\rho_i=|X_i|/\sqrt m$,
$\tau_j\le2r_j$ and $r_i\ge A\rho_i-1$ give
\[
\begin{aligned}
 A(V_0-y_i^2)&=A(1-\rho_i^2)-\frac2A\sum_{j\ne i}\tau_j\\
 &\ge A(1-\rho_i^2)-4/\beta+4\rho_i+4(\delta-1)/A\\
 &\ge40\beta(1-r(\beta)^2)-4/\beta+4r(\beta)-4(1-d)_+/l\ge k .
\end{aligned}
\]
The minimum in $\rho_i$ occurs at $r(\beta)$ since $Ar(\beta)>4$.
To check the change of branch, put $Q_\beta(t)=40\beta(1-t^2)+4t$.
For $0\le t\le a$, using $\beta\ge1/2$ and $a\ge.6$, we have
\[
 Q_\beta(t)-Q_\beta(a)=(a-t)\big(40\beta(a+t)-4\big)\ge0 .
\]
For $t\ge a$ the function $Q_\beta$ decreases. Thus evaluating $Q_\beta$
at the larger of the two branches gives the smaller value. Each branch
is nonnegative, affine and nondecreasing in $\beta$, so both resulting
functions are concave in $\beta$. Their minimum remains concave after
adding $-4/\beta$. It suffices to check $\beta=1/2,.708$.
All these endpoint checks remain valid with $\lambda$ rounded up
to the next multiple of $10^{-6}$.

\clearpage
\subsubsection{Integrating the loss by a polynomial bound}
Write $s=.75$, $d_0=d-.01$ and abbreviate $J_b$ as $J_0$.
For $0\le z\le E$, \eqref{u-eq:U14} and the row bounds give
\[
 \mathcal D(z)\le \frac RC
 \left(1-\frac{zC(k+l\epsilon z)}{2J_0^2}\right)_+^2 .
\]
We first control the tail and then compare $\mathcal D$ to a derivative on $[s,E]$.
Direct substitution in the table gives
\[
 \nu(E)>\frac1{2E},\qquad
 [F(E)(\nu(E)-1/(2E))]^2\ge 8 Z_*E/C(E).
\]
Since $\log w$ is concave, \eqref{u-eq:U15} gives $\int_E^A w\mathcal D\le w(E)F(E)$.
For the middle interval we may replace the squared positive part by
the full square. Clearing the denominators in the comparison with
$\nu F-F'+d_0$ leads to the polynomial
\[
 \mathcal P=(\nu F-F'+d_0)RCJ_0^4
       -R^2\left(J_0^2-zC(k+l\epsilon z)/2\right)^2 .
\]
For $(x,y)=(s,3),(3,E)$, each coefficient of
$(1+t)^{13}\mathcal P((x+yt)/(1+t))$ is positive.
For clarity, an exact arithmetic check for the table is
\[
 \sum_{j=0}^{13} [z^j]\mathcal P
 \sum_{i=0}^j \binom ji x^{j-i}y^i\binom{13-j}{r-i}
 >.07\binom{13}r,\qquad 0\le r\le13,
\]
with out-of-range binomial coefficients zero. Equivalently multiply
the displayed linear factors after replacing $1,z$ by $1+t,x+yt$
and filling lower degrees with factors $1+t$. For example, row 2 on
$[.75,3]$ at $r=12$ gives a left side between $.07042236\binom{13}{12}$
and $.07042237\binom{13}{12}$. Thus $\mathcal P\ge0$
on $[s,E]$. As $F\ge0$ and $-(\log w)'\ge\nu$, we get
$w(\mathcal D-d_0)\le-(wF)'$. Integration including the tail gives
$\int_s^A w(\mathcal D-d_0)\le F(s)$, using $w\le1$.

\lead{The initial segment.}
Put $e=.15$, $P_0(z)=(1-kzC/(2J_0^2))_+$, $U_0=R/C$.
Both functions are convex up to $s$. For $P_0$ this follows from
$2\xi+1/l\ge\xi(\xi+2/l)s$ by two differentiations. On $[x,y]$
write $p_x=P_0(x)$, $p_y=P_0(y)$. Integrating the product of the
chord of $U_0$ and the squared chord of $P_0$ gives
\[
 N(x,y)=\frac{y-x}{12}\left[
 U_0(x)(3p_x^2+2p_xp_y+p_y^2)+
 U_0(y)(p_x^2+2p_xp_y+3p_y^2)\right].
\]
Using $\mathcal D\le2Z_*z/c$ up to $e$ yields
$\int_0^s w\mathcal D\le M=Z_*e^2/C(e)+N(e,s/2)+N(s/2,s)$.
The logarithm series gives
$\log(1+y)\ge y-\frac12 y^2(1+2s/[3(l-s)])$ for $-s/l\le y\le s$
by bounding coefficients $1/j$ by $1/3$ in the negative tail
for $j\ge3$. Thus Jensen and $V_0\le1$ give
\[
 \int_0^s w\ge s e^{-X},\qquad
 X=\frac{D_*s}{2l}+\frac{s^2}6\left(1+\frac{2s}{3(l-s)}\right).
\]
For every table row the rational comparison is
$d_0s(1-X+X^2/2-X^3/6)-M-F(s)>.004$.
To combine the intervals, the term $-w(E)F(E)$ from $[s,E]$
cancels the tail bound. Since $d_0=d-.01\le\delta-.01$, we obtain
\[
 \int_0^A w(\mathcal D-\delta+.01)
 \le \int_0^A w(\mathcal D-d_0)
 \le M-d_0s(1-X+X^2/2-X^3/6)+F(s)<-.004 .
\]
This proves Lemma~\ref{lem:loss} for the remaining deficits. \fin

\lead{Arithmetic check.}
In \texttt{supplement/large/large40.py}, \texttt{large\_deficit}
checks the two tail comparisons for $\delta\ge3.3$. For the other
range, \texttt{one} checks each row, including the initial segment,
and its local function \texttt{poly} checks the $14$ coefficients on
each of $[s,3]$ and $[3,E]$. The $20$ rows give $560$ coefficients.
As a separate check, \texttt{independent\_table.py} reads the printed rows
from the TeX source and reconstructs each transformed polynomial from
its values at $t=0,1,\ldots,13$. Degree at most $13$ makes this exact.

\clearpage
\subsection{A shifted path for the remaining large means}\label{u:shorter}
Suppose $m\ge40$, $A\le12.75$ and $9/4\le Z\le3$. Use the scaled
coordinates of Section~\ref{u:scaled}, in particular $L=|A-B|\le A$.
We will contradict $Z|\mathcal J(B)|>.543$ from \eqref{u-eq:UI2}.

\subsubsection{A shifted product estimate}
Put $l=\max(L,4.75)$ and use
\[
 H_L=4+(l^2-10)/40,\qquad K_L=4+(8l^2/9-14.5)/40.
\]
Then $g_Z(L)\ge L^2/K_L$ by \eqref{u-eq:UI1}. Also the denominator in \eqref{u-eq:U4} is
at most $H_L$. Indeed, with $k=2u/3$, it is
\[
 4+\frac4m[k(1-k)L^2-1-k(Z^2-1)].
\]
Replace $L$ by $l$, $Z$ by $9/4$, and maximise the quadratic over $k$.
The numerator of the correction is at most
$l^2-4-2(65/16)+(65/16)^2/l^2<l^2-10$ as claimed.

For complex $z$ and $0\le u\le1$ put $v=z-B-u(A-B)$. Then
\[
 |D_1(z)|\le\exp\left(-\frac{(1-u)Z^2+u}{2}
              -\frac{u^2L^2}{H_L}+\frac{|v|^2}{2}\right). \tag{UP1}\label{u-eq:UP1}
\]
Shift both endpoints $\bar\mu,\alpha$ of identity \eqref{u-eq:U3} by $v/\sqrt m$.
The two averaged squares on its right become $D+|v|^2/m$ and
$c_0+|v|^2/m$, since the endpoints minimised their respective squares.
The factors $g_i$ are unchanged. Drop the negative square, use AM--GM
and apply \eqref{u-eq:U4} with its original unshifted means. This gives \eqref{u-eq:UP1}.
Only the comparison points have moved. We still integrate along the
straight segment from $B$ towards $A$.

Take $z=B+t(A-B)$, $0\le t\le T$, and $u=\lambda t$ with $0\le\lambda T\le1$ in \eqref{u-eq:UP1}.
For $z_*=B+T(A-B)$ and $\kappa_L=\lambda^2/H_L-(1-\lambda)^2/2$
we obtain
\begin{align*}
 Z|\mathcal J(B)-\mathcal J(z_*)|&\le
 Z e^{-Z^2/2} L\int_0^T
 \exp\left(\frac{\lambda}2(Z^2-1)t-\kappa_L L^2t^2\right)dt, \tag{UP2}\label{u-eq:UP2}\\
 Z|\mathcal J(z_*)|&\le Z\min(.155,.04025(Z+TL))\,
 \exp\left(\left[.513(1-T)^2-1/K_L\right]L^2\right).\tag{UP3}\label{u-eq:UP3}
\end{align*}
The second line uses \eqref{u-eq:UI1} and $|z_*|\le Z+TL$.

\subsubsection{\texorpdfstring{Short lengths, $0\le L\le4.75$}{Short lengths, 0<= L<=4.75}}
Take $T=.4$ and $\lambda=1$. Then $H_L<4.32$, $K_L<4.15$.
Use the second prefactor alone in \eqref{u-eq:UP3}, giving a convex upper bound in $Z$.
The bound \eqref{u-eq:UP2} is also convex in $Z$ since
$Z e^{-(1-t)Z^2/2}$ has nonnegative second derivative for
$(1-t)Z^2\ge3$. It suffices to bound the sum at $Z=9/4$ and $3$.

\clearpage
Set $l=4.75$, $p=T(Z^2-1)/2$, $b=T^2/4.32$ and
$c=(1-e^{-b l^2})/l^2$. Change variables $t=Tx$ in \eqref{u-eq:UP2} and use the
chord $e^{-bL^2x^2}\le1-cL^2x^2$. This bounds \eqref{u-eq:UP2} above by $rL-sL^3$,
where the table uses the following outward bounds.
\[
 r\ge ZT e^{-Z^2/2}\frac{e^p-1}p,\qquad
 s\le ZT e^{-Z^2/2}c\,\frac{(p^2-2p+2)e^p-2}{p^3}.
\]
Also $1/4.15-.513(1-T)^2>.056$. Hence, putting $d=.056$,
it suffices to show that
\[
 Q(L)=(.542-rL+sL^3)(1+dL^2+d^2L^4/2)-.04025Z(Z+TL)>0
\]
by the exponential series. Here is a direct coefficient check.
\[
 \begin{array}{c|cc|c}
 Z&r&s&\min_j b_j>\\\hline
 9/4&.111&.0011&.022\\
 3&.033&.00038&.102
 \end{array}
 \qquad b_j=\sum_{i=0}^j\frac{\binom ji}{\binom7i} l^i[L^i]Q
 \quad (0\le j\le7).
\]
The $b_j$ are positive by substitution. Indeed
$(1+x)^7Q(lx/(1+x))$ has coefficients $\binom7j b_j$. This proves
$Z|\mathcal J(B)|<.542$ on the short range.

\subsubsection{\texorpdfstring{Longer lengths, $4.75\le L\le12.75$}{Longer lengths, 4.75<= L<=12.75}}
Take $T=.6$ and $\lambda=1.3$. In \eqref{u-eq:UP2} the integrand with its prefactor
decreases in $Z$ since $(1-\lambda T)(9/4)^2>1$. Take $z_0=9/4$,
change variables $w=Lt$ and extend the integral to infinity, obtaining
\[
 z_0 e^{-z_0^2/2}
 \int_0^\infty
 \exp\left(\frac{\lambda(z_0^2-1)}{2L}w-\kappa_L w^2\right)dw .
 \tag{UP4}\label{u-eq:UP4}
\]
Here $\kappa_L>0$ throughout. As in Section~\ref{u:path},
$1/H_L=y^2/(3.75y^2+1/40)$ is concave in $y=1/L$ on this interval.
Thus \eqref{u-eq:UP4} is log-convex in $y$ by H\"older. With $k=\sqrt{\kappa_L}$,
$s=\lambda(z_0^2-1)/(4Lk)$, completing the square gives the upper
bound $(z_0/k)e^{-z_0^2/2+s^2}(.887+s)$. In \eqref{u-eq:UP3} use $.155Z\le.465$.
Its exponent is convex in $L^2$ since $L^2/K_L$ is concave in $L^2$.
The endpoint bounds are
\[
 \begin{array}{c|cc|cc}
 L & k>&s<&\text{\eqref{u-eq:UP4}}<&\text{\eqref{u-eq:UP3}}<\\\hline
 4.75 &.588&.473&.518&.013\\
 12.75&.413&.251&.526&.001
 \end{array}
\]
Thus $Z|\mathcal J(B)|<.526+.013=.539$, again a contradiction. \fin

\clearpage
\subsection{A lower bound on the initial integral}\label{u:unit}
Assume $m\ge40$, $A\le9.5$ and $Z\le c=9/4$, with $c$ local to this argument. Put
$U=\sqrt m\,\mu$, $S=\R U$, $D_1(z)=H(z/\sqrt m)$,
$\ell=1.4$ and $\mathcal J(\ell)=\int_0^\ell D_1(z)\,dz$. We prove
\begin{align}
 |\mathcal J(1.4)|&>.28 &&(0\le S\le c),\tag{UR1}\label{u-eq:UR1}\\
 |\mathcal J(1.4)|&>.35 &&(0\le S\le1.4,\ Z\le2.05).\tag{UR2}\label{u-eq:UR2}
\end{align}
When $S\ge.9$ we also obtain
\[
 |\mathcal J(1.4)|>b+.082(c^2-Z^2)e^{-.7S},\qquad
 b=\begin{cases}.328&.9\le S<1,\\ .332&1\le S<1.1,\\
 .335&1.1\le S\le c.\end{cases}
\]
We compare $\mathcal J(\ell)$ with $\int_0^\ell e^{-Uz}\,dz$. Two estimates keep
the error small. Compression of the omitted products gives a favourable
fourth moment to offset the cubic error. The imaginary part of $U$ gives
further cancellation when we integrate the error.

\subsubsection{A mixed cubic moment}
In this subsection let $q_i=X_i/\sqrt m$, $p_i=|q_i|$, $h=A/m$,
$\beta_0=1/m$ and
\[
 P=(\sum_i p_i^4)^{1/2},\qquad M=\sum_i p_i^2\R q_i-\beta_0 S,\qquad
 e_i=q_i+h-\beta_0/\bar q_i .
\]
Here $\sum q_i=U$, $\sum p_i^2=1$ and $h\le H_*=.2375$. Using
$\sum\eta_i=m\alpha$ and $\E|\eta|^2=c_0+\alpha^2$, expansion gives
\[
 \sum|e_i|^2=c_0-1+2hS\le 2hS-\beta_0,\qquad
 \sum p_i^2|e_i|^2=P^2-\beta_0+2hM+h^2.
\]
Cauchy applied to $M+h=\sum p_i^2\R e_i$, and $p_i^2\le P$, give
\[
 M\le P\sqrt{2hS}-h\le SP^2/2,\qquad
 P^2-\beta_0+2hM+h^2\le P(2hS-\beta_0).
\]
Put $r=.095$ and $\sigma_*=\max(.9,S)$. We claim
\[
 \boxed{M\le S\min(P^2/2,C(S)),\qquad C(S)=r\sigma_*.}\tag{UR3}\label{u-eq:UR3}
\]
Suppose $M>SC(S)$, so $P>u=\sqrt{2r\sigma_*}$. Then
\[
 P^2-\beta_0(1-P)<2h\sigma_*(P-r\sigma_*)-h^2.
\]
We have $H_*\sigma_*<u<1$ and $\sigma_*(u-r\sigma_*)>H_*$, the latter being
smallest at $\sigma_*=.9$. Thus we may increase $h$ to $H_*$ and then
decrease $P$ to $u$ since $P^2-2H_*\sigma_* P$ increases for $P\ge u$.
Using $\beta_0\le.025$, this gives
\[
 2r+\frac{H_*^2-.025}{\sigma_*}+.025\sqrt{2r/\sigma_*}
 <2H_*\big(\sqrt{2r\sigma_*}-r\sigma_*\big).
\]
The left side decreases and the right side increases. At $\sigma_*=c$ the
left side exceeds $.211$ and the right side is below $.210$.
This proves \eqref{u-eq:UR3}.

\clearpage
\subsubsection{Compression of the omitted factors}
Write $D_{1,i}$ for the product $D_1$ omitting factor $i$. For real $z\ge0$,
\[
 \left(\sum p_i^2|D_{1,i}(z)|\right)^2\le
 \sum p_i^2|D_{1,i}(z)|^2
 \le \exp\big[-2z(S-\beta_0 S-M)+z^2(1-P^2)\big]. \tag{UR4}\label{u-eq:UR4}
\]
Indeed the middle expression is the determinant of the compression
of $\operatorname{diag}(|1-zq_i|^2)$ to the orthogonal complement of the
unit vector $(p_i)$, by the cofactor formula, valid also for singular
matrices by continuity. Its trace $\sum_i(1-p_i^2)|1-zq_i|^2$ is $m-1$
plus the exponent on the right. Apply $\lambda\le e^{\lambda-1}$ to each
eigenvalue of this positive semidefinite compression.

\subsubsection{Imaginary cancellation in the kernel}
Let $J_0(\ell)=\int_0^\ell e^{-Uz}\,dz$. Differentiating the product gives
$D_1'+UD_1=-z\sum_i q_i^2D_{1,i}$. Solving and integrating yields
\[
 \mathcal J(\ell)-J_0(\ell)=-\int_0^\ell z\sum_i q_i^2D_{1,i}(z)
                         \int_0^{\ell-z} e^{-Ut}\,dt\,dz.
\]
Write $Y=|\Impart U|$. For $0\le x\le\ell$ the inner integral satisfies
\[
 \left|\int_0^x e^{-Ut}\,dt\right|
 \le (1-\theta Y^2x^2)\int_0^x e^{-St}\,dt,\qquad
 \theta=.026.
\]
Indeed let $u=Sx$, $v=Yx$, $A_0=2(\cosh u-1)/u^2$ and
$B_0=2(1-\cos v)/v^2$, using continuity at zero throughout. The squared
ratio of the integrals equals
\[
 1-\frac{v^2}{u^2+v^2}\left(1-\frac{B_0}{A_0}\right)
 \le 1-v^2
 \frac{1/12+(u^2-v^2)/360}{1+u^2/12+u^4/360}.
\]
This follows from the first three terms of each series, a lower bound
for $A_0$ and an upper bound for $B_0$ since $|v|\le3.15$ and the
alternating terms decrease. The last fraction is at least
$2\theta$. To see this, replace $u^2-v^2$ by $2u^2-(\ell c)^2$ and
clear denominators. The remaining concave quadratic in $u^2$ is positive
at $0$ and at the maximum $(\ell c)^2$.
Taking square roots proves the bound.

\clearpage
\subsubsection{The integrated error}
Use $\sinh x/x\le e^{x^2/6}$ by series comparison to bound
$\int_0^x e^{-St}\,dt\le x e^{-Sx/2+S^2x^2/24}$.
To use \eqref{u-eq:UR4}, set $b=\min(P^2/2,C(S))$. By \eqref{u-eq:UR3},
$Mz-P^2z^2/2\le bz(S-z)\le C(S)z(S-z)_+$.
Consequently
\begin{align*}
 e^{S\ell/2}|\mathcal J(\ell)-J_0(\ell)|&\le
 E_\ell(S)-\theta Y^2 \int_0^\ell z(\ell-z)^3 e^{Q_S(z)}\,dz,\\
 E_\ell(S)&=\int_0^\ell z(\ell-z)e^{Q_S(z)}\,dz,\\
 Q_S(z)&=\tfrac12 z^2-.475Sz+
 C(S)z(S-z)_+ +S^2(\ell-z)^2/24 .
\end{align*}
Under the normalised weight $z(\ell-z)^3$ the first two moments are
$\ell/3$ and $\ell^2/7$. Dropping the positive part and using Jensen gives
\[
 \theta\int_0^\ell z(\ell-z)^3 e^{Q_S(z)}\,dz
 \ge\frac{\theta\ell^5}{20}
 \exp\left(\frac{\ell^2}{14}-\frac{.475S\ell}3+
                 \frac{5S^2\ell^2}{252}\right)>.0058.
\]
The exponent decreases on $[0,c]$, so we used its value at $S=c$.

For each $z$, $Q_S(z)$ is convex in $S$, since the factors
$C(S)$ and $(S-z)_+$ are both convex, nondecreasing and nonnegative.
Thus $E_\ell$ is convex. Also $Q_S$ is convex in $z$ since $C(S)<1/2$
and its derivative jumps upwards at $z=S$ when $S>0$. At the first three
entries of the table below $Q_S(0),Q_S(\ell)\le1$, and at the other
entries $Q_S(0),Q_S(\ell)\le1/2$. We use
\[
 e^x\le1+x+.72x^2\quad(x\le1),\qquad
 e^x\le1+x+.6x^2\quad(x\le1/2)
\]
since $(e^x-1-x)/x^2=\int_0^1(1-t)e^{tx}\,dt$ increases with $x$.
Polynomial integration, splitting at $z=S$ if $0<S<\ell$, gives
\[
\begin{array}{c|cccccccc}
 S&0&.2&.4&.9&1&1.1&1.3&2.25\\ \hline
 E_\ell(S)<&.637&.592&.551&.471&.459&.449&.435&.414
\end{array} \tag{UR5}\label{u-eq:UR5}
\]
Let $L_\ell$ be the piecewise affine interpolant of this row. Convexity
gives $E_\ell\le L_\ell$, whence
\[
 e^{S\ell/2}|\mathcal J(\ell)-J_0(\ell)|\le L_\ell(S)-.0058Y^2 .
\]

\clearpage
\subsubsection{The main term}
Set $u=\ell^2S^2$, $v=\ell^2(c^2-Z^2)$ and $d=\ell c$.
Expansion of $J_0$ gives
\[
 \ell^{-2}e^{S\ell}|J_0(\ell)|^2
 =\frac{2(\cosh\sqrt{u}-\cos\sqrt{d^2-v-u})}{d^2-v}
 =\sum_{k,j\ge0} a_{kj}(d)u^k v^j ,
\]
with removable values taken by continuity. The coefficients are
\[
 a_{kj}(d)=2\sum_{r\ge0}
 \frac{(-1)^r\binom{k+j+r+1}k\binom{j+r}j d^{2r}}
 {(2k+2j+2r+2)!} .
\]
Indeed, first expand the cosine in powers of $u$ and $d^2-v$.
The term of degree zero in $d^2-v$ cancels the hyperbolic cosine.
Expanding the remaining powers of $d^2-v$ gives the series above.
Absolute convergence follows from the factorial denominator. All
coefficients are positive since the successive absolute ratios are
\[
 \frac{d^2(j+r+1)}
 {2(j+r+2)(r+1)(2k+2j+2r+3)}
 \le \frac{3.15^2}{12}<1 .
\]
Here $6(h+1)\le(h+2)(2h+3)$ for $h=j+r\ge0$.

\subsubsection{A lower bound for the main term}
We use only nine coefficients. Truncating the alternating sum at $r=7$
gives the following lower bounds.
\[
\begin{array}{c|ccccc}
 &a_{00}&a_{10}&a_{20}&a_{30}&a_{40}\\ \hline
 > &.40311&.10105&.005866&.000151&.000002\\ \hline
 &a_{01}&a_{11}&a_{21}&a_{02}\\ \hline
 > &.04089&.00511&.000204&.00158
\end{array}
\]
By squaring we obtain $e^{S\ell/2}|J_0(\ell)|\ge\ell B_\ell(u,v)$, where
\[
 B_\ell(u,v)=.6348+.078u+.00045u^2+.032v .
\]
Indeed, the only negative
coefficient of the table polynomial minus the square occurs at $u^2$.
The terms of degrees one through three in $u$ alone sum to
\[
 u(.0020212-.00078932u+.0000808u^2)\ge0
\]
by the negative discriminant.

\clearpage
\subsubsection{The comparisons}
Combining the bounds for the main term and the error, and using
$Y^2=Z^2-S^2$ and $.032\ell^3-.0058>.082$, gives
\[
 e^{.7S}|\mathcal J(\ell)|\ge
 \ell B_\ell(\ell^2S^2,0)-L_\ell(S)+.0058(c^2-S^2)+.082(c^2-Z^2).
\]
For a constant $b$ write
\[
 F_b(S)=\ell B_\ell(\ell^2S^2,0)-L_\ell(S)+.0058(c^2-S^2)-b e^{.7S}.
\]
\lead{The range $0\le S\le.9$.}
Temporarily write $G=F_{.35}+.082(c^2-2.05^2)$. On each interval between
successive entries in \eqref{u-eq:UR5},
\[
 G''(S)\ge 2\cdot.078\ell^3-.0116-.35(.7)^2 e^{.7S}.
\]
This exceeds $.21$ on $[0,.2]$ and is positive up to $.9$.
Since $G(0)>.0016$ and $G'(0)=-.02$, on $[0,.2]$ we have
\[
 G(S)>.0016-.02S+.105S^2>.0006 .
\]
At both $.2$ and $.4$, $G>.002$ and the right derivative exceeds
$.003$. By convexity on each interval, $G>.0006$ throughout $[0,.9]$.
It follows that
\[
 |\mathcal J(\ell)|>.35+e^{-.7S}\big(.0006+.082(2.05^2-Z^2)\big).
\]
This proves both claims here since $.082(c^2-2.05^2)=.07052$.

\lead{The range $.9\le S\le c$.}
On each interval $[x,y]$ below, $F_b'''<0$ since
$24\cdot.00045\,\ell^5 c < .328(.7)^3e^{.63}$. Substitution gives
\[
 \begin{array}{cc|c|ccc}
 x&y&b&F_b(x)>&F_b(y)>&F_b'(x)>\\\hline
 .9&1&.328&.001&.001&.002\\
 1&1.1&.332&.001&.001&.002\\
 1.1&1.3&.335&.001&.001&.002\\
 1.3&2.25&.335&.001&.001&.002
 \end{array}
\]
Here $F_b'(x)$ uses the slope of the chord on $[x,y]$.
The concave derivative starts positive, so $F_b$ attains its minimum
at an endpoint. This proves the stated bound with $b$.
It implies \eqref{u-eq:UR1} and \eqref{u-eq:UR2}, using
$.328+.07052e^{-.98}>.35$ for the latter. \fin

\clearpage
\subsubsection{An additional exclusion for small real parts}\label{u:extra40}
We now exclude the additional range
\[
 5\le A\le9.5,\qquad S=\R U\le1.4,\qquad 2.05\le Z\le2.25
 \qquad(m\ge40).
\]
Write $q_i=X_i/\sqrt m$, $p_i=|q_i|$, $P^2=\sum p_i^4$,
$\omega=B/Z$ and $M_\omega=\sum p_i^2\R(\omega q_i)$.
With $e_i=q_i+A/m-1/(m\bar q_i)$, expansion gives
$\sum|e_i|^2=c_0-1+2AS/m\le(2AS-1)/m$.
Since $\omega U=Z$, Cauchy's inequality yields
\[
 M_\omega\le P\sqrt{(2AS-1)/m}+(Z-AS/Z)/m .
\]
Put $\xi=Z^2$, $x=rZ$, $0\le r\le1$. Completing the square and using
$AS\le13.3$ gives
\[
 xM_\omega-x^2P^2/2\le[(1-r)AS+r\xi-1/2]/m
 \le .32-.3325r+r\xi/40.
\]
For $f(x)=D_1(\omega x)$, write $f_i$ for its omitted products. As in \eqref{u-eq:UR4},
compress $\operatorname{diag}(|1-\omega xq_i|^2)$ to $(p_i)^\perp$.
Its determinant is $\sum p_i^2|f_i(x)|^2$ and its trace is
$m-1-2x(Z-M_\omega)+x^2(1-P^2)$. Thus
\[
 \sum p_i^2|f_i(x)|\le e^{F_\xi(r)},\qquad
 F_\xi(r)=.32-.3325r-\xi(.975r-r^2/2).
\]
Integrate $f'+Zf=-x\sum(\omega q_i)^2 f_i$ as on the initial ray,
this time all the way to $Z$. This gives
\[
 Z|\mathcal J(B)|\ge1-E(\xi),\quad
 E(\xi)=e^{-\xi}+\xi\int_0^1 r e^{F_\xi(r)}(1-e^{-\xi(1-r)})\,dr .
\]
Writing the parenthesis as $\xi\int_0^{1-r}e^{-\xi t}dt$ and replacing
$\xi^2$ in the resulting nonnegative integral by its upper bound
$d^2 e^{2(\xi/d-1)}$, $d=4.25$, gives a convex majorant
in $\xi$, since the exponents are affine. Here are its endpoint checks.
Put $N(t)=\sum_{j=0}^5 t^j/j!$, $W(t)=N(t)+t^6/[720(1-1.42/7)]$.
Then $N(t)\le e^t$ globally and $e^t\le W(t)$ for $|t|\le1.42$.
The quadratic $1+F_\xi$ is decreasing and has absolute value below $1.42$.
With $a=\int_0^1 rW(1+F_\xi)\,dr$ and
$b=\int_0^1 rN(3+F_\xi-\xi(1-r))\,dr$, direct integration gives
\[
 \begin{array}{c|cc|c}
 \xi&a<&b>&e^{-\xi}+(d^2/\xi)e^{2(\xi/d-1)}(a/e-b/e^3)<\\\hline
 4.2025&.31947&.59063&.386\\
 5.0625&.24063&.33678&.382
 \end{array}
\]
Consequently $Z|\mathcal J(B)|>.614$.

\clearpage
For the reverse bound use \eqref{u-eq:UP1}--\eqref{u-eq:UP3} with $l=\max(5,L)$ and
\[
 H_L=4+(l^2-9.9)/40,\qquad K_L=4+(8l^2/9-12.5)/40.
\]
Indeed $4+2(3.2025)-(3.2025)^2/25>9.9$ and
$4/3+8(2.05)^2/3>12.5$, so the same denominator estimates hold.
Here $L^2=A^2-2AS+Z^2\ge25-14+4.2025$, hence $3.89<L\le9.5$.
For both choices below, $(1-\lambda T)(2.05)^2>1$,
so take $Z=z_0=2.05$ in \eqref{u-eq:UP2} by monotonicity and use
$.155Z\le .155(2.25)$ in \eqref{u-eq:UP3}.

\paragraph{For $3.89\le L\le5$} take $T=.44$ and $\lambda=1.1$.
Here $H_L<4.38$, $K_L<4.25$. With $t=Tx$,
$\lambda T(z_0^2-1)/2<.78$ and $\kappa_LT^2>.052$,
\eqref{u-eq:UP2} and \eqref{u-eq:UP3} give
\[
 Z|\mathcal J(B)|\le I(L)+.155(2.25)e^{-.074L^2},\qquad
 I(L)=z_0T e^{-z_0^2/2}\int_0^1 L e^{.78x-.052L^2x^2}\,dx .
\]
Since $y e^{-cy^2}$ is concave for $c,y\ge0$, $cy^2\le3/2$,
$I(L)$ lies below its tangent at $4$. The two bounds
\[
 I(4)<.496,\qquad .056<I'(4)<.058
\]
follow by replacing $e^w$ by $1+w+w^2/2$ with error below $.002$
for $w=.78x-.832x^2$, $|w|<.2$. The two polynomial integrals,
with multipliers $1$ and $1-1.664x^2$, respectively, are in
$(1.121,1.122)$ and $(.515,.516)$. The second multiplier has
modulus at most one. After the tangent substitution the sum is
convex in $L$ since $2(.074)L^2>1$. At the two endpoints it is below
$.496-.11(.056)+.114$ and $.496+.058+.055$, respectively, both below $.61$.

\paragraph{For $5\le L\le9.5$} take $T=.56$ and $\lambda=1.35$.
The log-convexity argument for \eqref{u-eq:UP4} applies unchanged since
$1/H_L=y^2/(3.7525y^2+1/40)$ is concave in $y=1/L$ on this range.
Use $k=\sqrt{\kappa_L}$, $s=\lambda(z_0^2-1)/(4Lk)$ as before.
At these endpoints $s<.37$, so $\int_0^s e^{-u^2}du\le
s-s^3/3+s^5/10\le s-s^3/4$. Thus the bound in \eqref{u-eq:UP4} is at most
$(z_0/k)e^{-z_0^2/2+s^2}(.887+s-s^3/4)$ at the endpoints.
The exponent in \eqref{u-eq:UP3} is again convex in $L^2$. We obtain
\[
 \begin{array}{c|cc|cc}
 L& k>&s<&\text{\eqref{u-eq:UP4}}<&\text{\eqref{u-eq:UP3}}<\\\hline
 5&.595&.364&.597&.0116\\
 9.5&.4919&.232&.601&.0004
 \end{array}
\]
Hence $Z|\mathcal J(B)|<.601+.0116<.614$, also impossible. \fin

\clearpage
\subsection{The coupled moment and a common quadratic bound}\label{u:coupled}
Recall $D_1(z)=H(z/\sqrt m)$ from Section~\ref{u:scaled}.
The two weights in the logarithmic estimate below sum to $|X_i|^2/m$,
allowing one quadratic function to control both terms.

\begin{lemma}[Common quadratic bound]\label{lem:quadpath}
In the setting of Proposition~\ref{prop:uniform}, suppose $\sigma^2\le1$, $D>0$,
$4\le A=\sqrt m\,\alpha\le9$ and $Z=\sqrt m\,|\mu|\le9/4$.
Choose a row in Section~\ref{u:quadtable} whose parameters
$(a,h,t,u,E,C_M,B_M,C_E,B_E)$ satisfy $a\le A\le h$. Here $a$ denotes the row endpoint, and $\alpha$ the mark.
Set $M=1.4$, $d_*=1/(2h)$. Interpolate $(C(r),B(r))$ affinely
between $(C_M,B_M)$ at $r=1/M$ and $(C_E,B_E)$ at $r=1/E$.
For $M\le z\le E$ and $S=\sqrt m\,\R\mu$, put
\[
 L_S(z)=d_*/z+C(1/z)-th/40+2(S-d_*)B(1/z).
\]
Then $|D_1(z)|\le \exp(-z^2L_S(z))$. The exponent is quadratic in
$z$ and affine in $S$ for each fixed $z$.
\end{lemma}

\subsubsection{Two parts of the logarithm}
\emph{Proof of Lemma~\ref{lem:quadpath}.}
With the notation of Section~\ref{u:phase} put
\[
 y_i=\frac{r_i-1}{A},\quad u_i=\frac{\tau_i}A,\quad
 w_i=\frac{|X_i|^2}{m},\quad v_i=\frac{r_i}{m},\quad d=\delta/A .
\]
Here $a$ is the left endpoint of the row. We have $d\ge d_*$, $-1/a\le y_i\le1$,
and
\begin{align*}
 &\sum y_i=-d,\quad \sum u_i=q=S-d,\quad
 w_i=y_i^2+2u_i/A,\quad \sum w_i=1,\quad k:=\sum y_i^2=1-2q/A,\\
 &\boxed{\displaystyle\sum_i\frac{(w_i-v_i)^2}{w_i}
   =\frac1m\sum_i(|X_i|-|\chi_i|)^2
   \le\frac{2Ad-1}m\le \frac h{20}(d-d_*).} \tag{UC1}\label{u-eq:UC1}
\end{align*}
The last step uses $2Ad-1\le2h(d-d_*)$ and $m\ge40$.

For $x>-1$ Jensen's inequality with probability density $2t$ gives
\[
 x-\log(1+x)=x^2\int_0^1\frac{t}{1+tx}\,dt
 \ge \frac{x^2}{2+4x/3}.
\]
At path parameter $z/A$ we have
$|1-(z/A)C_i|^2=(1+zy_i)^2-2z(1-z/A)u_i$.
Apply the preceding bound to $x=zy_i$ and use $-\log(1-x)\ge x$
on the angular term. For $0<z<A$ and $r=1/z$, this gives
\[
 \frac{-\log|D_1(z)|}{z^2}\ge dr+\sum_i
 \big[y_i^2 f_r(y_i)+(w_i-y_i^2)g_{A,r}(y_i)\big],\tag{UC2}\label{u-eq:UC2}
\]
\[
 f_r(y)=\frac{r}{2(r+2y/3)},\qquad
 g_{A,r}(y)=\frac{r^2(Ar-1)}{2(r+y)^2}.
\]
We take the left side as $+\infty$ at a zero.

\lead{The coupled moment.}
For the row parameters $t>2u>0$, set $\phi(y)=ty-uy^2$. Completing the square gives
$t(w_i-v_i)y_i-uw_i y_i^2\le t^2(w_i-v_i)^2/(4uw_i)$.
Since $\sum v_i y_i=(Ak-d)/m$, summation and \eqref{u-eq:UC1} give
\[
 \boxed{\displaystyle
 \sum w_i\phi(y_i)\le \frac{t(Ak-d)}m+
 \frac{t^2}{4u}\sum\frac{(w_i-v_i)^2}{w_i}
 \le \frac{tAk}{40}+\gamma(d-d_*),\quad \gamma=\frac{ht^2}{80u}.} \tag{UC3}\label{u-eq:UC3}
\]
Here $\sum w_i y_i=\sum y_i^3+(2/A)\sum u_i y_i$ exactly. Thus \eqref{u-eq:UC3}
controls both moments with a single variance term.

\clearpage
\subsubsection{A quadratic exponent}
Each row satisfies $M=1.4<E<a$. We first reduce
Lemma~\ref{lem:quadpath} to three scalar comparisons. For the row's
functions $C,B$ suppose that on $1/E\le r\le1/M$,
$a\le A\le h$, $-1/a\le y\le1$ we have
\[
 \begin{aligned}
 f_r(y)+\phi(y)&\ge C(r),\\
 g_{A,r}(y)+\phi(y)&\ge C(r)+A(B(r)-t/40),\\
 2B(r)&\le r-\gamma .
 \end{aligned}\tag{UC4}\label{u-eq:UC4}
\]
The common $\phi$ combines the two weights in \eqref{u-eq:UC2} into $w_i$.
The second weight alone sums to $2q/A$. Thus \eqref{u-eq:UC2} and \eqref{u-eq:UC3} give
\begin{align*}
 \frac{-\log|D_1(z)|}{z^2}
 &\ge dr+C(r)+2q(B(r)-t/40)-\frac{tAk}{40}-\gamma(d-d_*)\\
 &= d_*r+C(r)-\frac{tA}{40}+2(S-d_*)B(r)
      +(d-d_*)(r-\gamma-2B(r))\\
 &\ge d_*r+C(r)-\frac{th}{40}+2(S-d_*)B(r)=L_S(z).
\end{align*}
The equality uses $Ak+2q=A$ and $q=S-d$. The last step uses
$t>0$, $A\le h$, $d\ge d_*$ and the third line of \eqref{u-eq:UC4}.
This removes the unknown $A$ and $d$ from the exponent.
For $M\le z\le E$ the bound becomes
\[
 \boxed{|D_1(z)|\le e^{-v z-c z^2},\quad
 c=\frac{E L_S(E)-M L_S(M)}{E-M},\quad v=M(L_S(M)-c).}\tag{UC5}\label{u-eq:UC5}
\]
Indeed $zL_S(z)=v+cz$ is affine in $z$. The two endpoint values
determine the line exactly. Both $v$ and $c$ are affine in $S$.
It remains to prove \eqref{u-eq:UC4} for the seven rows.

\subsubsection{Why only the endpoints of the path matter}
Use the representation
\[
 \phi(y)=\min_{t-2u\le T\le t+2u/a}\left(Ty+\frac{(T-t)^2}{4u}\right)
\]
on the stated interval in $y$. For each such $T$, minimise
$f_r(y)+Ty$ on $y>-3r/2$ and $g_{A,r}(y)+Ty$ on $y>-r$ by differentiation.
Both domains include the required interval. The minima are
\[
 \sqrt{3rT}-3rT/2,\qquad
 \tfrac32\big(r^2(Ar-1)T^2\big)^{1/3}-rT .
\]
For fixed $A,T$ these expressions are concave in $r$. For the second
one use concavity of the weighted geometric mean of $r$ and $Ar-1$.
For fixed $r,T$ the second expression is concave in $A$ as well.
Consequently after adding $(T-t)^2/(4u)$ we only need to compare
against the right sides of \eqref{u-eq:UC4} for $r=1/M,1/E$ and $A=a,h$.
The last line of \eqref{u-eq:UC4} is affine and also needs just the endpoints.

\clearpage
\subsubsection{Checking the common quadratic bounds}\label{u:quadtable}
In this table the subscripts $M,E$ denote evaluation at $1/M,1/E$,
respectively. Interpolate $C$ and $B$ affinely in $r$.
{\small
\[
\setlength{\arraycolsep}{4pt}
\begin{array}{c|cc|ccc|rr|rr|r}
 &a&h&t&u&E&C_M&B_M&C_E&B_E&\Delta\\\hline
 1&4&5&.65&.055&2.5&.4821&.0534&.4928&-.0434&14\\
 2&4&4.4&1.337&.288&2.71&.2126&.1859&.4734&-.0255&132\\
 3&4.4&5&1.21&.237&3.155&.2807&.1640&.4970&-.0379&112\\
 4&5&6&.83&.147&3.8&.4336&.0984&.4804&-.0450&88\\
 5&6&7.5&.595&.116&4.64&.4895&.0604&.4228&-.0354&7\\
 6&7.5&9&.405&.076&4.87&.4970&.0343&.3664&-.0192&72\\
 7&7.5&9&.54&.142&5.32&.4960&.0471&.3908&-.0216&64
\end{array}
\]}

Direct substitution gives $2B(r)\le r-\gamma$ at each endpoint.
The remaining tests have the form
\[
 \frac{N(T)}{T^\theta}\le\lambda,\qquad
 N(T)=b+pT-\frac{(T-t)^2}{4u},\qquad t-2u\le T\le t+2u/a,
\]
with entries
\[
 \begin{array}{c|cccc}
 &b&p&\theta&\lambda\\\hline
 f&C&3r/2&1/2&\sqrt{3r}\\
 g&C+A(B-t/40)&r&2/3&\tfrac32[r^2(Ar-1)]^{1/3}
 \end{array}
\]
for $A=a,h$. The derivative of the quotient has the sign of
\[
 -\frac{2-\theta}{4u}T^2+
 (1-\theta)\left(p+\frac t{2u}\right)T-\theta\left(b-\frac{t^2}{4u}\right).
\]
It suffices to check both endpoints and the larger real root if it lies
inside. With $j=2$ for $f$ and $j=3$ for $g$, the last column of the table
gives the following lower bounds at all the test points in that row,
\[
 \lambda^j T^{j-1}-N(T)_+^j\ge 10^{-6}\Delta .
\]
For a rational check, enclose the square root of the discriminant
between consecutive multiples of $10^{-12}$ by squaring. Intersect
the resulting interval for the larger root with $[t-2u,t+2u/a]$.
Retain every nonempty intersection, including a single endpoint.
If $T\in[L,H]$, use $L$ in the first term and
$b+pH-\max(0,L-t,t-H)^2/(4u)$ as an upper bound for $N$.

\lead{Example.}
For row 3, $r=1/M$ and $f$, the larger root exceeds $t+2u/a$.
The two test points are $.736$ and $1.21+.474/4.4$.
The gaps $3rT-N(T)_+^2$ exceed $.884$ and $.000263$,
respectively. In every row $\Delta>0$, so the tabulated bounds
at the endpoints and possible interior maxima imply \eqref{u-eq:UC4}.
This proves Lemma~\ref{lem:quadpath}. \fin

\lead{Arithmetic check.}
For each row the two choices of $r$ give two tests for $f$ and
four for $g$ after including $A=a,h$. The function \texttt{check}
in \texttt{supplement/large/coupled40.py} carries out these tests.
Its input for the constant term is $C$ for $f$ and $C+A(B-t/40)$
for $g$. The last column gives a lower bound on the smallest gap
over the six tests, in units of $10^{-6}$.

\lead{An alternative sign check.}
One can also avoid locating the stationary points. On any subinterval
$[L,H]$ of $[t-2u,t+2u/a]$, the preceding bound for $N$ shows that
the required inequality holds throughout if
\[
 \left(b+pH-\frac{\max(0,L-t,t-H)^2}{4u}\right)_+^j
 <\lambda^j L^{j-1}.
\]
Bisect any interval on which this test is inconclusive.
The script \texttt{independent\_table.py} reads the seven rows from
the TeX source and verifies all $42$ comparisons this way, with at most
$15$ bisections along any branch. This confirms the signs independently
of the stationary-point calculation used for the column $\Delta$.

\clearpage
\subsection{The final comparison}\label{u:finish}
It remains to consider $2.5<A\le9$, $Z\le2.25$. Write $M=1.4$ and set
\[
 g(x)=\frac{x^2}{4+x^2/40},\qquad
 H_E(x,S)=.04023 E\exp\big((x-E)^2/2-g(x-S)\big).
\]
Since $L\ge A-S>0$, \eqref{u-eq:UI1} gives $|\mathcal J(E)|\le H_E(A,S)$.
This function is convex in $A$ since $g''\le1/2$. It is convex in
$S$ for $A-S\ge\sqrt2$. Indeed with $w=x^2/160$,
\[
 g''(x)=\frac{1-3w}{2(1+w)^3},\qquad
 g'(x)^2-g''(x)=\frac{x^2-2(1-3w)(1+w)}{4(1+w)^4}.
\]
For $4\le A\le9$, fix a row of Section~\ref{u:quadtable} with $a\le A\le h$.
Keep $a,h,t,u,E,C_M,B_M,C_E,B_E$ fixed, hence also $d_*=1/(2h)$.
At fixed $S$, maximise $H_E(A,S)$ over $A$ by convexity.
Lemma~\ref{lem:quadpath} bounds $|D_1|$ on $[M,E]$ independently of $A$.
Thus $\mathcal J(M)=\mathcal J(E)-\int_M^E D_1(z)\,dz$ gives
\[
 |\mathcal J(M)|\le V(S):=\max_{x=a,h}H_E(x,S)
   +\int_M^E e^{-vz-cz^2}\,dz .\tag{UC6}\label{u-eq:UC6}
\]
Now let $S$ vary in the interval specified for that row in
Section~\ref{u:seven}. Since $a-S\ge4-2.25>\sqrt2$, the maximum
in \eqref{u-eq:UC6} is convex in $S$. At every fixed $z$, the exponent
in \eqref{u-eq:UC5} is affine in $S$, so the integral is convex too.
Thus $V$ is bounded by its two endpoint values. We recompute
$v,c$ at each endpoint, with no sign restriction on $c$.
This convexity argument precedes any estimate of the integral.

\subsubsection{The integral bound}
On $[x,x+b]$, use the chord of $vz+cz^2$. Its excess over the
quadratic is $c(z-x)(x+b-z)\le c_+b^2/4$. Hence
\[
 \int_x^{x+b}e^{-vz-cz^2}\,dz
 \le b\exp(-vx-cx^2+c_+b^2/4)\frac{1-e^{-p}}p,\qquad
 p=b(v+c(2x+b)).\tag{UC7}\label{u-eq:UC7}
\]
The quotient is one at $p=0$. In the series bounds of Section~\ref{u:scales},
use a lower bound for $e^{-p}$ when $p>0$ and an upper bound when
$p<0$, so the quotient is always bounded above.

\subsubsection{\texorpdfstring{The shorter range $2.5\le A\le4$}{The shorter range 2.5<= A<=4}}
Here use $|D_1(z)|\le e^{-Sz+z^2/2}$ directly from the product.
In \eqref{u-eq:UC6} take $v=S$, $c=-1/2$ and replace the maximum by
$\max\{H_E(2.5,2.25),H_E(4,S)\}$. This is valid by monotonicity
at $2.5$ and preserves convexity. In the first row $E=M$, so the
integral vanishes. A single use of \eqref{u-eq:UC7} suffices in each other row.
\[
 \begin{array}{cc|c|cc|c}
 s&t&E& V(s)<& V(t)< & |\mathcal J(M)|>\\\hline
 0&1.25&1.4&.102&.273&.28\\
 1.25&1.65&1.75&.318&.325&.335\\
 1.65&2.25&2.08&.325&.315&.335
 \end{array}
\]
The last column is from Section~\ref{u:unit} for $s\le S\le t$.
In all cases it contradicts the upper bound.

\clearpage
\subsubsection{\texorpdfstring{The seven comparisons for $4\le A\le9$}{The seven comparisons for 4<= A<=9}}\label{u:seven}
Pair each row below with the identically numbered row in
Section~\ref{u:quadtable}. For $S=S_0,S_1$, compute $v,c$ from \eqref{u-eq:UC5}
and apply \eqref{u-eq:UC7} on four equal subintervals of $[M,E]$.
The last column bounds $|\mathcal J(M)|$ from below throughout $[S_0,S_1]$.
\[
\begin{array}{c|cc|cc|cc|c}
 &a&h&S_0&S_1&V(S_0)<&V(S_1)<&|\mathcal J(M)|>\\\hline
 1&4&5&1/10&.9&.225&.265&.28\\
 2&4&4.4&.9&2.25&.3255&.3255&.328\\
 3&4.4&5&.9&2.25&.3273&.3275&.328\\
 4&5&6&1/12&2.25&.3325&.3334&.335\\
 5&6&7.5&1/15&2.25&.3289&.3317&.335\\
 6&7.5&9&1/18&1.4&.3434&.3436&.35\\
 7&7.5&9&1.4&2.25&.3263&.3287&.335
\end{array}
\]
Indeed $S\ge d\ge1/(2h)$, so these intervals cover every possible
$S$. For rows 1--3 use \eqref{u-eq:UR1} and the stronger lower bounds immediately
following \eqref{u-eq:UR2}. For $A\ge5$ and $S\le1.4$, Section~\ref{u:extra40}
has excluded $Z\ge2.05$ in our remaining range. We therefore have
$|\mathcal J(M)|>.35$ from \eqref{u-eq:UR2}. For $S\ge1.4$ we have $|\mathcal J(M)|>.335$ directly.
This explains the last four rows, including the two that span both ranges.

\lead{The closest comparison.}
Take row 3 at $S=S_1=2.25$. Keep $a=4.4$, $h=5$, $d_*=.1$,
$t=1.21$, $u=.237$ and $E=3.155$. With $M=1.4$,
\[
 \begin{aligned}
 M L_S(M)&=.1+1.4(.2807-1.21\cdot5/40+4.3\cdot.1640)=1.26851,\\
 E L_S(E)&=.1+3.155(.4970-1.21\cdot5/40-4.3\cdot.0379)=.6766709 .
 \end{aligned}
\]
Thus \eqref{u-eq:UC5} gives $c=-657599/1950000$ and $v=33942331/19500000$.
With $b=(E-M)/4=351/800$, the four bounds in \eqref{u-eq:UC7}
are respectively less than
\[
 .06465964,\quad .05178928,\quad .04729794,\quad .04925394 .
\]
Only the fourth interval has $p<0$. Their sum is less than $.213001$.
Since $\max_{x=4.4,5}H_E(x,2.25)<.114471$, we obtain
$V(2.25)<.327472$, whereas $|\mathcal J(M)|>.328$.

\lead{Arithmetic check.}
In \texttt{coupled40.py}, \texttt{edge} bounds $H_E$ at the two values
of $x$ and \texttt{integ} sums the chord bounds. Each row of
\texttt{rows} begins with $a,h,S_0,S_1$ followed by the parameters
$t,u,E,C_M,B_M,C_E,B_E$ and the last three bounds above.

\lead{Exhaustion of the cases.}
Section~\ref{u:path} rules out $Z\ge3$ and, for $A\ge12.75$,
also $Z\ge5/2$. Section~\ref{u:shorter} excludes the remaining
$Z\ge9/4$ when $A\le12.75$. These exclusions put every $A\ge9$
in one of the two ranges of Lemma~\ref{lem:loss}, contradicting
\eqref{u-eq:U10} and \eqref{u-eq:U11}. The comparisons of this subsection exclude
every remaining $A\le9$.

Hence $\sigma^2\le1$ implies $D=0$ for all $m\ge40$, proving
Proposition~\ref{prop:uniform}. \fin

\clearpage
\section{The five smallest degrees}\label{sec:low}

\begin{proposition}[Degrees two through six]\label{prop:low}
Let $P$ be a complex polynomial of degree $2\le n\le6$ with a simple
zero $a$. If $S_2(P)T_2(P,a)\le1$, then the zeros form a regular
$n$-gon up to similarity and $S_2(P)T_2(P,a)=1$.
\end{proposition}

In degrees two and three the coefficients give the result directly.
For a quartic, evaluation at the centroid detects the phases lost by
taking absolute values of the coefficients separately. In degrees five
and six we project the primitive onto a direction chosen using the
imaginary part of the reciprocal mean. The resulting quartic in $z=(\Ima\mu)^2$ has a
concave tail $p_2+p_3z+p_4z^2$. Bounding this tail at its endpoints
reduces the comparison to a quadratic.

\subsection{Quadratic and cubic polynomials}\label{sec:low-cubic}
For $n=2$ each root is at distance $S_2$ from the unique critical point,
the midpoint. For $n=3$ translate the centroid to zero and rotate the
mark to $a\ge0$. Let $b_1,b_2$ be the other roots.
Write $b_{1,2}=-a/2\pm v$, $r=a^2$, $t=|v|^2/3$. The critical points
are $\pm w$ with $w^2=r/4+v^2/3$, by differentiating
$(z-a)((z+a/2)^2-v^2)$. Thus $S_2^2=r/2+2t$. Combining the two
reciprocal squares and applying the triangle inequalities gives
\[
 S_2^2 T_2^2=\frac{(r/2+2t)(r+|w|^2)}{|r-w^2|^2}
 \ge\frac{(r/2+2t)(r+|r/4-t|)}{(3r/4+t)^2}\ge1 .
\]
In the final fraction the numerator minus denominator is
$(r/4-t)(r/4+3t)$ for $t\le r/4$, and $(t-r/4)(3r/4+t)$ otherwise.
Equality forces $t=r/4$ and $|w|^2=|r/4-t|=0$, giving the centred
equilateral triangle. At fixed $r,t$ the first inequality is sharp
whenever $v$ is purely imaginary, as used in Section~4.

\subsection{The quartic and its value at the centroid}\label{sec:low-quartic}
Use the normalisation with $T_2(P,a)=1$ described in Lemma~\ref{lem:normalisation}.
Assume $\sigma^2\le1$. If $D>0$, we shall derive incompatible bounds
on the value $|P(v)|$ at the centroid.

\paragraph{The coefficient constraints.}
In the coordinate $t=a-z$ the mark is at zero and the other roots
are $d_j=a-z_j$. Let $v=a$ be their full centroid including the mark.
An additional common rotation of all four points will be allowed,
so $v$ may become complex. Write $r_i$ for the reciprocals of the
three critical points in these coordinates. The variables in this
subsection are local. In particular $A=|v|^2$, $V=\E|d|^2$ averages the
three unmarked entries, $\mu=\E r$ and $P$ is the monic quartic with
roots $0,d_1,d_2,d_3$.
Put $R=\prod_i r_i$ and $G=|R|$. Then $\E|r|^2=1$ and
$3V/4=\sigma^2+A$. Comparing coefficients in
$P'(t)=4\prod_i(t-1/r_i)$ gives
\[
 e_1(d)=4v,\quad v=e_2(r)/(3R),\quad e_2(d)=6\mu/R,\quad e_3(d)=4/R.
\]
AM--GM gives $G\le1$ and $(4/G)^{2/3}\le V\le4(1+A)/3$.
Writing $d_*=\E d=4v/3$ and expanding around this mean gives
\[
 |e_2(d)-3d_*^2|=\tfrac12\left|\sum_j(d_j-d_*)^2\right|
 \le\tfrac32(V-|d_*|^2).
\]
Substituting $e_2(d)$ and the upper bound on $V$ yields
\[
 G^2(1+A)^3\ge27/4,\qquad
 |9\mu/R-8v^2|\le3-A,\qquad 8/9<A\le3 . \tag{L4.1}
\]
For the lower endpoint use $(1+8/9)^3<27/4$.

\clearpage
\paragraph{The reciprocal mean stays away from zero.}
We claim $|\mu|^2>1/2$. The same centred bound for $r$ gives
$\sqrt A G=|e_2(r)|/3\le|\mu|^2+(1-|\mu|^2)/2$. For $A\le3/2$ this implies
\[
 |\mu|^2\ge2\sqrt{\frac{27A}{4(1+A)^3}}-1>1/2,
\]
since $A/(1+A)^3$ decreases for $A>1/2$ and at $A=3/2$ the radicand
is $81/125>9/16$. For $A\ge3/2$, use
$9|\mu|/G\ge8A-(3-A)$ from (L4.1) to obtain
\[
 |\mu|\ge G(A-1/3)\ge\frac{\sqrt{27}}2\frac{A-1/3}{(1+A)^{3/2}} .
\]
The last expression increases up to $A=3$ and its square at $A=3/2$
is $147/250>1/2$.

\paragraph{Centred reciprocal coordinates.}
Rotate to make $\mu>0$. Suppose $D=1-\mu^2>0$ and put
$w=D/\mu^2\in(0,1)$, $p_0=1+w$. Write
\[
 r_i=\frac{1+\sqrt w\,z_i}{\sqrt{p_0}},\quad
 \E z=0,\quad \E |z|^2=1,\qquad
 E=\tfrac13 e_2(z),\quad F=e_3(z).
\]
Here $z_i$ are the normalised deviations of the three reciprocals.
The identity $E=-\E z^2/2$ and AM--GM give $|E|\le1/2$, $|F|\le1$.
The next two quantities encode $e_2(r)$ and $R$, respectively. Define
\[
 J=1+wE,\qquad W=1+3wE+w^{3/2}F,\qquad
 j=|J|^2,\quad b=|W|,\quad Z=J^2/W .
\]
Expanding the symmetric functions gives $e_2(r)=3J/p_0$ and
\[
 v=\sqrt{p_0}J/W,\quad R=W/p_0^{3/2},\quad
 A=p_0j/b^2,\quad G=b/p_0^{3/2}.
\]
The second inequality in (L4.1) becomes $p_0|9W-8J^2|\le3b^2-p_0j$. Since $b/p_0=|Z|/A$, it gives a disk restriction
\[
 |9-8Z|\le k|Z|,\qquad k=3/A-1,\qquad
 |\Ima Z|\le\frac{9k}{64-k^2}. \tag{L4.2}
\]
Indeed $0\le k<19/8$, and squaring the first inequality gives
$(64-k^2)|Z|^2-144\Rea Z+81\le0$. This disk has real centre
$72/(64-k^2)$ and radius $9k/(64-k^2)$.

\paragraph{The central identity.}
Evaluate the quartic at $v$. After extracting $p_0^2/W^2$, the remaining
expression is $4J-6Z+3Z^2$, giving
\[
 -P(v)=4v/R-6\mu v^2/R+3v^4
 =\frac{p_0^2}{W^2}\left[1+4wE+3(1-Z)^2\right].
\]
Call the bracket $C$. The mean squared distance of the four zeros
from $v$ is $\sigma^2$, so AM--GM gives
\[
 \boxed{\Rea C\le |C|=\frac{b^2}{p_0^2}|P(v)|
 \le\frac{b^2}{p_0^2}(\sigma^2)^2\le\frac{b^2}{p_0^2}.} \tag{L4.3}
\]
We now prove $\Rea C>b^2/p_0^2$. When $w$ is small we control
$|1-Z|$. For larger $w$ only the imaginary part of $Z$ can reduce
$\Rea(1-Z)^2$, so the disk in (L4.2) suffices near the upper end of the range.

\clearpage
\paragraph{Small dispersion, $0<w\le1/8$.}
Write $x=\Rea E$. Since $\sqrt w<.36$, we have
\[
 1-1.86w\le b\le p_0^{3/2},\qquad
 |1-Z|=\frac{w|E+\sqrt w F-w E^2|}{b}\le\frac{.90w}{b}.
\]
Also $|1+3wE|\ge b-.36w>0$. Expanding this squared modulus and
using $|E|\le1/2$ yields
\[
 1+4wx\ge\tfrac13+\tfrac23(b-.36w)^2-\tfrac32 w^2 .
\]
Thus $\Rea C-b^2/p_0^2$ is bounded below by
\[
 f(b)=\tfrac13+\tfrac23(b-.36w)^2-\tfrac32w^2
 -b^2/p_0^2-2.43w^2/b^2.
\]
The quadratic coefficient $2/3-1/p_0^2$ is negative and $-b^{-2}$ is
concave for $b>0$, so it suffices to check the endpoints. At $b=p_0^{3/2}$
expand $p_0^3$ and use $1\le b<1.2$. Dropping nonnegative terms gives
\[
 f(b)/w\ge 1-\tfrac43(.36)(1.2)-2.43/8>0 .
\]
At $b=1-1.86w>.76$ use $(1-2.22w)^2\ge1-4.44w$ and
$(1-b^2/p_0^2)/w=2.86(2-.86w)/p_0^2$. Therefore
\[
 f(b)/w\ge
 \frac{2.86(2-.86/8)}{(9/8)^2}-2.96-\frac{1.5}{8}
 -\frac{2.43}{8(.76)^2}>0 .
\]
This contradicts (L4.3).

\paragraph{Two lower bounds for the remaining range.}
Suppose $1/8\le w<1$. Define $I=|\Ima Z|$ and
$g=\sqrt{27A/(4(1+A)^3)}$. Since $1+4w\Rea E=2j-1-2w^2|E|^2$,
\[
 \Rea C-b^2/p_0^2
 \ge j\left(2-\frac1{p_0 A}\right)-1-\tfrac12w^2-3I^2 . \tag{L4.4}
\]
The coefficient of $j$ is positive. The bounds $|J|\ge1-w/2$ and
$j=p_0^2 A G^2\ge p_0^2 g^2$ from (L4.1) therefore bound (L4.4)
below by $\max(B_1,B_2)-3I^2$, where
\begin{align*}
 B_1&=(1-w/2)^2(2-1/(p_0 A))-1-w^2/2,\\
 B_2&=\frac{27p_0(2p_0 A-1)}{4(1+A)^3}-1-w^2/2.
\end{align*}

\paragraph{Moderate centroid, $8/9<A\le1.3$.}
For fixed $w$, $B_2$ takes its minimum over $[8/9,1.3]$ at an endpoint. Indeed the derivative in $A$ has the sign of $2p_0+3-4p_0 A$. At both endpoints $B_2$ is convex in $w$, and at $w=1/8$ its value exceeds $.11$ and its slope exceeds $2.5$. These comparisons are direct substitutions using
\[
 \partial_w B_2=\frac{27(4p_0 A-1)}{4(1+A)^3}-w .
\]
Consequently $B_2>.11+2.5(w-1/8)$.

For $1/8\le w\le1/4$, (L4.1) implies $b^2\ge(27/4)(9/8)^3/(2.3)^3>.78$. Hence
\[
 3I^2\le 3|1-Z|^2\le
 \frac{3w^2(.5+.5+1/16)^2}{.78}<5w^2 .
\]
The line $.11+2.5(w-1/8)$ exceeds $5w^2$ at both endpoints and
therefore throughout. For $w\ge1/4$, (L4.2) with $k\le19/8$ gives
$3I^2<.41$ while $B_2>.422$. Thus the single estimate $B_2>3I^2$
suffices on the moderate range.

\clearpage
\paragraph{Larger centroid, $1.3\le A\le3$.}
Here we need both estimates. For fixed $A$ on this range the derivative
\[
 \partial_w B_1=(1-w/2)\left(\frac{1-w/2}{p_0^2A}
                       -2+\frac1{p_0 A}\right)-w
\]
is negative on $0\le w\le1$, since the bracket is at most $2/A-2$.
For the other bound, $\partial_w^2 B_2=27A/(1+A)^3-1>0$ and the initial slope
is positive. The crossing solves
\[
 1-w/2=p_0g,\qquad p_0=\frac{3}{1+2g},
\]
since $B_1-B_2$ is the difference of $(1-w/2)^2$ and $p_0^2g^2$
times the positive factor $2-1/(p_0 A)$. As $1/4<g<1$ the crossing
lies in $1\le p_0\le2$. Before it $B_1$ is at least the common value,
and after it $B_2$ is at least this value. This gives a lower bound
uniform in $w$.

Put $s=\sqrt{3A/(1+A)}$, so $1.3\le s\le1.5$ and $2g=s(3-s^2)$. Substitution at the crossing gives
\[
 B_1=B_2=\frac{3N(s)}{4(1+3s-s^3)},\qquad
 N(s)=s^6-9s^4-4s^3+27s^2+12s-31 .
\]
To compare this lower bound with the disk radius it suffices to split
the $s$-interval once. Indeed $N$ is concave since $N''=30s^4-108s^2-24s+54
\le -40.5s^2-24s+54<0$ on this interval, using $s^2\le2.25$. Its values at $1.3,1.45,1.5$ exceed $.56,.48,.078$, respectively. The denominator factor $1+3s-s^3$ is decreasing.

For $1.3\le s\le1.45$ use $A\ge1.3$ in (L4.2) to obtain
\[
 \max(B_1,B_2)\ge\frac{3(.48)}{4(2.704)}>.13,\qquad
 3I^2\le3\left(\frac{9(17/13)}{64-(17/13)^2}\right)^2<.11 .
\]
For $1.45\le s\le1.5$ we have $A=s^2/(3-s^2)>2.3$, giving
\[
 \max(B_1,B_2)\ge\frac{3(.078)}{4(2.302)}>.025,\qquad
 3I^2\le3\left(\frac{9(7/23)}{64-(7/23)^2}\right)^2<.006 .
\]
Hence the right side of (L4.4) is strictly positive in every remaining case, contradicting (L4.3).
Thus $D>0$ is impossible. All critical points coincide at $v$, so the
monic quartic in these coordinates is $(t-v)^4-v^4$. Its zeros form
a square. \fin

\subsection{A common comparison for degrees five and six}\label{sec:low-common}
For $m=4$ and $5$, use the normalisation with $T_2(P,a)=1$
described in Lemma~\ref{lem:normalisation}. Assume $\sigma^2\le1$ and $D>0$.
Write $\delta_i=(X_i-\mu)/\sqrt D$,
$D_t=t^2D$, $w=1-t\mu$ and
\[
 B_{m,j}(w)=\binom mj^{-1}\sum_{k=j}^m\binom kj w^{k-j}.
\]
The integrated expansion in Section~8 is valid also in these dimensions.
With $e_j=e_j(\delta)$ it gives
\[
 nF(t)=\sum_{k=0}^m w^k+
 \sum_{j=2}^m(-1)^j D_t^{j/2} e_j B_{m,j}(w),\qquad t\ge0 .
\]
The term with $j=1$ vanishes. We estimate the first sum by projection
and the correction terms by their moduli. An independent upper bound
from the original zeros uses a logarithmic estimate on $G$.
Near equality we retain the modulus of the entire first sum.

\clearpage
\paragraph{Ranges of the real variables.}
After conjugation if necessary write
\[
 X_i=(a-\xi_i)^{-1},\quad \mu=\E X=s-\ii y,\quad y\ge0,\quad
 z=y^2,\quad D=1-s^2-z,\quad G=\prod_i|X_i|.
\]
Here $\E$ averages the $m$ critical entries.
We have $\E|X|^2=1$, $G\le1$, $\E\xi=0$ and $\E|\xi|^2\le V=(m-1)/m$.
By centring $a\le\sqrt m$ and $|\xi_i|^2\le(m-1)\E|\xi|^2$.
Since $|1-a\mu|^2\le VD<1$, both $a$ and $s$ are positive.
The minimum of $|1-t\mu|^2$ over real $t$ is $z/(s^2+z)$.
Hence $z\le VD(s^2+z)$ and
\[
 s>0,\qquad z\le VD,\qquad
 z\le\frac{(m-1)(1-s^2)}{m+(m-1)s^2} . \tag{L1}
\]
Indeed, expansion gives $[1+2(m-1)s^2]z+(m-1)z^2\le(m-1)s^2(1-s^2)$,
and $1+2(m-1)s^2\ge s^2[m+(m-1)s^2]$ since $s\le1$.

For $t\ge0$, $F(t)=\int_0^1\prod_i(1-utX_i)\,du$ satisfies
\[
 n|F(t)|=G\prod_{j=1}^m|a-t-z_j|\le G C_t(a),\qquad
 C_t(a)=\left(\frac{n+n(a-t)^2-t^2}{m}\right)^{m/2}. \tag{L2}
\]
This follows from $F(t)=-P(a-t)/(tP'(a))$ by AM--GM on the
unmarked squared distances. Continuity at $t=0$ gives $n\le C_0(a)$,
so $.70<a\le2$ in degree five and $.84<a\le\sqrt5<2.237$ in degree six.

\paragraph{Five product bounds in each degree.}
For each row below, whenever $s\ge b$, we claim
\[
 G\le e^{g_i(a,s)},\qquad
 g_i(a,s)=m[A+B+Cs+Ea+K(a^2+V)]. \tag{L3}
\]
The five rightmost columns give coefficients multiplied by $10^5$.

\begin{center}\small
\begin{tabular}{ccrrrrrr}
\toprule
$n$&$i$&$b$&$10^5A$&$10^5B$&$10^5C$&$10^5E$&$10^5K$\\\midrule
5&1&0&$-5867$&23859&18174&$-36129$&0\\
5&2&0&56500&1852&24051&$-90402$&10895\\
5&3&.75&$-14232$&22787&26052&$-34358$&0\\
5&4&.90&$-22787$&25965&24245&$-27344$&0\\
5&5&.95&$-23500$&26500&22000&$-25000$&0\\\midrule
6&1&0&$-9618$&25400&17946&$-33683$&0\\
6&2&0&36704&10148&19390&$-73590$&7422\\
6&3&0&66154&1986&19945&$-94857$&11387\\
6&4&.80&$-15670$&23708&24702&$-32588$&0\\
6&5&.85&$-23128$&27609&21809&$-26225$&0\\\bottomrule
\end{tabular}
\end{center}
Write $x=|X_i|$ and $u=\re X_i/x$. Since $a+|\xi_i|\le(2m-1)/\sqrt m$
and $\sum |X_i|^2=m$, the radial interval satisfies
\[
 L=\frac{\sqrt m}{2m-1}\le x\le \sqrt{m-(m-1)L^2}.
\]
For $v=\Ima X_i$ the centred bound $|X_i-\mu|^2\le(m-1)D$ gives
\[
 2sx u\ge x^2+ms^2-(m-1)+my^2+2vy
 \ge Vx^2+ms^2-(m-1),
\]
since $my^2+2vy\ge-v^2/m\ge-x^2/m$. After division by $2sx$ this
lower bound on $u$ increases with $s$ because $Vx^2\le m-1$.
\clearpage
\subsubsection*{Verification of the product bounds}
Put $u_-=-1$ if $b=0$, and $u_-=(Vx^2+mb^2-m+1)/(2bx)$ otherwise.
For $s\ge b$ we have $u_-\le u\le1$. The expression below is affine in $u$,
so it suffices to show at $u=1,u_-$ that
\[
 f(x)=A+Bx^2+(Cx+E/x)u+K/x^2\ge\log x. \tag{L4}
\]
Averaging proves (L3) since $\E x^2=1$, $\E(xu)=s$,
$\E(u/x)=\re\E(1/X_i)=a$ and $\E x^{-2}\le a^2+V$, with $K\ge0$.
Each product row is therefore an upper estimate of $\log G$
using the known first and second moments.
For $n=5,6$ respectively enlarge the radial interval to $[2/7,1.94]$
and $[.24845,2.1802]$. After substituting $u=1$ or $u=u_-(x)$, each integer $j$ below brackets a
root of $f'(x)-1/x$ between $j/10^4$ and $(j+1)/10^4$. The signs at
the endpoints are opposite, except that $10000$ denotes the exact
root $x=1$. In each cell the number of roots listed equals the number
of coefficient sign changes after clearing the positive denominator.
By Descartes' rule these are all positive roots, even those outside the
required interval.
\begin{center}\small
\begin{tabular}{ccll}
\toprule
$n$&$i$&$u=1$&$u=u_-$\\\midrule
5&1&4349,\ 9731&17889\\
5&2&3997,\ 8220,\ 18678&95829\\
5&3&4261,\ 9216&12966\\
5&4&3131,\ 9640&2778,\ 11441\\
5&5&2785,\ 10000&4295,\ 11120\\\midrule
6&1&3968,\ 9708&17209\\
6&2&3652,\ 6155,\ 10788&30150\\
6&3&3796,\ 8466,\ 21291&83769\\
6&4&3926,\ 9427&12880\\
6&5&2955,\ 9685&11960\\\bottomrule
\end{tabular}
\end{center}
At each radial endpoint and the listed left endpoints inside the interval,
except for the exact root, direct substitution gives $f(x)-L(x)>1/20000$
where truncation of $2\operatorname{arctanh} w$ and a geometric tail bound give
\[
 \log x\le L(x)=2\sum_{j=0}^{9}\frac{w^{2j+1}}{2j+1}
       +\frac{2|w|^{21}}{21(1-w^2)},\qquad w=\frac{x-1}{x+1}.
\]
In each row the coefficients of $x^2,x^{-1},x^{-2}$ in $f$ have
moduli at most $1,1,.2$, respectively. Thus
$|(f-\log)''|\le2+2/x^3+1.2/x^4+1/x^2<1000$.
Taylor expansion at a stationary point shows that replacing it by
its listed left endpoint costs at most $500(10^{-4})^2<1/20000$.
At the exact stationary point $n=5$, row 5, $x=u=1$, equality holds.
This proves (L4) on both radial intervals.

\paragraph{How to read the comparisons.}
In each of the next two subsections a table assigns a point $t$ to a range
of $(a,s)$. We prove $G C_t(a)\le H<n|F(t)|$ there, contradicting (L2).
Here $H$ is a scalar upper bound local to each table. Each comparison uses
two sets of coefficients. A product row bounds $G$ for all $s\ge b$.
A comparison row fixes a projection and the coefficients used to control
its error on a shorter interval $l\le s\le h$. The product row
can change as $a$ varies at fixed $s$, so the rules for
choosing product rows follow each set of comparisons.
The supplementary scripts \texttt{hand.py} and \texttt{proof.py}
reproduce the rational comparisons for degrees five and six, respectively.
\clearpage
\subsection{The quintic}\label{sec:low-quintic}
\paragraph{Retaining the phase of the primitive.}
For the elementary symmetric sums of the centred list $\delta$, we have
\[
 |e_2|\le2,\qquad |e_3|\le8/(3\sqrt3)<1.54,\qquad |e_4|\le1.
\]
These bounds follow from Section~6 in dimension four.

With $w=1-t\mu=x+\ii ty$, $U=t^2z$ and $D_t=t^2D$, the common
expansion gives
\[
 5F(t)=\sum_{j=0}^4 w^j+
 \frac{D_t e_2}{6}(1+3w+6w^2)
 -\frac{D_t^{3/2}e_3}{4}(1+4w)+D_t^2e_4 . \tag{L5.1}
\]
Write the first sum as $A_0+\ii y B_0$, where
\[
\begin{split}
 A_0&=1+x+x^2+x^3+x^4-U(1+3x+6x^2)+U^2,\\
 B_0&=t[1+2x+3x^2+4x^3-U(1+4x)].
\end{split}
\]
Project onto the unit direction $(1+\ii ky)^2/(1+k^2 z)$. Its real and
imaginary parts are $(1-k^2z)/(1+k^2z)$ and $2ky/(1+k^2z)$. Thus the
projection is rational in $z$, although the phase depends on $y$.
Using positive $d$ and the constants $L,J$ below gives
\[
 5|F(t)|\ge \frac{(1-k^2z)A_0+2kzB_0}{1+k^2z}-W,\tag{L5.2}
\]
\[
 W=\frac{D_t}{3}(1+3x+6x^2+LU)
 +.385 D_t\frac{d+D_t/d}{2}(1+4x+JU)+D_t^2.
\]
Here $\sqrt{D_t}\le(d+D_t/d)/2$. For $p=1+3x+6x^2$,
$|1+3w+6w^2|^2=p^2+U(-3+36x+72x^2+36U)$.
Also $|1+4w|^2=(1+4x)^2+16U$. Thus it suffices to check
$2Lp\ge-3+36x+72x^2+36U$ and $J(1+4x)\ge8$. For each row use
$x_{\min}=1-t_{\max}h$ on the left, $x_{\max}=1-t_{\min}l$ and
$U_{\max}=3t_{\max}^2(1-l^2)/(4+3l^2)$ on the right.

\paragraph{Comparison table.}
Use rows 1--3 for $.70\le a\le .91$, rows 4--9 and 13 for
$.91\le a\le1.16$, and rows 10--12 for $1.16\le a\le2$. Choose the row
containing $s$ and set $r=(h-s)/(h-l)$, $H=rM+(1-r)N$.
On row 13 take $t=\min(a,1)$ and $H=((5-t^2)/4)^2$.
\begin{center}\small
\begin{tabular}{crrrrrrrrr}
\toprule
Row&$l$&$h$&$t$&$k$&$d$&$L$&$J$&$M$&$N$\\\midrule
1&0&.75&.50&.50&.40&11&3&1.96&1.96\\
2&.75&.90&.60&.52&.34&6&3&1.65&1.65\\
3&.90&1&.75&.53&.24&5&4&1.31&1.31\\\midrule
4&0&.75&.65&.65&.50&15&3&1.45&1.45\\
5&.75&.90&.70&.57&.39&7&4&1.40&1.438\\
6&.90&.93&.80&.54&.32&4&4&1.23&1.246\\
7&.93&.95&.86&.53&.29&3&5&1.153&1.161\\
8&.95&.97&.91&.52&.25&2&6&1.094&1.099\\
9&.97&.98&.94&.51&.21&1&7&1.063&1.064\\\midrule
10&0&.75&.70&.70&.49&16&3&1.372&1.372\\
11&.75&.90&.84&.62&.47&7&5&.99&1.14\\
12&.90&1&.95&.55&.30&4&7&.97&.97\\
13&.98&1&variable&--&--&2&8&--&--\\\bottomrule
\end{tabular}
\end{center}
\newpage
\subsubsection*{Reduction to a quadratic in $z=y^2$}
For rows 1--12 put $s=h-(h-l)r$, $0\le r\le1$. By (L1) we can use the
same interval $0\le z\le Z=3(1-l^2)/(4+3l^2)$ for every $r$. To prove
$5|F(t)|>H$ it suffices by (L5.2) to prove positivity of
\[
 P_*=(1-k^2z)A_0+2kzB_0-(1+k^2z)(W+H)=\sum_{j=0}^4 p_j(r)z^j.
\]
Only the product of $-k^2z$ with the cubic term of $W$ contributes
to $z^4$, whose coefficient is $-.385\,k^2Jt^6/(2d)<0$. Thus the tail
$p_2+p_3z+p_4z^2$ is concave in $z$ and lies above the lesser of its
endpoint values. We test the polynomial on the whole rectangle, even
though the original modulus estimate is only needed where $D_t\ge0$.

\textbf{Arithmetic for the five coefficients.}
For $f(r)=\sum_{i=0}^n c_i r^i$ write
$\mathfrak m(f)=\min_{0\le j\le n}\sum_{i=0}^j c_i$. Then $f(r)\ge\mathfrak m(f)$ since the partial sums have weights $1-r,r(1-r),\ldots,r^{n-1}(1-r),r^n$.
Here each $p_j$ has degree at most five. The following entries $b_j$ are
lower bounds for $\mathfrak m(p_j)$, except for the starred entry which bounds $p_0$
directly. They follow by substitution into (L5.2) and addition of at most six
coefficients per column. In particular one can expand each power
$(1-ts)^i$ as $[1-th+t(h-l)r]^i$.
\begin{center}\small
\begin{tabular}{crrrrrr}
\toprule
Row&$b_0$&$b_1$&$b_2$&$b_3$&$b_4$&margin $\times10^6$\\\midrule
1&.200&.276&.18&$-.02$&$-.006$&200000\\
2&.055&.133&$-.021$&$-.121$&$-.022$&55000\\
3&.022&$-.096$&$-.354$&$-.727$&$-.161$&10191\\
4&.146&.097&.715&.089&$-.037$&146000\\
5&.010&.065&.133&$-.250$&$-.076$&10000\\
6&.0069&.057&$-.197$&$-.777$&$-.184$&6900\\
7&.0025&.029&$-.289$&$-1.557$&$-.378$&2500\\
8&.00161&$-.0071$&$-.485$&$-2.944$&$-.710$&131\\
9&.00193&$-.0275$&$-.793$&$-4.862$&$-1.152$&593\\
10&$.026^*$&$-.066$&.997&.191&$-.068$&24907\\
11&.014&$-.012$&.629&$-.619$&$-.277$&11230\\
12&.034&$-.093$&.099&$-3.557$&$-.999$&23994\\\bottomrule
\end{tabular}
\end{center}
For row 10 put $q=r-1/4$ and write $p_0=\sum c_iq^i$. Expansion gives
$c_0>.027$, $|c_1|<.029$, $c_2>.729$, $0<c_3<1.364$ and
$c_4+.75\min(c_5,0)>0$, with $c_4>0$ and $c_5<0$.
Thus $p_0\ge .027-.029|q|+.388q^2>.026$ by completing the square.

\textbf{The last column.}
Set $b=b_2+\min(0,Z(b_3+Zb_4))$. By concavity,
\[
 \boxed{P_*\ge b_0+b_1z+bz^2.}\tag{L5.3}
\]
For row 10 use $b_0-b_1^2/(4b)$ since $b>0$. In all other rows use
$b_0+Z\min(0,b_1+Z\min(0,b))$. This follows by bounding the linear
factor in $z(b_1+bz)$ first. The last column rounds these lower bounds
down after multiplication by $10^6$. For example, in row 8 the six partial sums for $p_0$, multiplied by $10^6$
and rounded down, are $1896,4282,1628,1614,1616,1616$. Thus
$b_0=.00161$ is valid. Here
$Z=117/2683$ and $b>-.615$, so even
$.00161-.0071Z-.615Z^2>.00012$. This proves the strict lower bounds.
\newpage
\subsubsection*{A direct estimate near the regular pentagon}
On row 13 take $.98\le s\le1$ and $.91\le t\le1$. The goal is the stronger
estimate
\[
 \boxed{5t|F(t)|\ge tH+.009D+.99(1-t)^2,\qquad
 H=((5-t^2)/4)^2.}\tag{L5.4}
\]
Here we avoid projection and keep the entire geometric sum. Write
$\delta=1-s$, $\epsilon=1-t$. Then $D+z=1-s^2\le.04$.
The covariance inequality $|1-a\mu|^2\le3D/4$ gives
$z\le3D/4$ by (L1). Consequently $\delta=(D+z)/(1+s)\le D$.
Since $2\epsilon t\delta+t^2\delta^2\le(.18+.02)D$, we get
\[
 |w|^2=(\epsilon+t\delta)^2+t^2z\le\epsilon^2+.95D.
\]
Independently $|w|^2\le .11^2+3(.04)/7<.18^2$ since
$z\le3(D+z)/7$. Thus $|w|^5\le.006(\epsilon^2+D)$ and
\[
 t\left|\sum_{j=0}^4 w^j\right|
 =\frac{|1-w^5|}{\sqrt{1-D}}
 \ge (1-.006(\epsilon^2+D))(1+D/2)
 \ge 1+.493D-.007\epsilon^2. \tag{L5.5}
\]

\textbf{The error terms.}
Let $E_*$ be $t$ times the sum of the absolute values of the last three terms
of (L5.1). Use $L=2,J=8$ in the estimates following (L5.2), keeping
$\sqrt{D_t}$ exactly. We obtain
\[
 \frac{E_*}{D}\le
 \frac{t^3}{3}(1+3x+6x^2+2t^2z)
 +.385t^4\sqrt D(1+4x+8t^2z)+t^5D.
\]
Every summand increases with $t$. Indeed the derivatives of
$t^3(1+3x+6x^2)$ and $t^4(1+4x)$ with $x=1-ts$ are
$30t^2x^2$ and $20t^3x$, respectively. At $t=1$, using
$\delta\le.02$, $\sqrt D\le.2$, $D\le.04-z$, and $z\le.018$, this gives
\[
 \frac{E_*}{D}\le
 \frac{1+.06+.0024+2z}{3}+.077(1.08+8z)+.04-z<.484.
\]
Combining with (L5.5) yields $5t|F(t)|\ge1+.009D-.007\epsilon^2$.
Finally
\[
 1-tH=\frac{\epsilon^2}{16}(20-5\epsilon^2+\epsilon^3)
 \ge\epsilon^2
\]
for $0\le\epsilon\le.09$, proving (L5.4). In particular the lower bound is
strict whenever $D>0$, even when $t=1$.
\paragraph{Monotonicity in higher degrees.}
For the multipliers $B_{m,j}$ of Section~\ref{sec:low-common}, expansion
and integration give
\[
 t^{j+1}B_{m,j}(1-ts)
 =(m+1)\int_0^t u^j(1-su)^{m-j}\,du .
\]
Indeed expand $1-su=1-u/t+(u/t)(1-ts)$ and integrate each term.
Thus the derivative is $(m+1)t^j(1-st)^{m-j}\ge0$ when $0\le st\le1$.
The two derivatives above are the $m=4$ instances after clearing binomial
denominators. The case $m=5$ will serve the same purpose for the sextic.
\newpage
\subsubsection*{Root-side upper bounds and conclusion}
For each range of $a$ below use the row containing $s$. The upper comparison will give $G C_t(a)\le H$.
For fixed $t$, $\log C_t(a)$ is convex when $|a-t|\le\sqrt{1-t^2/5}$ and
its second derivative is always at least $-1/[2(1-t^2/5)]$. These facts follow by
differentiating $2\log(1-t^2/5+(a-t)^2)$.

\textbf{Rows 1--3, $.70\le a\le.91$.} Use $G\le1$ and test the endpoints $.70,.91$.

\textbf{Row 4, $.91\le a\le1.16$.} Use product row 1 and test both endpoints
by log convexity. The same convexity applies on $[1.16,1.33]$ below.

\textbf{Rows 5--9, $.91\le a\le1.16$.} Use product rows $3,4,4,5,5$ respectively.
Here $K=0$. Put $a_0=-(A+B+Cs)/E$, so $g_i(a_0,s)=0$.
Bound by $C_t(a)$ to the left of $a_0$ and by $C_t(a)e^{g_i(a,s)}$ to its right.
The three candidates are $C_t(.91),C_t(a_0),C_t(1.16)e^{g_i(1.16,s)}$.
Indeed $.81<a_0\le1$ and both expressions are log convex on $[.81,1.16]$,
so enlarging the right interval to start at $a_0$ is allowed if $a_0<.91$.
\textbf{Rows 10--12, $1.16\le a\le2$.}
Use product row 1 on $[1.16,1.33]$ and row 2 on $[1.33,2]$.
In the latter interval $8K=.8716$ exceeds the possible negative curvature
of $\log C_t(a)$, which is at most $1/(2(1-.95^2/5))$ in magnitude
when negative. Thus $\log C_t(a)+g_2(a,s)$ is convex there. Test both
ends of each interval.

\textbf{Endpoint arithmetic for rows 1--12.}
Each candidate is convex in $s$. For fixed endpoints this follows from
the exponential of an affine function. At $a_0$ use convexity of $C_t$
composed with an affine map. Since $H$ is affine in $s$, only $s=l,h$
need checking. For a candidate $C_t(a)e^g$ at either endpoint set
\[
 T_{5}(-g)=\sum_{j=0}^{5}\frac{(-g)^j}{j!}.
\]
Use $g=0$ for an unweighted candidate. Direct substitution gives the following
lower bounds for $10^6(H-C_t(a)/T_5(-g))$, rounded down at the least favourable
endpoint. All denominators are positive. Taylor's theorem gives
$T_5(-g)\le e^{-g}$, proving the required comparisons.
\begin{center}\small
\begin{tabular}{crrrrrr}
\toprule
Row&1&2&3&4&5&6\\
Bound&6644&11279&7263&13797&1398&3246\\\midrule
Row&7&8&9&10&11&12\\
Bound&550&630&322&4005&8737&11871\\\bottomrule
\end{tabular}
\end{center}
\textbf{Row 13, $.91\le a\le1.16$ and $.98\le s\le1$.}
Choose $t=\min(a,1)$. If $a\le1$, then $C_t(a)=H$ and $G\le1$.
For $a\ge1$, product row 5 gives exactly
\[
  \log G\le -(a-1)-.88(1-s).
\]
As $t=1$ and $a-1\le .16$,
\[
 \log C_1(a)=2\log(1+5(a-1)^2/4)
 \le \tfrac52(a-1)^2\le a-1 .
\]
Thus $G C_1(a)\le1=H$. Only this row needs to reach equality.

\textbf{Conclusion.} Every admissible $(a,s)$ with $D>0$ is covered. Equations
(L2), (L5.2), (L5.4) and the comparisons give $H<5|F(t)|\le H$, a contradiction.
Thus $D=0$ and the normalised quintic is $P(\zeta)=\zeta^5-1$. Undoing the translation,
rotation and dilation gives a regular pentagon. Conversely all five roots
of a regular pentagon have the same distance from its centroid and the four
critical points are at that centroid, giving equality. \hfill$\square$

\clearpage
\subsection{The sextic}\label{sec:low-sextic}
\paragraph{The third symmetric coefficient in five variables.}
Put $\delta_i=(X_i-\mu)/\sqrt D$ and write $e_j$ for the elementary
symmetric functions of the five $\delta_i$. The bounds of Section~6 give
\[
 |e_2|\le5/2,\qquad \boxed{|e_3|\le5/2},\qquad
 |e_4|\le15/8<25/8,\qquad |e_5|\le1. \tag{L6.1}
\]
The calculations below use the weaker estimate $|e_4|\le25/8$.
Indeed, expanding $8e_4=(\sum_i\delta_i^2)^2-2\sum_i\delta_i^4$ gives
coefficients $-1$ on diagonal terms and $2$ on unordered pairs. Thus
$8|e_4|\le(\sum_i|\delta_i|^2)^2=25$.

\subsubsection*{Exact expansion and projection}
Set $w=1-t\mu=x+\ii ty$, $U=t^2z$, $D_t=t^2D$, and define
\[
 p(x)=1+3x+6x^2+10x^3,\quad q(x)=1+4x+10x^2,\quad b(x)=1+5x .
\]
Expanding the five factors about their mean and integrating gives
\[
 6F(t)=\sum_{j=0}^5w^j+\frac{D_t e_2}{10}p(w)
 -\frac{D_t^{3/2}e_3}{10}q(w)+\frac{D_t^2 e_4}{5}b(w)-D_t^{5/2}e_5 . \tag{L6.2}
\]
Indeed the multiplier of $(-t\sqrt D)^j e_j$ is
$6\int_0^1 u^j(1-u+uw)^{5-j}\,du$.
The geometric sum is $A_0+\ii y B_0$, where
\[
 A_0=\sum_{j=0}^5x^j-Up(x)+U^2b(x),\qquad
 B_0=t\left[\sum_{j=1}^5 jx^{j-1}-Uq(x)+U^2\right].
\]
Project it onto the unit direction $(1+\ii ky)^2/(1+k^2z)$.
If $W$ bounds the total modulus of the last four terms of (L6.2), then
\[
 6|F(t)|\ge\frac{(1-k^2z)A_0+2kzB_0}{1+k^2z}-W. \tag{L6.3}
\]
\subsubsection*{The eleven comparisons}
On an interval $l\le s\le h$ put $r=(h-s)/(h-l)$, $H=rM+(1-r)N$.
The goal is $G C_t(a)<H<6|F(t)|$. Choose the row from this table using
the indicated range of $a$. The last step treats the neighbourhood of equality.
\begin{center}\small
\setlength{\tabcolsep}{4pt}
\begin{tabular}{clrrrrrrrrrr}
\toprule
&$a$&$l$&$h$&$t$&$k$&$d$&$L$&$J$&$K$&$M$&$N$\\\midrule
1&all&0&.70&.55&.64&.52&46.8&20.8&3.1&1.878&1.958\\
2&$\le1.04$&.70&.80&.59&.57&.39&9.6&10.4&3.5&1.733&1.733\\
3&$\le1.04$&.80&.85&.60&.55&.34&6.8&9.2&3.7&1.699&1.699\\
4&$\le1.04$&.85&.90&.74&.56&.36&3.7&8.9&4.7&1.332&1.355\\
5&$[.90,1.04]$&.90&.93&.84&.54&.34&.7&7.3&6&1.175&1.190\\
6&$[.90,1.04]$&.93&.96&.91&.53&.30&0&5.5&7.7&1.0925&1.0998\\
7&$\le.90$&.90&.95&.73&.53&.28&2.7&8.2&5&1.352&1.352\\
8&$\le.90$&.95&1&.77&.51&.17&.9&7.1&5.9&1.275&1.275\\
9&$\ge1.04$&.70&.80&.72&.62&.48&8.7&11.2&4.1&1.231&1.352\\
10&$\ge1.04$&.80&.90&.81&.58&.43&4.7&10.9&5.4&1.069&1.172\\
11&$\ge1.04$&.90&1&.96&.53&.30&0&8.2&10.5&.908&.994\\\bottomrule
\end{tabular}
\end{center}
\paragraph{Controlling the projected error.}
The letters $K,b$ are local to the expansion. To obtain a polynomial
in $z$ we replace the remaining square roots in the error bound by
$\sqrt{D_t}\le(d+D_t/d)/2$. Combining with (L6.1), we may take
\[
\begin{split}
 W={}&\frac{D_t}{4}[p(x)+LU]
 +\frac{D_t}{8}(d+D_t/d)[q(x)+JU]\\
 &+\frac{5D_t^2}{8}[b(x)+KU]+\frac{D_t^2}{2}(d+D_t/d). 
\end{split}\tag{L6.4}
\]
To justify this choice it remains to check $|p(w)|\le p(x)+LU$, $|q(w)|\le q(x)+JU$, and $|b(w)|\le b(x)+KU$.
For the first bound, the identity is
\[
 |p(w)|^2-p(x)^2=U[300x^4+240x^3+72x^2-24x-3
 +(300x^2+120x-24)U+100U^2].
\]
The other two differences are $U(-4+80x+200x^2+100U)$ and $25U$.
Let $Z=4(1-l^2)/(5+4l^2)$, $X=1-tl$, $x_0=1-th$, $T=t^2Z$.
Since $z\le Z$ by (L1), it suffices to use the following direct inequalities
for each row, writing $[v]_+=\max(v,0)$.
\[
\begin{split}
2Lp(x_0)&\ge300X^4+240X^3+72X^2-24x_0-3\\
 &\hspace{12mm}+T[300X^2+120X-24+100T]_+,\\
2Jq(x_0)&\ge-4+80X+200X^2+100T,\qquad
2Kb(x_0)\ge25 .
\end{split}
\]
\textbf{Sign of the tail.} Write $z=Zv$ where $0\le v\le1$. Define
\[
 \mathcal P=(1-k^2z)A_0+2kzB_0-(1+k^2z)(W+H)
 =\sum_{j=0}^4 f_j(r)v^j .
\]
Only (L6.4) contributes to the fourth coefficient. Specifically,
\[
 f_4=-k^2 Z^4t^6\left(\frac{J-4}{8d}+\frac{5K}{8}\right)<0. \tag{L6.5}
\]
Indeed $D_t=t^2(1-s^2-Zv)$ and $U=t^2Zv$. The $v^3$ terms of $W$
come from $J D_t^2 U/(8d)$, $5K D_t^2 U/8$ and $D_t^3/(2d)$.
The last term subtracts $4$ from $J$ in (L6.5), and every row has
$J\ge5.5$ and $K>0$. Thus $f_2+f_3v+f_4v^2$ is concave on $[0,1]$.
Using the smaller endpoint value gives
\[
 \mathcal P\ge f_0(r)+f_1(r)v+
 v^2\big[f_2(r)+\min(0,f_3(r)+f_4(r))\big].
\]
This polynomial comparison may be made on the whole square
$0\le r,v\le1$. The inequality for the original primitive is used only
on the admissible part where $D_t\ge0$. We next eliminate $r$.
\newpage
\subsubsection*{Partial sums and the quadratic lower bound}
If $f(r)=\sum_{i=0}^n c_i r^i$ and $S_j=\sum_{i=0}^j c_i$, then
\[
 f(r)=(1-r)\sum_{j=0}^{n-1} S_jr^j+S_nr^n\ge \min_j S_j,\qquad 0\le r\le1 .
\]
The first five numerical columns below give the minimum partial sums of
$10^5 f_j$, rounded down. For hand calculation, use
$x=1-th+t(h-l)r$ and $D_t=t^2[1-h^2+2h(h-l)r-(h-l)^2r^2-Zv]$
in (L6.3)--(L6.4). No polynomial in $r$ has degree greater than six.
\begin{center}\small
\begin{tabular}{rrrrrrrr}
\toprule
Row&$b_0$&$b_1$&$b_2$&$b_3$&$b_4$&Lower&Upper\\\midrule
1&2750&$-18685$&56770&126&$-2776$&1137&788\\
2&5321&3582&$-734$&$-700$&$-43$&5321&1220\\
3&4048&1203&$-855$&$-217$&$-8$&4048&678\\
4&1453&$-76$&$-543$&$-239$&$-10$&585&650\\
5&901&$-43$&$-309$&$-138$&$-4$&407&623\\
6&777&$-461$&$-179$&$-77$&$-2$&58&948\\
7&3829&$-1040$&$-431$&$-70$&$-2$&2286&496\\
8&2350&$-1200$&$-199$&$-14$&$-1$&936&1621\\
9&604&2840&1885&$-1576$&$-176$&604&862\\
10&5040&$-346$&941&$-962$&$-68$&4605&1522\\
11&4766&$-1921$&$-533$&$-486$&$-14$&1812&1214\\\bottomrule
\end{tabular}
\end{center}
Since $v\ge0$, use $b_j$ in place of $10^5 f_j$. The quadratic tail is
concave, so putting $B=b_2+\min(0,b_3+b_4)$ gives
\[
 \boxed{10^5\mathcal P\ge b_0+b_1v+Bv^2.} \tag{L6.6}
\]
For row 1, $B=54120$ and completing the square gives
$2750-18685^2/(4B)>1137$. In the other rows take
$b_0+\min(0,b_1+\min(0,B))$. These are the lower column bounds,
rounded down. They prove $6|F(t)|>H$ by (L6.3).

\textbf{The smallest lower bound.}
For row 6, $s=.96-.03r$ and $Z=4(1-.93^2)/(5+4\cdot .93^2)$.
The partial sums for $10^5 f_j$, rounded down after addition, are
\[
\begin{array}{c|rrrrrrr}
 j=0&824&1463&820&777&778&778&778\\
 j=1&-461&349&373&374&374&374&374\\
 j=2&-179&-87&-91&-91&-91\\
 j=3&-77&-77&-77\\
 j=4&-2
\end{array}
\]
Taking the least entry on each line gives
$10^5\mathcal P\ge777-461v-258v^2\ge58$.

\textbf{Scope of the arithmetic.}
The lower column bounds the gap in the projected polynomial. The upper
column checks the separate comparison with the original zeros, as
explained below. The optional script \texttt{proof.py} checks both columns,
the modulus estimates and the five radial bounds by exact rational
arithmetic. A separate calculation, \texttt{audit.py}, reconstructs the
five coefficient columns by interpolation. The neighbourhood of equality
uses a direct argument.
\newpage
\subsubsection*{Reducing the marked root to endpoints}
We now prove $G C_t(a)<H$ on the comparison table. For fixed $t$, up to an
additive constant $\log C_t(a)=\tfrac52\log(\beta+(a-t)^2)$,
where $\beta=1-t^2/6$. Thus
\[
 (\log C_t)''=\frac{5(\beta-(a-t)^2)}{(\beta+(a-t)^2)^2}
 \ge-\frac5{8\beta}.
\]
Its sign is nonnegative when $|a-t|\le\sqrt\beta$. In all rows
$t\le.96$, so $5/(8\beta)<.7422$. Product bounds 2 and 3 add
second derivative $10K\ge.7422$ to this expression. Therefore their
products with $C_t$ are log convex on the whole line. The remaining
product bounds have $K=0$. On $.8\le a\le1.24$, the table gives
$|a-t|\le.69<\sqrt\beta$, so these products are log convex there as well.

\textbf{Endpoint rules.} In the following table, $i$ in parentheses denotes
the candidate $C_t(a)\exp(g_i(a,s))$ from (L3), evaluated at the listed
$a$. Index 0 means $g_0=0$. Apply every line relevant to a comparison row.
\begin{center}\small
\begin{tabular}{lll}
\toprule
Comparison rows&Range of $a$&Candidates $a\ (i)$\\\midrule
1--4, 7, 8&$[.84,.90]$&$.84\ (0),\ .90\ (0)$\\
1, 2&$[.90,1.04]$&$.90\ (1),\ 1.04\ (1)$\\
3&$[.90,1.04]$&$.90\ (0),\ a_0\ (0),\ 1.04\ (4)$\\
4--6&$[.90,1.04]$&$.90\ (0),\ a_0\ (0),\ 1.04\ (5)$\\
1, 9--11&$[1.04,1.24]$&$1.04\ (1),\ 1.24\ (1)$\\
1, 9--11&$[1.24,1.76]$&$1.24\ (2),\ 1.76\ (2)$\\
1, 9--11&$[1.76,2.237]$&$1.76\ (3),\ 2.237\ (3)$\\\bottomrule
\end{tabular}
\end{center}
For index $i=4,5$ take $a_0=-(A+B+Cs)/E$ from its own row, so
$g_i(a_0,s)=0$. Use $G\le1$ on the left of $a_0$ and (L3) on the right.
Here $.8<a_0<1.04$ and both candidate functions are log convex throughout
$[.8,1.04]$. If $a_0<.90$ simply enlarge the right-hand interval to start
at $a_0$. This explains the two lines with three candidates.

\textbf{The last scalar comparisons.} Each candidate is convex in $s$.
This follows from the exponential of an affine function at fixed $a$,
and from convexity of $C_t$ composed with the affine map $s\mapsto a_0$.
Hence it suffices to test at $s=l,h$ because $H$ is affine.
Write $g=g_i(a,s)$ and put
\[
 T_7(-g)=\sum_{j=0}^7\frac{(-g)^j}{j!},
 \qquad c_t(a)=\frac{6+6(a-t)^2-t^2}{5}.
\]
The upper column lists the minimum over these candidates and endpoints of
the following expression, rounded down.
\[
 10^6\left(\frac{H^2 T_7(-g)^2}{c_t(a)^5}-1\right).
\]
All $T_7(-g)$ in this calculation are positive. Taylor's theorem gives
$T_7(-g)\le e^{-g}$. Thus the positive column proves $H>C_t(a)e^g$
in each check and establishes the desired upper bound.
\newpage
\subsubsection*{A direct estimate near the regular hexagon}
It remains to consider $.90\le a\le1.04$ and $.96\le s\le1$.
Take $t=\min(a,1)$ and $H=((6-t^2)/5)^{5/2}$. We show
\[
 6t|F(t)|\ \ge\ tH+.03D+.9(1-t)^2. \tag{L6.7}
\]
Set $\delta=1-s$, $\epsilon=1-t$. We have $D+z=1-s^2\le.08$.
As in (L1), $z\le.8D$, so $z\le.036$ and $\delta\le D$.
Thus $x=\epsilon+t\delta\le.14$ and
\[
 |w|^2\le\epsilon^2+.24\delta+z\le\epsilon^2+1.04D,\qquad
 |w|^2\le .14^2+.036<.056.
\]
Since $.056^2\cdot1.04<.0033$,
\[
 t\left|\sum_{j=0}^5w^j\right|
 =\frac{|1-w^6|}{\sqrt{1-D}}
 \ge [1-.0033(\epsilon^2+D)](1+D/2)
 \ge1+.496D-.004\epsilon^2 . \tag{L6.8}
\]
\textbf{Monotonicity of the error bound.} The modulus tests following (L6.4) hold
with $L=0,J=8,K=12.5$ using $0\le x\le.14$ and $U\le.036$.
Retain the square root in (L6.2) exactly. If $E_*$ denotes $t$ times the
sum of moduli of the last four terms, then
\[
 \frac{E_*}{D}\le \frac{t^3}4p(x)+
 \frac{t^4}4\sqrt D[q(x)+8t^2z]
 +\frac58t^5D[b(x)+12.5t^2z]+t^6D^{3/2}.
\]
With $x=1-ts$, the derivatives of $t^3p(x),t^4q(x),t^5b(x)$
are $60t^2x^3,60t^3x^2,30t^4x$, respectively. These are instances of
\[
 \frac{d}{dt}\left[\frac{t^{j+1}}{\binom mj}
 \sum_{k=j}^m\binom kj(1-ts)^{k-j}\right]=(m+1)t^j(1-ts)^{m-j},
\]
by differentiating and cancelling consecutive terms. Thus evaluate the
bound at $t=1$. Since $\sqrt D<.283$,
\[
 \frac{E_*}{D}\le
 \frac{p(.04)}4+\frac{.283}4[q(.04)+8z]
 +\frac58(.08-z)(1.2+12.5z)+.283(.08-z)<.46.
\]
For the last step drop the negative quadratic term and use $z\le.036$.
Also $\log(tH)\le\log(1-\epsilon)+(1-t^2)/2\le-\epsilon^2$,
hence $tH\le1-.95\epsilon^2$ by $e^{-u}\le1-u+u^2/2$ for $u\ge0$.
Combining with (L6.8) proves (L6.7).

\textbf{Root-side comparison.} If $a\le1$, then $G C_t(a)\le H$.
For $a\ge1$ we need a product loss. Put $p_i=|X_i|^2$ and
$\eta_i=1/X_i$. Differentiation gives
$3(p-1)^2\le(2+4p)(p-1-\log p)$ for $p>0$ since the derivative of the difference is $2(p-1/p-2\log p)$.
By Cauchy--Schwarz on $a-s=\re\E(1-p_i)(\eta_i-1)$,
\[
 (a-s)^2\le\frac{-2\log G}{5}
 \left[\frac23(.8+(a-1)^2)+\frac43(2-2s)\right].
\]
Here $\E p_i|\eta_i-1|^2=\E|1-X_i|^2=2-2s$.
Indeed $\E p_i=1$, $\E(p_i-1-\log p_i)=-2\log G/5$ and
$\E|\eta_i-1|^2\le .8+(a-1)^2$. The bracket is below $.65$ since
$a\le1.04$ and $s\ge.96$. Hence
\[
 \log G\le-\frac{5}{2(.65)}(a-s)^2\le-3(a-1)^2,\qquad
 \log C_1(a)=\tfrac52\log(1+6(a-1)^2/5)\le3(a-1)^2 .
\]
Thus $G C_1(a)\le1=H$.

\textbf{Conclusion.} The eleven comparisons cover all admissible $(a,s)$
outside the final rectangle. In every case $D>0$ forces
$6|F(t)|>H\ge G C_t(a)$, contradicting (L2). Thus $D=0$, which gives
the regular hexagon. Its critical points all coincide at the centroid,
so equality follows. This completes Proposition~\ref{prop:low}. \hfill$\square$

\clearpage
\section{Quadrature and the finite comparisons}\label{sec:finite}
We treat degrees $7\le n\le40$ by comparing two bounds on the same
integral. The proof is computer-assisted. The supplied data specify
rational inequalities on closed rectangles. Exact arithmetic verifies
the inequalities on the whole of each rectangle, including its boundary.

\begin{proposition}[Finite degree range]\label{prop:finite}
Let $P$ have degree $n=m+1$ with $6\le m\le39$ and a simple zero $a$.
Use the normalisation with $T_2(P,a)=1$, $c_P=0$ and $a\ge0$
described in Lemma~\ref{lem:normalisation}. If $\sigma^2\le1$, then
$D=\Var((a-\xi)^{-1})=0$.
\end{proposition}

\paragraph{Common reduction.}
Assume \eqref{eq:bad}. Recall that $n=m+1$, $\mu=\E X=s-\ii y$,
$D=1-|\mu|^2$, $G=\prod_i|X_i|$ and $V=1-1/m$.
By \eqref{eq:restr} and Proposition~\ref{prop:near} we need only
\[
 0<s\le.95,\qquad 0<a\le\sqrt m,\qquad
 0\le z\le VD,\qquad (1-as)^2+a^2z\le VD.
\]
Here $z=y^2$ is a real variable, distinct from the polynomial zeros $z_j$.
We also use the upper bound from the unmarked roots,
\[
 n|F(u)|\le G C_u(a),\qquad
 C_u(a)=\left(\frac{n(1+(a-u)^2)-u^2}{m}\right)^{m/2},\qquad
 F(u)=\int_0^1 H(uv)\,dv ,
\]
for $0\le u\le1.5$, with $H(t)=\prod_i(1-tX_i)$ and $G\le1$.
These inequalities follow from \eqref{eq:unmarked} and AM--GM.
Writing $X_i=\mu+\sqrt D\,\delta_i$, we have $\E\delta=0$ and
$\E|\delta|^2=1$. We use the bounds of Section~\ref{sec:moments} for
the elementary symmetric sums of $\delta$.

\paragraph{How the comparison works.}
A rectangle bounds $(s,a)$. The variance inequalities give
$0\le z\le Z$ independently of $a$. Unless a preliminary test excludes
the rectangle, the upper bound on $F$ and the exact expansion around
$\mu$ yield a necessary polynomial inequality in $s,z$. A positive
lower bound for the polynomial on the whole box contradicts that inequality.

\begin{center}
\begin{tabular}{@{}clr@{}}
\toprule
$m$ & Method & Rectangles\\\midrule
$6$--$8$ & Direct projection of the centred expansion & 39\\
$9$--$39$ & Preliminary exclusions & $1\,740$\\
$9$--$39$ & Polynomial comparison with optional quadrature & $3\,915$\\
\bottomrule
\end{tabular}
\end{center}

Sections~\ref{finite:direct}--\ref{finite:directcorners} give the direct
comparison. Sections~\ref{finite:quadrature}--\ref{finite:small} develop
the second method, including its preliminary exclusions. Both use the
scalar logarithmic tests of Section~\ref{finite:bern}. The Bernstein
tests in this section are all univariate and have degree at most five. Successive partial
sums handle the two-variable polynomials. Only the supplied rational
data and the deterministic checks matter for the proof. How the
parameters were selected has no bearing on the inequalities.

Section~\ref{finite:arithmetic} explains how the data are verified.
Sections~\ref{finite:example} and~\ref{finite:worked31} illustrate the comparison
in degrees ten and thirty-two. The final table includes $m=40,41,42$ as a check
in the range already covered by Section~\ref{sec:uniform}.

\clearpage
\subsection{Direct comparison for \texorpdfstring{$m=6,7,8$}{m = 6, 7, 8}}\label{finite:direct}
At $u=0$, $F(0)=1$ gives
\[
 n\le G\left(\frac{n(1+a^2)}m\right)^{m/2}
 \le\left(\frac{n(1+a^2)}m\right)^{m/2}.
\]
For $a\le.7$ the right side is smaller than $n$, as is checked by
squaring for each $m$. Cover the rest by rectangles
$\ell\le s\le h$, $A\le a\le B$. On each we exhibit $0<t\le u\le1$
and an affine $W_0(s)$ with $W_0(\ell)=M$, $W_0(h)=N$. We prove
$n|F(t)|>W_0(s)$ below. Sections~\ref{finite:angular} and
\ref{finite:directcorners} prove $n|F(t)|<W_0(s)$ on the same rectangle.

\paragraph{Projection of the main term.}
Set $z=y^2$, $x=1-ts$, $U=t^2z$, $D_t=t^2(1-s^2-z)$.
The variance bound gives both $z\le VD$ and $a^2z\le VD$. Thus
\[
 0\le z\le\frac{V(1-\ell^2)}{V+\max(1,A^2)}\le Z.
\]
Keeping the $A^2$ term is useful for $m=8$ in the middle range of $s$.
Put $w=1-t\mu=x+\ii ty$ and
$\mathcal S_j(w)=\sum_{i=j}^m\binom ij w^{i-j}$. By the expansion in
Section~\ref{sec:near}, divided by $t$,
\[
 nF(t)=\mathcal S_0(w)+\sum_{j=2}^m(-1)^j D_t^{j/2}
 \frac{e_j(\delta)}{\binom mj}\mathcal S_j(w).
\]
Write $\mathcal S_0(w)=P_0+\ii yP_1$ with real polynomials $P_0,P_1$ in $s,z$.
For each $j\ge2$ use a nonnegative slope $L_j$ such that
\[
    |\mathcal S_j(x+\ii ty)|\le \mathcal S_j(x)+L_j U .
\]
For $|e_j(\delta)|$ use the following bounds $c_j$ from Section~\ref{sec:moments}.
\[
\begin{array}{c|rrrrrrr}
m\ \backslash\ j&2&3&4&5&6&7&8\\\hline
6&3&3.578&3&3.795&1&&\\
7&3.5&4.763&4.375&8.117&4.210&1&\\
8&4&6.048&6&12.984&9.482&4.514&1
\end{array}
\]
Choose $d>0$. By $\sqrt{D_t}\le (d+D_t/d)/2$ the absolute error in
$nF(t)$ after retaining $\mathcal S_0$ is at most
\[
 W=\sum_{j=2}^m \frac{c_j}{\binom mj}
 D_t^{\lfloor j/2\rfloor}
 \left(\frac{d+D_t/d}2\right)^{j\bmod2}
 \big(\mathcal S_j(x)+L_j U\big).
\]
For $k\in\mathbb R$, project $\mathcal S_0$ onto the unit complex number $(1+\ii ky)^2/(1+k^2z)$.
The lower estimate follows if
\[
 \boxed{\quad \mathcal P=(1-k^2z)P_0+2kzP_1-(1+k^2z)(W+W_0)>0.\quad}
\]
Indeed, the projected main term is $[(1-k^2z)P_0+2kzP_1]/(1+k^2z)$
and the projection can lose at most $W$ from the remaining terms.
We test the polynomial on $[\ell,h]\times[0,Z]$. Only at feasible points
do we need the error interpretation of $W$, which requires $D_t\ge0$.

\clearpage
\paragraph{Choosing the slopes.}
Let $w_0=1-th$, $X_0=1-t\ell$ and $T=t^2 Z$. Expand exactly
\[
 \frac{|\mathcal S_j(x+\ii\sqrt U)|^2-\mathcal S_j(x)^2}{U}=\sum_{p,r}a_{pr}x^p U^r .
\]
The numerator is even in $\sqrt U$ and vanishes at zero. Bound the coefficient
of $U^r$ by $b_r=\sum_{a_{pr}\ge0}a_{pr}X_0^p+
\sum_{a_{pr}<0}a_{pr}w_0^p$. Starting beyond the highest power at zero,
iterate $B_r=b_r+T\max(0,B_{r+1})$ down to $r=0$. Take
\[
 L_j=\frac1{10}\left\lceil \frac{10\max(0,B_0)}{2\mathcal S_j(w_0)}\right\rceil .
\]
For a zero polynomial set $L_j=0$. Squaring $\mathcal S_j(x)+L_jU$ now proves
the required bound because $\mathcal S_j(x)\ge \mathcal S_j(w_0)>0$.

\paragraph{The partial-sum test.}
For $q(r)=\sum_{i=0}^d a_i r^i$ and $0\le r\le1$, write
$\pi(a)=\min_{0\le k\le d}\sum_{i=0}^k a_i$. Then $q(r)\ge\pi(a)$.
In fact $q(r)$ is the weighted mean of the partial sums with weights
$(1-r)r^k$ for $k<d$ and $r^d$ at $k=d$.
Set $s=h-(h-\ell)r$, $z=Zv$ and expand $\mathcal P=\sum p_{ij}r^i v^j$.
Since $v^j\ge0$, two applications give
\[
       b_j^*=\pi((p_{ij})_i),\qquad
       \mathcal P\ge\sum_j b_j^*v^j\ge\pi(b^*).
\]
Every rectangle passes this test directly. In the verifier the coefficient
array is recovered by exact interpolation at equally spaced nodes. Its
degrees are at most $m+1$ in $r$ and $\lfloor m/2\rfloor+3$ in $v$,
since the $D_t$ factors contribute at most $2\lceil j/2\rceil$ to
the $s$-degree and $\mathcal S_j(x)$ adds $m-j$. The $z$-degree uses
at most $\lceil j/2\rceil$ powers from $D_t$ plus two from the slope
and projection. The main term satisfies the same bounds by expansion.
Thus interpolation recovers the polynomial exactly.

\paragraph{Worked rectangle.}
For row 3 in \texttt{supplement/small/data.json}, $m=6$, $\ell=.55$, $h=.70$ and
$.70\le a\le2.45$. Use
\[
 (Z,t,u,k,d,M,N)=(.31705,.57,.64,.65,.44,1.8257,1.8598).
\]
The successive slopes are $(20.1,29.8,17.7,4,0)$, and rounding the
entries of $10^6 b^*$ down gives
\[
                  (47560,-27170,9204,-11368,-627,43,0).
\]
The least partial sum is $17599$, so $\mathcal P\ge.017599$.
For the upper estimate the same row uses five consecutive intervals
in $a$, with minimum slack above $.000293$ in the comparison of
Section~\ref{finite:directcorners}.

\paragraph{The five intervals.}
Beginning at $.70$, the right endpoints and radial coefficients are as follows.
Each row applies on the interval from the previous endpoint to the one shown.
\begin{center}
\small
\begin{tabular}{rrrrrrr}\toprule
Right endpoint & $100b$ & $C_0$ & $C_2$ & $C_1$ & $C_{-1}$ & $C_{-2}$\\\midrule
1.015 & 0 & $-29548$ & 35171 & 14095 & $-19647$ & 0\\
1.200 & 0 & $-5101$ & 24065 & 20954 & $-41565$ & 1954\\
1.565 & 55 & 25025 & 12943 & 22213 & $-66193$ & 6097\\
2.275 & 50 & 57057 & 5373 & 16951 & $-87736$ & 10089\\
2.450 & 52 & 69036 & 3741 & 14544 & $-92760$ & 10470\\
\bottomrule\end{tabular}
\end{center}
The phase parameter $k$ exploits the linear imaginary term of the main
sum. One partial-sum test in each variable suffices for all five intervals.

\clearpage
\subsection{A bound for the product from two angular endpoints}\label{finite:angular}
We now derive the upper estimate for $m=6,7,8$. For a fixed second
point $u$ the bound $n|F(u)|\le GC_u(a)$ can be too weak if we use
only $G\le1$. A lower bound on the possible cosines lets us estimate
$\log G$ from the same moments that constrain $F$.

Write $X_i=x_i e^{\ii\theta_i}$ and $\gamma_i=\cos\theta_i$.
The mean of $\xi_i$ is zero and $\E|\xi|^2\le V$, so
$|\xi_i|\le(m-1)/\sqrt m$ by Cauchy--Schwarz on the other $m-1$
critical points. Since $a\le\sqrt m$ and $\sum x_i^2=m$, we have
\[
 .18856\le L=\frac{\sqrt m}{2m-1}\le x_i
 \le\sqrt{m-(m-1)L^2}\le2.7842.
\]
The same argument for the centred $X_i$ gives
$|X_i-\mu|^2\le(m-1)D$. Move the $|\mu|^2$ terms to the left and use
$m y^2+2y\Impart X_i\ge-(\Impart X_i)^2/m\ge-x_i^2/m$. This yields
\[
 Vx_i^2-2s x_i\gamma_i+ms^2\le m-1.
\]
In particular, for $0<b\le\min(\ell,.64)$ we can use the common bound
\[
 \gamma_i\ge \frac{Vx_i^2+mb^2-m+1}{2b x_i}
 \ge \gamma_b(x_i):=\frac{(7/8)x_i^2+8b^2-7}{2b x_i}.
\]
For the first inequality the fraction is increasing in $b$ up to $s$
since $Vx_i^2\le m-1$. For the second, increasing $m$ by one changes
the numerator by $x_i^2/[m(m+1)]+b^2-1<0$.
For $b=0$ use $\gamma_0(x)=-1$.

\paragraph{Averaging a radial inequality.}
Choose a row $(100b,C_0,C_2,C_1,C_{-1},C_{-2})$ of the form just illustrated,
where $C_{-2}\ge0$. Its two assertions are
\[
 10^5\log x\le C_0+C_2 x^2+(C_1 x+C_{-1}/x)\gamma+C_{-2}/x^2
 \qquad(\gamma=1,\ \gamma_b(x)).
\]
The right side is affine in $\gamma$, so the bound applies to all
admissible cosines. We allow $\gamma_b(x)<-1$ in this interpolation.
When $\gamma_b(x)>1$ there is no admissible cosine. Use $\E x^2=1$, $\E(x\gamma)=s$,
$\E(\gamma/x)=a$ and $\E x^{-2}=a^2+\E|\xi|^2\le a^2+V$ to obtain
\[
 \log G\le g(a,s):=\frac{m}{10^5}
  \left[C_0+C_2+C_1s+C_{-1}a+C_{-2}(a^2+V)\right].
\]

\paragraph{A quartic check at each endpoint.}
For $\gamma=\gamma_b(x)=p x+q/x$ with $b>0$, the coefficients of
$x^2,1,x^{-2}$ on the right become $C_2+p C_1$, $C_0+p C_{-1}+qC_1$,
$C_{-2}+q C_{-1}$. Thus at either endpoint the gap is a Laurent
polynomial of orders $-2$ to 2 minus $10^5\log x$. Multiplying
its derivative by $x^3$ gives a polynomial of degree at most four.
The univariate test of Section~\ref{finite:bern} verifies all 58 distinct
rows on the common interval $[.18856,2.7842]$.

\paragraph{Using a second evaluation point.}
We have $tF(t)=uF(u)-\int_t^u H(v)\,dv$. Apply the product bound at $u$
and integrate back to $t$. AM--GM gives
$|\prod_i(1-v X_i)|\le(1-2sv+v^2)^{m/2}$ and hence
\[
 nt|F(t)|\le uG C_u(a)+n\int_t^u(1-2sv+v^2)^{m/2}\,dv,\qquad
 C_u(a)=\left(\frac{n[1+(a-u)^2]-u^2}{m}\right)^{m/2}.
\]
The integrand is convex in $v$ since it is an increasing convex power
of a nonnegative convex function. Bound the integral including its factor
$n$ by the trapezoid sum $\mathcal T(s)$ with eight equal panels. This function
is convex in $s$ as well. For $t=u$ take $\mathcal T=0$.

\clearpage
\subsection{Reducing each mark interval to four corners}\label{finite:directcorners}
Fix a radial row on $a_0\le a\le a_1$ inside the current rectangle,
and let $\beta=1-u^2/n\ge6/7$. Then
\[
 \frac1m\partial_a^2(g+\log C_u)
 =\frac{2C_{-2}}{10^5}+
   \frac{\beta-(a-u)^2}{(\beta+(a-u)^2)^2}
 \ge \frac{2C_{-2}}{10^5}-\frac1{8\beta}>-\frac16 .
\]
The second derivative is nonnegative if $C_{-2}\ge8000$ or
$|a-u|\le.8$ throughout the interval. In these cases put $\rho=0$.
Otherwise put $\rho=m(a_1-a_0)^2/48$. Adding $ma^2/12$ gives a convex
function, so $g+\log C_u$ exceeds its chord by at most $\rho$.
More explicitly, if $\phi=g+\log C_u$ and $a=(1-\theta)a_0+\theta a_1$,
the chord error in the nonconvex case is at most
$m\theta(1-\theta)(a_1-a_0)^2/12$. Hence
\[
 e^{\phi(a)}\le (1-\theta)e^{\phi(a_0)+\rho}+\theta e^{\phi(a_1)+\rho}.
\]
Thus for given $s$ we need only the two endpoints of $a$. For each
of these endpoints the function $u e^{g(a,s)+\rho}C_u(a)+\mathcal T(s)$ is
convex in $s$. It therefore suffices to check
\[
 W_0(s)-\frac{u e^{g(a,s)+\rho} C_u(a)+\mathcal T(s)}t>0
 \qquad(a=a_0,a_1,\quad s=\ell,h).
\]
The exponential is bounded above by $1/\sum_{j=0}^{31}(-g-\rho)^j/j!$.
Taylor's formula gives the bound and we check the denominator is positive.
For odd $m$, square roots are rounded upwards to multiples of $10^{-12}$
by integer square root.

\paragraph{Verification and conclusion.}
The last two columns are lower bounds in millionths, rounded down.
We take the minimum over all tests at each $m$.
The first is for the displayed difference and the second for $\pi(b^*)$.
\begin{center}
\begin{tabular}{rrrrrr}
\toprule
$m$ & Rectangles & Mark intervals & Radial rows & Upper slack & Lower slack\\
\midrule
6 & 8 & 33 & 19 & 67 & 738\\
7 & 11 & 53 & 31 & 8 & 893\\
8 & 20 & 80 & 38 & 77 & 2799\\
\bottomrule
\end{tabular}
\end{center}
To check coverage, sort all $s$-endpoints together with $0,.95$.
For each consecutive strip in $s$, use the rectangles spanning that strip.
Their closed mark intervals cover $[.7,\sqrt m]$, as is checked by
sorting and comparing successive endpoints, squaring for the final comparison.
The data for a rectangle give $\ell,h,A,B,Z,t,u,k,d,M,N$ and a list
of mark subintervals, each with one radial row. The verifier also checks
that these subintervals join consecutively from $A$ to $B$.
The two strict bounds on $n|F(t)|$ now give the contradiction for $m=6,7,8$.

\paragraph{Changing the comparison for higher degrees.}
The direct projection bounds the error from each term of order $j\ge2$
separately. Even when the upper bound from the roots is small, summing
these absolute errors may give no useful lower bound. We now retain the same upper
bound but use values of $H$ along the path to reduce the order of the
polynomial that needs a lower estimate. This requires a second family
of scalar logarithmic inequalities.

\clearpage
\subsection{Reducing the degree by quadrature}\label{finite:quadrature}
For $9\le m\le42$ we return to the common notation $F,H,C_u$ at the
start of this section. We seek a polynomial of degree $k-1$ whose
integrated contribution we can bound from below. Instead of simply
dropping the terms of degrees $k$ through $m$ in $H(uv)$, subtract a
weighted sum of evaluations of $H$. The weights nearly reproduce these
high moments of the integral. We bound the discrepancy exactly.

\paragraph{Exact residual identity.}
Choose any rational nodes $0<v_\nu\le1$ and positive rational weights
$w_\nu$. The list may be empty. Fix $4\le k\le m+1$ and $0<u\le1.5$.
For every $0\le i\le m$ define
\[
 b_i=n\binom mi u^i
 \left(\frac1{i+1}-\sum_\nu w_\nu v_\nu^i\right).
\]
Choose rational $c_i$ close to $b_i$ for $i<k$ and put $c_i=0$ for
$i\ge k$. Define $\epsilon=\sum_{i=0}^m|b_i-c_i|$ and
$Q(p)=\sum_{i=0}^{k-1}c_i p^i$. With $e_i(X)$ denoting the elementary
symmetric functions, expansion gives
\[
 nF(u)-n\sum_\nu w_\nu H(uv_\nu)
 =\sum_{i=0}^m(-1)^i b_i\,e_i(X)/\binom mi .
\]
For a uniformly sampled subset $I$ of size $i$,
Cauchy--Schwarz and Maclaurin's inequality give
\[
 \frac{|e_i(X)|}{\binom mi}=\left|\E_I\prod_{j\in I}X_j\right|
 \le\left(\E_I\prod_{j\in I}|X_j|^2\right)^{1/2}
 \le(\E|X|^2)^{i/2}=1.
\]
Replacing $b_i$ by $c_i$ costs at most
$\epsilon$, including the entire discarded tail.

\paragraph{Centring.}
Substitute $X_i=\mu+\sqrt D\,\delta_i$ with $E_j=e_j(\delta)/\binom mj$.
Every subset of $j$ indices is contained in $\binom{m-j}{i-j}$ subsets
of size $i$. Thus $e_i(X)/\binom mi=\sum_{j\le i}\binom ij
\mu^{i-j}D^{j/2}E_j$. Put $R_j=Q^{(j)}(-\mu)/j!$ and $d=k-1$.
Interchanging the $i$ and $j$ sums gives
\[
 \sum_{i<k}(-1)^i c_i\frac{e_i(X)}{\binom mi}
 =\sum_{j=0}^d(-1)^j D^{j/2}E_j
   \sum_{i=j}^d c_i\binom ij(-\mu)^{i-j}
 =\sum_{j=0}^d(-1)^j R_jD^{j/2}E_j.
\]
Use $E_0=1$, $E_1=0$ and $|E_j|\le\rho_j$ from
Section~\ref{sec:moments} for $j\ge2$.
The triangle inequality and $n|F(u)|\le G C_u(a)$ now give
\begin{equation*}
 |R_0|\le \underbrace{G C_u(a)+n\sum_\nu w_\nu |H(uv_\nu)|+\epsilon}
 _{\text{quantity bounded from above by }\mathcal B(s,z)}
       +\sum_{j=2}^d \rho_j |R_j|D^{j/2}.                 \tag{Q1}\label{finite:necess}
\end{equation*}

\paragraph{Choosing the nodes.}
For $k\le m$ one can take $r=\lceil(m-k+1)/2\rceil$ Gaussian nodes
for the weight $v^k$ on $[0,1]$ and divide each Gaussian weight by
$v_\nu^k$. With exact nodes the moments from $k$ to $m$ would cancel
because $m-k\le2r-1$. The proof recomputes every $b_i$ from the supplied
rational data. It uses no exactness assumption on the quadrature.
Taking $k=m+1$ with no nodes just retains the full polynomial.

\clearpage
\subsection{A single lower polynomial}\label{finite:lower}
Work on a rectangle $s\in[\ell,h]$, $a\in[A_0,A_1]$. Writing
$\Delta=\max(0,1-A_1h,A_0\ell-1)$, the variance bound gives
\begin{equation*}
 0\le z\le Z_0:=\min\left\{\frac{V(1-\ell^2)}{1+V},
        \frac{V(1-\ell^2)-\Delta^2}{V+A_0^2}\right\}.       \tag{Q2}\label{finite:z}
\end{equation*}
Indeed $z\le VD$ and $(1-as)^2+a^2z\le VD$. If $Z_0<0$ this rectangle
is excluded. Otherwise choose a rational $Z\ge Z_0$, $Z>0$, and set
\[
           r=\frac{h-s}{h-\ell},\qquad v=\frac{z}{Z}.
\]
Here $v$ is a box coordinate, distinct from the quadrature nodes $v_\nu$.
Use a bilinear polynomial $\mathcal B(s,z)$ interpolating four positive
values at the corners of this square. Section~\ref{finite:corner} verifies that it bounds
the underbraced part of \eqref{finite:necess} throughout the rectangle.
If the prescribed values are $B_{\ell,0},B_{h,0},B_{\ell,Z},B_{h,Z}$, then
\[
 \mathcal B(s,z)=(1-v)[rB_{\ell,0}+(1-r)B_{h,0}]
                 +v[rB_{\ell,Z}+(1-r)B_{h,Z}].
\]
In particular $\mathcal B$ is independent of the unknown mark $a$
within the rectangle.

\paragraph{Weighted Cauchy--Schwarz.}
Choose positive rational $\lambda_0,\lambda_2,\ldots,\lambda_d$
with sum one. At a feasible point \eqref{finite:necess} implies
\begin{equation*}
 \boxed{\quad \mathcal P(r,v)=
 |R_0|^2-\frac{\mathcal B(s,z)^2}{\lambda_0}
 -\sum_{j=2}^d \frac{\rho_j^2}{\lambda_j}|R_j|^2D^j\ \le0.\quad}       \tag{Q3}\label{finite:polynomial}
\end{equation*}
This follows by writing each nonnegative summand on the right of
\eqref{finite:necess} as $\sqrt{\lambda_j}$ times its quotient by
$\sqrt{\lambda_j}$ and squaring. All summands are nonnegative
at feasible points. During the ensuing polynomial check, $D$ need not
be nonnegative throughout the full square. It suffices that \eqref{finite:polynomial} is
necessary at each feasible point.

A useful choice gives larger weights to terms with
larger typical size. Only positivity and the sum are required in this choice.

Each $R_j$ is a polynomial in $-s+\ii y$ with real coefficients.
Multiplication by its conjugate removes odd powers of $y$. Hence
$\mathcal P$ is a rational polynomial in $r,v$. A monomial $r^i v^j$
has $i+2j\le2d$, since $D=1-s^2-z$ has weighted degree two and
$\mathcal B^2$ has weighted degree at most six. This explains $k\ge4$.

\paragraph{Testing the sign with partial sums.}
If $f(x)=\sum_{i=0}^N c_i x^i$ and $S_i=\sum_{j=0}^i c_j$, then on $[0,1]$
\[
 f(x)=(1-x)\sum_{i=0}^{N-1}S_i x^i+S_Nx^N\ge\min_i S_i .
\]
Write $\mathcal P=\sum p_{ij}r^i v^j$. Apply the estimate first in $r$ to
each coefficient of $v^j$, obtaining the lower polynomial
$q(v)=\sum_j(\min_\ell\sum_{i=0}^{\ell}p_{ij})v^j$.
Apply the same estimate to $q$ on $[0,1]$. If needed, repeat only this last
step on $v=(b+x)/8$, $b=0,\ldots,7$. A positive result contradicts \eqref{finite:polynomial}.
All tests here are in the ordinary power basis. In particular no
multivariate Bernstein coefficients are used. In either variable
$\min_i S_i$ can be obtained directly by the backwards recursion
$h_{N+1}=0$, $h_i=c_i+\min(0,h_{i+1})$, whose result is $h_0$.

\clearpage
\subsection{A rotation that retains the imaginary part}\label{finite:rotation}
To construct $\mathcal B$ we estimate $G$ and each $|H(uv_\nu)|$
separately. For $G$ we keep the dependence on $z$, since failing to do
so can prevent the partial-sum test from certifying positivity.

The compression bound and centring give $|\xi_i|\le (m-1)/\sqrt m$ by
Cauchy--Schwarz on the other $m-1$ critical points.
Similarly $a\le\sqrt m$ by root centring. Since $\sum |X_i|^2=m$,
\begin{equation}
 L=\frac{\sqrt m}{2m-1}\le |X_i|\le\sqrt{m-(m-1)L^2}=R .
\end{equation}
For $x$ in this interval and $-1\le\gamma\le1$ a product row asserts
\begin{equation*}
 \log x\le A+B x^2+(C x+E/x)\gamma+K/x^2,\qquad K\ge0.       \tag{Q4}\label{finite:radial}
\end{equation*}
Coefficients in this display are the five integers after the leading zero
in a product row, divided by $10^5$. A row of all zeros separately denotes
the elementary estimate $G\le1$.

Taking $x=|X_i|$ and $\gamma=\re(X_i)/x$ gives
$\E x^2=1$, $\E(x\gamma)=s$, $\E(\gamma/x)=a$ and
$\E x^{-2}=a^2+\E|\xi|^2\le a^2+V$. Thus
\begin{equation}
 \log G\le g(a,s):=m[A+B+K(a^2+V)+q],\qquad q=Cs+Ea .
\end{equation}
We can apply \eqref{finite:radial} to $e^{\ii\theta}X_i$ for any common angle $\theta$.
This rotates the arguments in the scalar inequality only. It preserves
the left side and all terms independent of $\gamma$. Since
$\E X=s-\ii y$ and $\E(1/X)=a$ is real, the angular contribution is
\[
 C\re(e^{\ii\theta}\mu)+E\re(e^{-\ii\theta}a)
 =q\cos\theta+Cy\sin\theta.
\] Minimise over the angle to obtain
\begin{equation*}
 \boxed{\quad\log G\le g(a,s)-m\left(q+\sqrt{q^2+C^2 z}\right).\quad} \tag{Q5}\label{finite:gain}
\end{equation*}
This is useful even for a small mean imaginary part, and requires no
additional radial check. The all-zero row uses $g=0$ and no gain. On a rectangle let $q_*$ be the minimum of
the four corner values of $q$. For $v=z/Z$ use
\[
 \kappa=m\left(q_*+\sqrt{q_*^2+C^2 Z}\right),\qquad
 G\le e^{g(a,s)}\big[(1-v)+v e^{-\kappa}\big].
\]
Indeed the gain in \eqref{finite:gain} is nondecreasing in $q$, concave in $z$ and nonnegative
at zero. It is at least $v\kappa$. Convexity of the exponential gives the
chord. We may replace $\kappa$ by any nonnegative lower bound.

\paragraph{Derivative rows.}
For $.018\le x\le9$, $-1\le\gamma\le1$, a second type of row bounds
the logarithm of one derivative factor, with $\log0=-\infty$, by
\begin{equation*}
 \tfrac12\log(1+x^2-2x\gamma)
 \le A+B x^2+(C x+E/x)\gamma+K/x^2,\quad B>0,\quad K\ge0.       \tag{Q6}\label{finite:derivative}
\end{equation*}
Here the five integers are divided by $10^6$. At a node $t=u v_\nu$,
verify $[tL,tR]\subseteq[.018,9]$ with outward bounds, then average
\eqref{finite:derivative} for $tX_i$. Either of the following upper bounds may be chosen,
with one fixed choice at each node over the rectangle.
\[
 |H(t)|\le e^{m[A+B t^2+Cst+Ea/t+K(a^2+V)/t^2]},
 \qquad |H(t)|\le(1-2st+t^2)^{m/2}.
\]
The latter follows by AM--GM and needs no radial restriction.
If $H(t)=0$ both estimates hold directly, without taking a logarithm.

\clearpage
\subsection{Checking the corners}\label{finite:corner}
\begin{lemma}[Eight corner comparisons]\label{lem:eight}
Let $9\le m\le42$ and $0<u\le1.5$. Fix the data of
Sections~\ref{finite:quadrature}--\ref{finite:lower} with
$0\le\ell\le s\le h\le.95$, $0<A_0\le a\le A_1$,
$\ell<h$, $A_0<A_1$, $Z\ge Z_0$ and $Z>0$.
Throughout the rectangle use one product row and one fixed bound
$U_\nu(s,a)$ per node from Section~\ref{finite:rotation}. Put
\[
 J(s,a)=\epsilon+n\sum_\nu w_\nu U_\nu(s,a),\qquad
 W_i(s,a)=C_u(a)e^{g(a,s)+\rho-i\kappa}\quad(i=0,1),
\]
where $0\le\kappa\le m(q_*+\sqrt{q_*^2+C^2Z})$ as in
Section~\ref{finite:rotation}. For the product coefficient $K$, set
\[
 \rho=\begin{cases}
 0 & K\ge.082\ \text{or }\max(|A_0-u|,|A_1-u|)\le.8,\\
 m(A_1-A_0)^2/40 & \text{otherwise}.
 \end{cases}
\]
Suppose the bilinear interpolant $\mathcal B$ satisfies
\[
 J(s,a)+W_i(s,a)<\mathcal B(s,iZ)
 \quad(s\in\{\ell,h\},\ a\in\{A_0,A_1\},\ i\in\{0,1\}).
\]
Then $\mathcal B(s,z)$ bounds the underbraced term in \eqref{finite:necess}
from above at every feasible point, so \eqref{finite:polynomial} holds there.
\end{lemma}
\begin{proof}
Each $U_\nu$ is separately convex in $s,a$ by \eqref{finite:derivative}
or the AM--GM bound. Thus $J$ lies below its successive endpoint
interpolants. A pointwise minimum of the two bounds need not be convex.

For $f=g+\log C_u$, $w=a-u$ and $\beta=1-u^2/n\ge31/40$, we have
\[
 \frac{\partial_a^2 f}{m}
 =2K+\frac{\beta-w^2}{(\beta+w^2)^2}
 =2K-\frac1{8\beta}+\frac{(w^2-3\beta)^2}{8\beta(\beta+w^2)^2}.
\]
This is nonnegative if $2K\ge.164>5/31$ or $w^2\le.64<\beta$.
In general it is at least $-1/5$. Hence $f+ma^2/10$ is convex in $a$,
and $f$ exceeds its chord by at most
$m(a-A_0)(A_1-a)/10\le m(A_1-A_0)^2/40$. This proves the two rules for $\rho$.

Write $v=z/Z$. By \eqref{finite:gain}, $G C_u\le e^f[(1-v)+v e^{-\kappa}]$.
Use the chord bound on $f$ and convexity of the exponential, first in
$a$ and then in $s$ (where $f$ is affine). This bounds $G C_u$ by the
successive endpoint interpolants of $(1-v)W_0+vW_1$. Adding the interpolant
of $J$ and using the eight inequalities gives the desired bound since
$\mathcal B$ is independent of $a$ and bilinear in $s,z$.
\end{proof}

\paragraph{The estimate at zero and two reciprocal identities.}
At $u=0$, \eqref{eq:primitive-upper} gives $n\le G[n(1+a^2)/m]^{m/2}$.
For $9\le m\le42$ this excludes $a\le.3$ by $G\le1$,
as checked by squaring. The four corners exclude a rectangle if
the upper bound with $e^{g+\rho}$ is strictly below $n$ at each corner.
For this test and the one-root and two-root tests in
Section~\ref{finite:small}, the verifier always takes
$\rho=m(A_1-A_0)^2/40$. Even where convexity permits $\rho=0$,
the full correction only increases the upper bound, so an exclusion
remains valid.

Next write $d_j=a-z_j$ for $j\ne0$, $b=na/m$, $x_j=d_j/b$. From
$F(t)=\prod_{j\ne0}(1-t/d_j)$ and the first two Taylor coefficients,
\begin{align}
 &\E x=1,\qquad \sum_j |x_j-1|^2\le\eta:=\frac{n(1-a^2/m)}{b^2},
 \qquad \E(1/x)=b\mu/2,\tag{Q7}\label{finite:first}\\
 &\sum_i X_i^2=\frac{m^2\mu^2}4+3\sum_j d_j^{-2}. \tag{Q8}\label{finite:second}
\end{align}
Here the sum and mean on the unmarked side use its $m$ entries.
The reciprocal moments are \eqref{eq:reciprocal-mean} and
\eqref{eq:reciprocal-second} with $Y_j=1/d_j$.
For the variance use $\sum d_j=na$ and
$\sum|d_j|^2=n(\sigma^2+a^2)$, then subtract $mb^2$ and divide by $b^2$.
We next apply these identities to the extreme values of $a$ and $|d_j|$.

\clearpage
\subsection{Removing distant marks and small distances}\label{finite:small}
\paragraph{A distant mark.}
We claim $a<.9\sqrt m$ for all $m\ge9$ under our assumptions.
Otherwise put $p=a^2/m\in[.81,1]$. Then
$\eta=(m/n)(1-p)/p<1/4$. Every $|x_j-1|<1/2$.
Write $T=\E(1/x)$ and $U=\E(1/x^2)$. Since $\E x=1$,
\[
 |T-1|=\left|\E\frac{(x-1)^2}{x}\right|\le2\eta/m,\qquad
 |U-1|\le 2|T-1|+\E|1/x-1|^2\le8\eta/m .
\]
Substitution in \eqref{finite:second} gives $b^2\E X^2=mT^2+3U$.
Taking real parts and using
$\sum|X_i|^2=m$ yields
\[
 b^2\ge m\re(T^2)+3\re U
 \ge m+3-4\eta-(4\eta^2+24\eta)/m .
\]
Indeed $\re(T^2)\ge1-2|T-1|-|T-1|^2$ and $\re U\ge1-|U-1|$.
But $b^2=(m+2+1/m)p$ and
$(4+25/m)\eta\le(4+25/9)\tfrac54(1-p)<(m+2+1/m)(1-p)$
when $p<1$. At $p=1$ both error terms vanish. Either way the difference
$1-1/m>0$ gives a contradiction.

\paragraph{One or two small distances.}
Order $r_j=|x_j|$ increasingly. For $i=1,2$ put
\[
 C_i^*(a)=\left(\frac{n(1+a^2)}{m-i}\right)^{(m-i)/2}.
\]
Since $\prod|d_j|=n/G$ and $\sum_j|d_j|^2\le n(1+a^2)$, applying
AM--GM to the largest $m-i$ squared distances gives
\[
         r_1\cdots r_i\ge\frac{n}{b^i G C_i^*(a)} .
\]
For each $i$ bound $GC_i^*$ by the maximum of $e^{g+\rho} C_i^*$ at the
four corners. Indeed $(\log C_i^*)''\ge-(m-i)/8$ and $g_{aa}\ge0$,
so the full correction from Section~\ref{finite:corner} suffices.
Use $b_{\max}=nA_1/m$ in the denominator.
If $M_i$ is the verified upper bound for $G C_i^*$, we obtain
$r_1\ge L_1=n/(b_{\max}M_1)$ and $r_1r_2\ge L_2=n/(b_{\max}^2 M_2)$.
Different product rows may be used to obtain $M_1$ and $M_2$.

For $c>0$ use $1/x=1/c-(x-c)/c^2+(x-c)^2/(c^2x)$.
Take real parts after averaging. By \eqref{finite:first},
$\E|x-c|^2\le\eta/m+(c-1)^2$ and $\re\E(1/x)=bs/2$.
Since $|x|\ge L_1$ this gives
\[
 1-bs/2\le(1-1/c)^2+\frac{\eta/m+(c-1)^2}{L_1 c^2}.
\]
At $c=1+\eta/[m(1+L_1)]$ the bound becomes
$(1+L_1)\eta/[L_1(m(1+L_1)+\eta)]$. This is the one-root test.

Alternatively take $c=1$. Let $\alpha$ be any positive lower bound
for $\min(1,\sqrt{L_2})$ and $\lambda=\min(\alpha,L_1)$. Since
$r_2^2\ge r_1r_2$ we have $r_2\ge\alpha$ and
\[
 m(1-bs/2)\le\sum_j\frac{|x_j-1|^2}{r_j}
 \le \frac{\eta}{\alpha}+(1+\lambda)^2(1/\lambda-1/\alpha).
\]
Only $r_1$ can be below $\alpha$. Its excess is bounded by
$(1+r_1)^2(1/r_1-1/\alpha)$, decreasing for $r_1\le\alpha\le1$.
In both tests use $\eta(A_0)$ on the right and $b_{\max}h$ for $bs$,
since $\eta$ decreases with $a$, $b$ increases, and both right sides are
nondecreasing in $\eta$.
A strict violation excludes the rectangle.

\clearpage
\subsection{Univariate Bernstein tests}\label{finite:bern}
For each scalar estimate take the gap to be the proposed upper
bound minus the logarithm. After reducing the angular dependence, we
test the radial endpoints and enclose every possible stationary point.
Only the polynomial numerators of derivatives need Bernstein subdivision.
The largest degree is five.

\paragraph{Product rows.}
For \eqref{finite:radial} test $\gamma=e=\pm1$ since the expression is affine in the cosine.
After subtracting $\log x$, the derivative multiplied by $x^3$ is
\[
       2Bx^4+eCx^3-x^2-eEx-2K.
\]
For $m\ge9$ enclose $[L,R]$ outwards at multiples of
$10^{-6}$. For \eqref{finite:derivative} use $[.018,9]$. For $m=6,7,8$ use $[.18856,2.7842]$
and the quartic obtained by substituting the angular endpoint of
Section~\ref{finite:angular}. After this substitution the coefficient
of $x^{-2}$ need not be positive.

\paragraph{Derivative rows at angular endpoints.}
At $\gamma=e=\pm1$ subtract $\log|1-ex|$. The derivative multiplied by
$x^3(1-ex)$ is
\[
 -2K+e(2K-E)x+E x^2+e(C+1)x^3+(2B-C)x^4-2eBx^5.
\]
The logarithmic singularity at $x=1$, $e=1$ has gap $+\infty$ and
cannot be a minimum.

\paragraph{Interior angular minima.}
At fixed $x$, the gap in \eqref{finite:derivative} is convex in $\gamma$.
Its derivative with respect to $\gamma$ is
$Cx+E/x+x/(1+x^2-2x\gamma)$. Set $Y=x^2$ and
$q=-C-E/Y$. A stationary point requires $q>0$ and
$1+Y-2x\gamma=1/q$. Its feasibility and twice the gap are respectively
\[
 [q(1+Y)-1]^2\le4Yq^2,\qquad
 f(Y)+\log q,\qquad
 f(Y)=2A+C+E+1+(2B+C)Y+(2K+E)/Y.
\]
Put $b=2B+C$, $k=2K+E$. Multiplying the derivative by $Y^2(-CY-E)$
gives the cubic
\[
            kE+(kC+E)Y-bEY^2-bCY^3.
\]
At the two radial endpoints check the interior candidate as well as
the angular endpoints. At any boundary of angular feasibility inside
the radial interval, the cosine is already $1$ or $-1$. A zero of $q$ cannot be approached by
feasible points in this bounded interval. If the cubic is identically
zero, either $C=E=0$ and there is no interior candidate, or $E=K=0$,
$C=-2B<0$ and the gap is constant. The latter is checked directly by
testing $\exp(2A+C+1)>1/(-C)$.

\paragraph{The sign test.}
After mapping an interval affinely to $[0,1]$, write the derivative
numerator as $\sum_{i=0}^{d} a_i t^i$. Its Bernstein coefficients of
degree $d$ are
\[
   \beta_j=\sum_{i=0}^j a_i\binom ji/\binom di,\qquad 0\le j\le d.
\]
If these are all positive or all negative there is no root on that
interval, since the Bernstein basis is nonnegative and sums to one.
Otherwise bisect by midpoint de Casteljau subdivision, with exact integer
arithmetic after clearing denominators.

On each surviving interval bound the gap from below by rational endpoint
bounds on each monomial and the exponential test below. Interior angular
candidates may also be discarded if the entire interval fails $q>0$ or
the feasibility inequality. In particular, if $l\le Y\le h$ and
$q_0\le q\le q_1$ with $q_1>0$, feasibility implies
\[
 \max\{0,q_0(1+l)-1,1-q_1(1+h)\}^2\le4h q_1^2.
\]
This procedure does not assume that stationary points are simple.
Failure to certify any surviving interval causes the check to fail.

\clearpage
\subsection{Exact arithmetic and logical checks}\label{finite:arithmetic}
\paragraph{Logarithmic comparisons.}
On a candidate interval for the product row, bound the Laurent polynomial
below by $p_0$ and $x$ above by $x_1$. For the angular endpoints of \eqref{finite:derivative} use
$|1-ex|$ in place of $x$. For the interior test use a lower bound on $f$
and the reciprocal of a positive lower bound on $q$.
In all three cases it suffices to certify $e^{p_0}>x_1$. The program
rounds $p_0$ down to a multiple of $10^{-10}$ and uses
$\sum_{j=0}^{19}p_0^j/j!$. This Taylor sum at the rounded argument is a lower
bound since the remainder has even power and the exponential is increasing.

For $m\ge9$, to bound $e^x$ above, divide $x$ by $2^j$
until its absolute value is at most one. Round that argument upwards
to a multiple of $10^{-15}$, obtaining $w$. Then
\[
       e^x\le\left(\sum_{\nu=0}^{39}\frac{(-w)^\nu}{\nu!}\right)^{-2^j}
\]
after checking the denominator is positive. The final rational is rounded
upwards. Integer square roots provide all square-root enclosures.
For example, for $r=N/M\ge0$ we put
$b=\lfloor\sqrt{\lfloor 10^{30}N/M\rfloor}\rfloor$.
Then $10^{-15}b\le\sqrt r<10^{-15}(b+1)$, so either direction of
rounding is available.
All arithmetic used to certify signs is exact. The truncation orders
serve distinct purposes. The degree-19 polynomial proves the scalar
logarithmic inequalities. The reciprocal Taylor polynomials of orders
31 and 39 give upper bounds in the two corner tests.

\paragraph{Polynomial calculation.}
For $9\le m\le42$, the stored integers for $\ell,h,A_0,A_1$ have scale
$10^4$, for $Z$ scale $10^8$, for $u$ scale $100$, and for the nodes and
weights scale $10^{30}$. For $i<k$, round $b_i$ to the nearest multiple
of $10^{-30}$, with ties to even, to obtain $c_i$. All errors are recomputed from the rational
moments. In particular the integers encoding the nodes and weights are
the definition of the rule used in the proof.
The four values defining $\mathcal B$ are ordered as
$(\ell,0),(h,0),(\ell,Z),(h,Z)$ with scale $10^6$. The $\lambda_j$ for $j\ge2$
have scale $10^8$. The remaining weight is one minus their sum.

To compute \eqref{finite:polynomial}, translate $Q$ to $-h$, then substitute the increment
$(h-\ell)r+\ii\sqrt{Zv}$. Pair conjugate terms before expansion.
Collect the powers of $D$ by Horner's rule and clear the common positive
denominator. The partial-sum tests now require only integer additions
and comparisons, with an optional rational translation in $v$.

\paragraph{Coverage.}
For each $9\le m\le42$ the verifier sorts all endpoints in $s$, including
$0,.95$. On each consecutive strip the rectangles spanning that strip
must cover $[.3,.9\sqrt m]$ in $a$ without gaps. Sorting their lower
$a$-endpoints and updating the furthest covered upper endpoint verifies
this claim, squaring for the final comparison. All boundaries are included.

\paragraph{Reading the data.}
The files \texttt{m9.json} through \texttt{m42.json} pair quadrature
rules indexed by $k$ with lists of rectangles. The four limits $(\ell,h,A_0,A_1)$ of
each rectangle are followed by a tag indicating the test. The counts
below cover only $9\le m\le39$.
\begin{center}
\begin{tabular}{@{}clr@{}}
\toprule
Tag & Required exclusion & Count\\\midrule
\texttt{v} & Infeasible variance bound \eqref{finite:z} & 707\\
\texttt{z} & Upper bound too small at $u=0$ & 149\\
\texttt{e} & One-root test in Section~\ref{finite:small} & 779\\
\texttt{w} & Two-root test in Section~\ref{finite:small} & 105\\
\texttt{p} & Positive lower bound contradicting \eqref{finite:polynomial} & $3\,915$\\
\bottomrule
\end{tabular}
\end{center}
For the last tag, a derivative index of $-1$ selects AM--GM. Otherwise
it selects a row of \texttt{deriv} (\texttt{deriv.txt} on arXiv), counting from zero. Of the
$3\,915$ polynomial comparisons, $614$ use no quadrature nodes.

\clearpage
\subsection{A complete comparison at \texorpdfstring{$m=9$}{m=9}}\label{finite:example}
Consider rectangle 18 in \texttt{m9.json}, counting from one. This is a
\texttt{p} rectangle covering
$.40\le s\le.55$ and $1.80\le a\le2.10$.
Use $Z=.18083963$, $u=1.50$ and $k=5$. The three rational node and
weight pairs are the following exact decimals.
\begin{center}
\begin{tabular}{rrr}
\toprule
$\nu$&$v_\nu$&$w_\nu$\\
\midrule
1&.467983235454618560&.325082120967065280\\
2&.761623969699460608&.252061620666265248\\
3&.952210976664102656&.121065093877915072\\
\bottomrule
\end{tabular}
\end{center}
Direct substitution gives $\epsilon<6\cdot10^{-13}$. The retained
polynomial, with coefficients displayed to six decimal places, is
\[
 Q(p)\simeq3.017912+5.482530p+4.984398p^2+2.260045p^3+.406808p^4.
\]
For the product use the first row below, divided by $10^5$.
For the three derivative nodes use the remaining rows divided by $10^6$.
Their zero-based indices in \texttt{deriv} are $155,242,335$.
\begin{center}
\begin{tabular}{lrrrrr}
\toprule
& $A$ & $B$ & $C$ & $E$ & $K$\\\midrule
Product&55427&7454&14318&$-85951$&9748\\
Node 1&151755&214572&$-356041$&$-328277$&60834\\
Node 2&386537&88727&76645&$-1542648$&487625\\
Node 3&739354&47758&150505&$-2852161$&1079022\\
\bottomrule
\end{tabular}
\end{center}
Here $\rho=0$ since $K=.09748$ for the product.
At each pair $(s,z)$ take the larger of the two corner estimates in $a$.
The four resulting upper bounds, rounded upwards to seven decimals,
are strictly below the four entries defining $\mathcal B$.
\begin{center}
\begin{tabular}{crrrr}
\toprule
 & $(.4,0)$ & $(.55,0)$ & $(.4,Z)$ & $(.55,Z)$\\\midrule
Upper estimate &.8753641&.7011611&.8752449&.7010164\\
$\mathcal B$ &.875367&.701164&.875247&.701019\\
\bottomrule
\end{tabular}
\end{center}
Take $(\lambda_2,\lambda_3,\lambda_4)=(.19467221,.07075718,.01076633)$
and $\lambda_0=.72380428$.
The five coefficients of $10^6 q(v)$, rounded down,
are
\[
                453968,\quad -190591,\quad4110,\quad620,\quad -86 .
\]
Their smallest partial sum is $263377$. Hence
$\mathcal P(r,v)\ge.263377>0$ on the full square.
This excludes the entire rectangle, with no subdivision in $v$.
The script \texttt{example.py} also expands \eqref{finite:polynomial} directly for this
rectangle, independently of the translated polynomial routine. The
other comparisons use the same inequalities with the supplied rational inputs.

\clearpage
\subsection{A comparison with subdivision at \texorpdfstring{$m=31$}{m = 31}}\label{finite:worked31}
We follow rectangle 8 of \texttt{m31.json}, counting from one. This example
uses all eight comparisons of Lemma~\ref{lem:eight}. The first partial-sum
bound is inconclusive, so the last step will subdivide just one variable.

\paragraph{Rectangle and moment residual.}
The record starts with $(0,1000,8000,10000,\texttt{p})$. Thus
$0\le s\le.1$, $.8\le a\le1$, and \eqref{finite:z} gives
$\Delta=.9$ and $Z_0=489/4984$. After the product row, the entries
$(13,110,9811398)$ specify $k=13$, $u=1.1$ and $Z=.09811398>Z_0$.
The rule indexed by $13$ has ten nodes. Form all $32$ residuals $b_i$
of Section~\ref{finite:quadrature}. With the rounding rule in
Section~\ref{finite:arithmetic},
\[
 \sum_{i=0}^{12}|b_i-c_i|\le3.16\cdot10^{-30},\qquad
 \sum_{i=13}^{31}|b_i|<5.971615\cdot10^{-8},\qquad
 \epsilon<5.972\cdot10^{-8}.
\]
The first sum measures rounding and the second measures the discarded tail.

\paragraph{Gain and correction.}
After removing the leading zero, the product row gives
\[
 (A,B,C,E,K)=10^{-5}(-23048,34841,26070,-35635,1507).
\]
The minimum of $Cs+Ea$ occurs at $(0,1)$ since $C>0$ and $E<0$.
Squaring after isolating the radical gives
\[
 q_*=-.35635,\qquad
 31(q_*+\sqrt{q_*^2+C^2Z})>.28633574528 .
\]
Use the latter decimal as a lower bound for the gain.
Although $K<.082$, both offsets from $u$ are at most $.3$. The second
test in Lemma~\ref{lem:eight} therefore sets $\rho=0$ in place of
$31(.2)^2/40=.031$. In \texttt{verify.py} the gain and the correction
are called \texttt{gain} and \texttt{corr}.

\paragraph{One node at the corner $(0,.8)$.}
The first node and weight are $v_1=.261942671038899613$ and
$w_1=.120953689034087985$. Put $t=1.1v_1$. Row $493$ of the derivative
table, counting from zero, gives the exponent
\[
 \log U_1=\frac{31}{10^6}\left(
 -103654+821770t^2-\frac{80691(.8)}t+
 \frac{11836(.8^2+30/31)}{t^2}\right).
\]
The term in $s$ vanishes. The bounds of Section~\ref{finite:arithmetic} give
\[
 -.938021834<\log U_1<-.938021833,\qquad
 1.514925900<32w_1U_1<1.514925901 .
\]
Use derivative indices $493,475,452,443,437,433,431,416,416,418$ in order.
With $t=uv_\nu$, every node satisfies $.018\le tL\le tR\le9$ as required
by \eqref{finite:derivative}.

\paragraph{The eight inequalities.}
In units of $10^{-9}$, the entries for $J,W_0,W_1$ are
upper bounds rounded upwards. The last two are the exact stored values.
Add the $J$ column to $W_i$ and compare with the corresponding last column.
\begin{center}\small
\begin{tabular}{@{}ccrrrrr@{}}
\toprule
$s$ & $a$ & $J$ & $W_0$ & $W_1$ & $\mathcal B(s,0)$ & $\mathcal B(s,Z)$\\\midrule
0  & .8 & 2230539245 & 42854238 & 32183979 & 2273396000 & 2262726000\\
0  & 1  & 1795974665 &  1633799 &  1227001 & 2273396000 & 2262726000\\
.1 & .8 & 2025750816 & 96156255 & 72214350 & 2121910000 & 2097968000\\
.1 & 1  & 1593014565 &  3665915 &  2753141 & 2121910000 & 2097968000\\
\bottomrule
\end{tabular}
\end{center}
The smallest difference occurs at $(s,a,z)=(0,.8,0)$. Even after rounding,
\[
 2273396000-2230539245-42854238=2517>0 .
\]
Thus the four stored values suffice throughout the box.

\clearpage
\subsubsection*{From the four upper values to a positive lower bound}
Keep the same rectangle and set $r=1-10s$, $v=z/Z$. With the four
values just checked, the bilinear polynomial of Section~\ref{finite:lower} is
\[
 \mathcal B=(1-v)(2.121910+.151486r)+v(2.097968+.164758r).
\]
The next list in the record gives
\[
 \begin{aligned}
 10^8(\lambda_2,\ldots,\lambda_{12})={}&(26414730,13321820,3899966,1835821,\\
 &1262076,292821,55168,8156,892,64,2).
 \end{aligned}
\]
Thus $\sum_{j=2}^{12}\lambda_j=.47091516$ and $\lambda_0=.52908484$. All weights are positive.
Use the $c_i$ already computed, $D=1-s^2-Zv$ and the bounds $\rho_j$
of Section~\ref{sec:moments} in \eqref{finite:polynomial}.

\paragraph{Why subdivision helps.}
Write $\mathcal P(r,v)=\sum p_{ij}r^iv^j$. Put
$q_j=\min_\ell\sum_{i=0}^{\ell}p_{ij}$ and $q(v)=\sum_{j=0}^{12}q_jv^j$.
We have $\mathcal P(r,v)\ge q(v)$ on the square. For this row the first
estimate $L=\min_j\sum_{i=0}^j q_i$ satisfies
$\lfloor10^{12}L\rfloor=-437554215646$.
This negative lower bound is inconclusive. We keep $q$ fixed and refine
only the last partial-sum estimate in $v$.

For $b=0,\ldots,7$ write $v=(b+x)/8$, $0\le x\le1$, and apply the
same partial-sum bound to the translated polynomial. Explicitly,
\[
 q((b+x)/8)=\sum_{j=0}^{12}c_{b,j}x^j,\qquad
 c_{b,j}=\sum_{i=j}^{12}\binom ij\frac{b^{i-j}q_i}{8^i},\qquad
 L_b=\min_j\sum_{i=0}^j c_{b,i}.
\]
\begin{center}\small
\begin{tabular}{@{}crrrrrrrr@{}}
\toprule
$b$ &0&1&2&3&4&5&6&7\\\midrule
$\lfloor10^6 L_b\rfloor$&6178233&5254548&4344952&3449321&2567529&1699453&844969&3953\\
\bottomrule
\end{tabular}
\end{center}
The last interval gives the minimum,
$\lfloor10^{12}L_7\rfloor=3953805179$. Thus subdivision alone gives
$\mathcal P\ge q\ge .003953805179>0$ throughout the square.
This contradicts \eqref{finite:polynomial} and excludes the rectangle.

\paragraph{Checking the calculation independently.}
In \texttt{supplement/quadrature}, the main program \texttt{verify.py}
uses \texttt{rectangle} for the upper test and calls \texttt{base} and
\texttt{lower} in \texttt{lower.py} for the residual and polynomial.
The latter uses \texttt{minprefix} for the eight intervals.
Two short programs check this row without importing those routines.
\begin{center}
\begin{tabular}{@{}ll@{}}
\toprule
Command & Independent calculation\\\midrule
\texttt{python3 independent\_upper.py} & Radial bounds, residual, gain and eight tests\\
\texttt{python3 independent\_q3.py} & Interpolation of $\mathcal P$ and partial sums\\
\bottomrule
\end{tabular}
\end{center}
The second program uses rational evaluations on a $25\times13$ grid.
The degree bounds $24$ in $r$ and $12$ in $v$ make the reconstruction
exact. Both programs also check rectangle 140 at $m=25$.
The full verifier checks every row. For a separate check of coverage,
\texttt{independent\_coverage.py} cuts the domain at the $a$ endpoints and
tests the union of $s$ intervals in each strip, reversing the sweep in
Section~\ref{finite:arithmetic}.

\clearpage
\subsection{Degree-by-degree verification}
After the four preliminary exclusions, $P$ counts the remaining
polynomial comparisons. The last column gives the smallest certified
lower bound for $\mathcal P$ in \eqref{finite:polynomial}, rounded down
in millionths. It gives no uniform gap for $S_2T_2$.
\begin{center}\small\setlength{\tabcolsep}{7pt}\renewcommand{\arraystretch}{1.02}\begin{tabular}{rrrrrrrrr}\toprule
$m$ & $n$ & Total & Variance & Zero & One root & Two roots & $P$ & Lower bound\\\midrule
9 & 10 & 60 & 4 & 5 & 6 & 0 & 45 & 953\\
10 & 11 & 68 & 8 & 7 & 6 & 0 & 47 & 656\\
11 & 12 & 78 & 7 & 7 & 14 & 0 & 50 & 31505\\
12 & 13 & 74 & 6 & 5 & 10 & 0 & 53 & 20693\\
13 & 14 & 89 & 12 & 10 & 12 & 0 & 55 & 235\\
14 & 15 & 93 & 11 & 9 & 13 & 0 & 60 & 13879\\
15 & 16 & 93 & 12 & 8 & 12 & 0 & 61 & 14000\\
16 & 17 & 97 & 10 & 8 & 14 & 0 & 65 & 2790\\
\midrule
17 & 18 & 104 & 10 & 8 & 17 & 0 & 69 & 3544\\
18 & 19 & 115 & 15 & 10 & 19 & 0 & 71 & 1828\\
19 & 20 & 117 & 15 & 8 & 17 & 0 & 77 & 11950\\
20 & 21 & 125 & 16 & 8 & 16 & 0 & 85 & 10773\\
21 & 22 & 129 & 16 & 5 & 19 & 0 & 89 & 2994\\
22 & 23 & 142 & 18 & 5 & 19 & 0 & 100 & 1876\\
23 & 24 & 156 & 17 & 4 & 26 & 0 & 109 & 7090\\
24 & 25 & 190 & 25 & 6 & 35 & 0 & 124 & 1874\\
\midrule
25 & 26 & 228 & 25 & 5 & 38 & 0 & 160 & 21\\
26 & 27 & 216 & 27 & 4 & 39 & 0 & 146 & 11206\\
27 & 28 & 286 & 28 & 4 & 50 & 0 & 204 & 2827\\
28 & 29 & 297 & 33 & 2 & 58 & 0 & 204 & 239\\
29 & 30 & 203 & 25 & 3 & 28 & 4 & 143 & 615\\
30 & 31 & 227 & 37 & 3 & 29 & 5 & 153 & 532\\
31 & 32 & 213 & 41 & 3 & 24 & 6 & 139 & 1360\\
32 & 33 & 261 & 39 & 3 & 42 & 8 & 169 & 130\\
\midrule
33 & 34 & 239 & 38 & 1 & 40 & 5 & 155 & 1319\\
34 & 35 & 285 & 57 & 1 & 58 & 6 & 163 & 1707\\
35 & 36 & 284 & 50 & 1 & 53 & 9 & 171 & 235\\
36 & 37 & 234 & 21 & 1 & 13 & 12 & 187 & 909\\
37 & 38 & 296 & 28 & 1 & 20 & 12 & 235 & 1823\\
38 & 39 & 315 & 28 & 2 & 16 & 17 & 252 & 1283\\
39 & 40 & 341 & 28 & 2 & 16 & 21 & 274 & 10230\\
\midrule
40 & 41 & 388 & 28 & 3 & 17 & 21 & 319 & 1626\\
41 & 42 & 504 & 29 & 2 & 18 & 24 & 431 & 26\\
42 & 43 & 553 & 29 & 3 & 17 & 31 & 473 & 430\\
\bottomrule\end{tabular}\end{center}

For $9\le m\le39$, $3\,359$ of the $3\,915$ polynomial comparisons
succeed without subdivision. The remaining $556$ use the eight
subintervals in $v$ of Section~\ref{finite:worked31}. These totals exclude
the last three rows, which overlap Section~\ref{sec:uniform}.

\paragraph{Reproduction.}
Run \texttt{python3 check.py} in \texttt{anc/supplement} of the arXiv
source using Python 3.10 or later with assertions enabled. The verifier
checks the totals above and the \texttt{subdivided} column in
\texttt{quadrature/checks.txt} for each $m$.

Thus $39+5\,655=5\,694$ rectangles exclude $D>0$ on the remaining
domain for $6\le m\le39$, proving Proposition~\ref{prop:finite}.

\clearpage
\section{Completion of the proof}\label{sec:completion}

\begin{proof}[Proof of Theorem~\ref{thm:quadratic}]
Fix a simple zero $a$. It suffices to prove the implication
\[
 S_2(P)T_2(P,a)\le1\quad\Longrightarrow\quad
 \text{the zeros form a regular polygon and }S_2(P)T_2(P,a)=1 .
\]

By Proposition~\ref{prop:scales} and Lemma~\ref{lem:normalisation} we may
take $P$ monic with centroid zero, $a\ge0$ and $T_2=1$. In these
coordinates $\sigma^2$ is the square of the original product. The
following results cover all degrees.
\begin{center}
\begin{tabular}{@{}ccll@{}}
\toprule
Degree $n$ & $m=n-1$ & Result & Conclusion for $\sigma^2\le1$\\\midrule
$2$--$6$ & $1$--$5$ & Proposition~\ref{prop:low} & Regular polygon\\
$7$--$40$ & $6$--$39$ & Proposition~\ref{prop:finite} & $D=0$\\
$\ge41$ & $\ge40$ & Proposition~\ref{prop:uniform} & $D=0$\\
\bottomrule
\end{tabular}
\end{center}
In the middle range, \eqref{eq:restr} gives $s>0$ if $D>0$.
Proposition~\ref{prop:near} covers $s\ge.95$ and the comparisons in
Section~\ref{sec:finite} cover $0<s\le.95$. For $m\ge40$ the analytic
proof in Section~\ref{sec:uniform} also covers the neighbourhood of equality.

When $D=0$ all $X_i$ coincide. The critical points therefore coincide
at their mean, zero. Hence $P'(z)=nz^{n-1}$, and $T_2=1$ gives $a=1$.
Since $P(1)=0$, we have $P(z)=z^n-1$. In every degree the regular
polygon in these coordinates has radius one and $\sigma^2=1$.

To see all the equivalences in the theorem, a regular polygon of
positive radius is precisely the zero set of $K((z-c_P)^n-b)$ with
$Kb\ne0$. If all critical points coincide, their common value is $c_P$,
and integrating the derivative gives this form, with $b\ne0$ because
a simple zero exists. Conversely this form gives coincident critical
points and $S_2=|b|^{1/n}=T_2^{-1}$ at every zero.
\end{proof}

\paragraph{Scope of the finite verification.}
The proof uses $5\,694$ rectangles in Section~\ref{sec:finite}.
The $39$ rectangles for $6\le m\le8$ use the direct comparison.
For $9\le m\le39$, preliminary bounds exclude $1\,740$ rectangles.
Of the remaining $3\,915$, a direct expansion suffices on $614$
and quadrature with at least one node is used on $3\,301$.
The additional checks for $40\le m\le42$ overlap the proof in Section~\ref{sec:uniform}
and are excluded from these counts.

The data and exact arithmetic checks for Section~\ref{sec:finite}
are part of the proof. The supplied programs verify coverage and
the scalar inequalities on the rectangles. The reductions from the
polynomial problem to those inequalities are mathematical arguments
in the text.

The scripts for Sections~\ref{sec:uniform} and~\ref{sec:low} reproduce
calculations given in the text. The analytic proof for $m\ge40$
uses a fixed set of rational comparisons. In Section~9.5.6, for
example, the $20$ rows, two subintervals and $14$ coefficients give
$560$ sign checks. Their number is independent of the degree.
The numerical search in Section~\ref{sec:experiment} plays no role
in the proof.

\clearpage
\section{Consequences and an example for all exponents}\label{sec:consequences}

\subsection{Enclosing disks, variance and separate constraints}
\begin{corollary}\label{cor:quadrant}
Let $a$ be a simple zero of a complex polynomial $P$ of degree $n\ge2$.
For $p,q\in[2,\infty]$ chosen independently,
\begin{equation}\label{eq:quadrant}
                    S_qT_p\ge S_2T_2\ge1.
\end{equation}
The product $S_qT_p$ equals one precisely for a regular polygon.
\end{corollary}
\begin{proof}
Probability norms increase with the exponent. Minimising the root
norm over the centre preserves the comparison with $S_2$. Equality
with one forces $S_2T_2=1$ by Theorem~\ref{thm:quadratic}. Conversely
a regular polygon of radius $R$ has $S_q=R$ and $T_p=1/R$ for all
exponents by the rotation argument in Section~1.3.
\end{proof}

If the zeros lie in a disk of radius $R$, the inequalities give
\[
 \min_i|a-\xi_i|=T_\infty^{-1}\le T_2^{-1}\le S_2\le S_\infty\le R .
\]
This includes the quadratic Tang--Zhang bound and Sendov's distance
bound. The latter holds automatically at a multiple zero.

\paragraph{A separate budget for the unmarked zeros.}
Fix an arbitrary origin and suppose $\sum_{j=1}^m|z_j|^2\le m$.
For a simple mark $a=z_0$, the variance identity gives
\begin{equation}\label{eq:separate}
 T_2^2\ge\frac1{S_2^2}
 =\frac{n}{|a|^2+\sum_{j=1}^m|z_j|^2-n|c_P|^2}
 \ge\frac{n}{m+|a|^2-n|c_P|^2}\ge\frac{n}{m+|a|^2}.
\end{equation}
In particular $T_2>1$ for $|a|<1$. Equality between the two ends of
\eqref{eq:separate} requires a regular polygon, saturation of the
budget and $c_P=0$. Together these conditions describe exactly the
regular polygons of radius one centred at the chosen origin.

\subsection{A nonregular family on the whole conjugate curve}
\begin{proposition}\label{prop:two-sites}
Let $P(z)=z(z-1)^m$ with $m\ge2$ and mark its simple zero $a=0$.
For $p,q\in[1,\infty]$ with $1/p+1/q=1$, the product $S_qT_p$ equals
one at $p=1,\infty$ and exceeds one for $1<p<\infty$.
\end{proposition}
\begin{proof}
By Section~\ref{sec:weights}, $|X|$ takes values $n$ and $1$ with
probabilities $1/m$ and $(m-1)/m$. Thus $T_1=2$ and $T_\infty=n$,
while $S_\infty=1/2$ and $S_1=1/n$. For the interior exponents define
$u(0)=-n$ and $u(1)=n/m$. Then $\E_Zu=0$ and $\E_Z[Zu]=1$, so
$1\le S_q\|u\|_p$ by H\"older. Now $\E_Z|u|=2=\E_\xi|X|$, and
$1\le|u|\le n$. The chord of $x^p$ on $[1,n]$ lies strictly above
the graph at $n/m$. Taking expectations of the chord gives
$\E_Z|u|^p<\E_\xi|X|^p$ since $|X|$ takes only the endpoints.
Hence $1\le S_q\|u\|_p<S_qT_p$.
\end{proof}

The example also gives closed formulas. For $1<p<\infty$ projection
onto $[0,1]$ can only reduce distances to the two sites. Minimising
$c^q+m(1-c)^q$ there gives $c=m^{p-1}/(1+m^{p-1})$ and hence
\[
 S_q^p=\frac{(m/n)^{p-1}}{1+m^{p-1}},\qquad T_p^p=\frac{n^p+m-1}{m}.
\]
In fact $\|u\|_p=1/S_q$. The same vector gives the optimal pairing
for every exponent in this example.

\clearpage
\section{Further questions}\label{sec:questions}

\subsection{A dual formulation on the root list}
Section~\ref{sec:weights} optimises over probabilities on the critical
points. Proposition~\ref{prop:two-sites} suggests a complementary
problem on the zeros. Write $\E_Z$ and $\E_\xi$ for the uniform averages
over the two indexed lists. We use the complex bilinear pairing
$\E_Z[fu]$, with any required conjugation included in $u$.

\begin{proposition}[Dual root problem]\label{prop:dual-root}
Let $Z$ be the indexed list of zeros with at least two distinct values.
For $p,q\in[1,\infty]$ with $1/p+1/q=1$, minimising over complex
vectors $u$ on the same index set gives
\begin{equation}\label{eq:dual-weight}
 \boxed{\frac1{S_q}=\min\{\|u\|_p:\ \E_Zu=0,\quad \E_Z[Zu]=1\}.}
\end{equation}
For $1<q<\infty$, if $c$ minimises $\|Z-c\|_q$, a minimiser is
\begin{equation}\label{eq:dual-vector}
 u=\frac{|Z-c|^{q-2}\overline{Z-c}}{S_q^q},
\end{equation}
where the numerator is zero at $Z=c$.
\end{proposition}
\begin{proof}
For every admissible $u$ and every $c$, H\"older gives
$1=|\E_Z[(Z-c)u]|\le\|Z-c\|_q\|u\|_p$. For $1<q<\infty$, the two
real first derivatives of $\E_Z|Z-c|^q$ vanish at its minimum, so
$\E_Zu=0$ in \eqref{eq:dual-vector}. Direct substitution gives
$\E_Z[(Z-c)u]=1$ and $\|u\|_p=1/S_q$ since $(q-1)p=q$.

An argument valid also at the endpoints will be useful below. On the
complex span of $Z$ and the constant list define
$L(\alpha Z+\beta)=\alpha$. Its norm is $1/S_q$, since
$\inf_\beta\|\alpha Z+\beta\|_q=|\alpha|S_q$. Extend $L$ to the
whole list space with the same norm by Hahn--Banach. Writing
$L(f)=\E_Z[fu]$ gives both constraints and $\|u\|_p=1/S_q$ by
finite-dimensional norm duality.
\end{proof}

For a fixed simple mark, Conjecture~\ref{conj:dual} asks for an
admissible $u$ with $\|u\|_p\le\|X\|_p$, where $X_i=1/(a-\xi_i)$.
When the zeros are distinct, each column of the matrix in
Section~\ref{sec:rows} satisfies both linear constraints by
\eqref{eq:columnzero} and \eqref{eq:columnpair}. The comparison is
with one prescribed row. At $p=2$ the optimal vector is
$\overline{Z-c_P}/S_2^2$, and the bound on its norm is exactly
Theorem~\ref{thm:quadratic}.

\subsection{Can the same vector serve all exponents?}
A sufficient condition at a simple mark is a single admissible $u$ with
\begin{equation}\label{eq:tail}
 \E_Z (|u|-t)_+\le\E_\xi(|X|-t)_+ \qquad(t\ge0),
\end{equation}
where $r_+=\max(r,0)$. The choices $t=0$ and $t=\|X\|_\infty$
give the two endpoint bounds. For $1<p<\infty$ integrate against
$p(p-1)t^{p-2}\,dt$ to obtain $\|u\|_p^p\le\|X\|_p^p$.
For the two-site example, the same chord argument applies to every
convex function $(x-t)_+$. For the regular polygon take $u=\overline{Z-c_P}/S_2^2$.
Both $|u|$ and $|X|$ are identically $1/S_2$.

\clearpage
\subsection{A test using the two ordered lists}
The existence question in \eqref{eq:tail} can be reduced to a
minimisation over a single complex centre. For a list $f$ let
$f^*$ denote the decreasing rearrangement of its moduli on $[0,1]$,
giving each entry an interval of length equal to its probability.
Set
\[
 K_X(f)=\int_0^1 f^*(r)X^*(r)\,dr .
\]
Equivalently, repeat each of the $n$ entries of $|f|$ exactly $m$ times
and each of the $m$ entries of $|X|$ exactly $n$ times. Pair the two
lists in decreasing order and average their products. This is the
largest average over all pairings, since interchanging any inverted
pair can only increase the sum. Thus $K_X$ is a norm, being the
maximum of finitely many weighted sums of moduli with positive weights.

\begin{proposition}[One vector for all thresholds]\label{prop:ordered}
Let $P$ have degree $n\ge2$ and a simple zero $a$. Put $X_i=(a-\xi_i)^{-1}$.
There exists $u\in\C^n$ satisfying $\E_Zu=0$, $\E_Z[Zu]=1$ and
\eqref{eq:tail} for all $t\ge0$ if and only if
\begin{equation}\label{eq:ordered}
                 \boxed{\min_{c\in\C} K_X(Z-c)\ge1.}
\end{equation}
\end{proposition}
\begin{proof}
Write $H(b)=\int_0^b X^*(r)\,dr$ for $0\le b\le1$. For any subset
$A$ of the root indices, let $b=|A|/n$. If \eqref{eq:tail} holds, then
\[
 \E_Z[\mathbf1_A|u|]\le
 \inf_{t\ge0}\{bt+\E_\xi(|X|-t)_+\}=H(b).
\]
Indeed the expression in braces bounds the integral of $X^*$ over
$[0,b]$ from above. Equality follows by taking the threshold at the
cut between the top fraction $b$ and the remaining entries, allowing
a tie. At $b=0,1$ take $t=\|X\|_\infty,0$, respectively.

The list $|f|$ is a nonnegative linear combination of indicators of
nested sets of its largest entries, with coefficients the successive
drops in value. On sorting, the indicators become initial intervals.
The preceding bound therefore gives
$|\E_Z[fu]|\le\E_Z[|f||u|]\le K_X(f)$. Taking $f=Z-c$ proves
\eqref{eq:ordered}.

Conversely, \eqref{eq:ordered} makes the functional $L$ in the proof
of Proposition~\ref{prop:dual-root} have norm at most one for $K_X$.
Extend it as before to obtain an admissible $u$ with
$|\E_Z[fu]|\le K_X(f)$. For fixed $t\ge0$ put $A=\{|u|>t\}$ and take
$f=\overline u/|u|$ on $A$ and zero elsewhere. Then $K_X(f)=H(b)$,
so
\[
 \E_Z(|u|-t)_+\le H(b)-bt
 =\int_0^b(X^*(r)-t)\,dr\le\E_\xi(|X|-t)_+ .\qedhere
\]
\end{proof}

For each conjugate pair, H\"older on $[0,1]$ gives
$K_X(Z-c)\le\|Z-c\|_q T_p$. Thus \eqref{eq:ordered} would yield
\[
                1\le\min_{c\in\C}K_X(Z-c)\le S_qT_p .
\]
We leave open whether the first inequality holds at every simple mark.
It asks for a single vector satisfying \eqref{eq:tail}, while
Conjecture~\ref{conj:dual} allows the vector to vary with $p$.

\subsection{Removing the degree split}
Sections~\ref{sec:uniform} and~\ref{sec:finite} control the same
primitive by choosing an integration path or a quadrature rule.
Can the reciprocal mean and variance guide both choices so that one
estimate, with an explicit bound on the remainder, covers every degree?

\paragraph{Use of computational tools.}
The author used OpenAI's ChatGPT and Codex for mathematical exploration,
numerical experiments, proof development, preparation of verification
code and drafting. Section~12 specifies the computations used in the
proof. The author is responsible for the mathematical claims and the
accompanying code.
\clearpage
\phantomsection
\end{document}